\documentclass[11pt]{article}
\title{K3 Surfaces from Tetrahedral Volume}
\usepackage[T1]{fontenc}
\usepackage[utf8]{inputenc}
\usepackage{lmodern}
\usepackage[margin=1in]{geometry}
\usepackage{amsmath,amssymb,amsthm,mathtools}
\usepackage{mathrsfs}
\usepackage{booktabs}
\usepackage{tabularx,array}
\usepackage{tikz}
\usepackage{url}
\usepackage{graphicx}
\usetikzlibrary{arrows.meta,positioning}
\usepackage{cite}
\newcommand{\tbl}[2]{\caption{#1}\centering #2}
\AtBeginDocument{%
  \setlength{\abovedisplayskip}{8pt plus 3pt minus 2pt}%
  \setlength{\belowdisplayskip}{8pt plus 3pt minus 2pt}%
  \setlength{\abovedisplayshortskip}{5pt plus 2pt minus 1pt}%
  \setlength{\belowdisplayshortskip}{6pt plus 2pt minus 1pt}%
}

\newtheorem{theorem}{Theorem}[section]
\newtheorem{proposition}[theorem]{Proposition}
\newtheorem{lemma}[theorem]{Lemma}
\newtheorem{corollary}[theorem]{Corollary}
\newtheorem{definition}[theorem]{Definition}
\newtheorem{remark}[theorem]{Remark}

\newtheorem{conjecture}[theorem]{Conjecture}
\newtheorem{certifiedproposition}[theorem]{Computer-Certified Proposition}
\newcommand{\PP}{\mathbb P}
\newcommand{\CC}{\mathbb C}
\newcommand{\RR}{\mathbb R}
\newcommand{\ZZ}{\mathbb Z}
\newcommand{\QQ}{\mathbb Q}
\newcommand{\BB}{\mathbb B}
\newcommand{\OO}{\mathcal O}

\newcommand{\NS}{\operatorname{NS}}
\newcommand{\Pic}{\operatorname{Pic}}
\newcommand{\Bl}{\operatorname{Bl}}

\newcommand{\rk}{\operatorname{rk}}
\newcommand{\Moneparthree}{M_{1,(3)}}
\newcommand{\Mstackoneparthree}{\mathfrak M_{1,(3)}}
\newcommand{\Mtetopen}{\mathcal M_{\mathrm{tet}}^{\circ}}
\newcommand{\Hshort}{\mathcal H_{\mathrm{short}}}
\newcommand{\Hrho}{\mathcal H_{\rho}}
\newcommand{\Mtet}{\mathcal M_{\mathrm{tet}}}
\newcommand{\MtetO}{\mathcal M_{B}^{O}}
\newcommand{\MtetSO}{\mathcal M_{B}^{SO}}

\begin{document}

\author{Santanu Antu, Charles F. Doran, Hal M. Haggard,\\ and Eric Pichon-Pharabod}
\date{}
\maketitle
\begin{center}
\small
Santanu Antu: Department of Applied Physics, Yale University, New Haven, CT 06520, USA.\\[3pt]
Charles F. Doran: Department of Mathematical and Statistical Sciences, University of Alberta, Edmonton, AB T6G 2G1, Canada; Center of Mathematical Sciences and Applications, Harvard University, Cambridge, MA 02138, USA.\\[3pt]
Hal M. Haggard: Physics Program, Bard College, Annandale-on-Hudson, NY 12504, USA; Perimeter Institute for Theoretical Physics, Waterloo, ON N2L 2Y5, Canada.\\[3pt]
Eric Pichon-Pharabod: Mathematical Institute, University of Oxford, Oxford OX2 6GG, United Kingdom.
\end{center}

\begin{center}
\small Accepted as Chapter 7 in a forthcoming World Scientific volume.
\end{center}

\begin{abstract}
Fixing four face areas leaves a two-dimensional tetrahedral shape space whose Gram determinant is the fourth power of Euclidean volume.  We complexify this geometry, distinguish the unoriented Gram quotient from its orientation double cover, and construct from the zero-volume cubic and its marked line an order-four cyclic K3 surface.  For a very general member, $\NS(X_B)\cong U\oplus D_4(-1)^{\oplus3}$, and the Gaussian transcendental periods form a complex three-ball.  We prove a cyclic-cover Torelli theorem identifying the moduli of smooth genus-one curves with a reduced unordered degree-three divisor with an arithmetic ball-quotient arrangement complement, and determine its explicit weighted-degree-twelve boundary.  The same K3 carries the tetrahedral volume fibration, three line-pencil channel fibrations and their Jacobians, and a saturated $D_4^{\oplus3}$ fibration organizing all three opposite-edge channels.  The degree-three reconstruction is the $W(B_4)\subset W(F_4)$ quotient, with triality on its three sheets; its Vinberg realization links the construction to four-qubit invariant theory.  Further comparisons place the tetrahedral cubic in the Painlev\'e VI normal cone and in the Albert--Freudenthal exceptional invariant hierarchy, while the real chambers retain the motivating quantum-tetrahedral interpretation.
\end{abstract}
\medskip
\centerline{\emph{For Brent}}
\vspace{6pt}

\section{Introduction}
\label{sec:introduction}

\subsection{The geometric problem}
A Euclidean tetrahedron may be encoded by its outward face-area vectors
\[
   N_1,N_2,N_3,N_4\in\RR^3,
   \qquad \sum_{i=1}^4N_i=0,
\]
with squared face areas $B_i=N_i\cdot N_i$; for nondegenerate data, Minkowski's reconstruction theorem recovers the tetrahedron up to translation \cite{Minkowski}.  Fixing the four squared face areas $B_i$ and quotienting by rotations gives the familiar real two-dimensional polygon space of tetrahedral shapes \cite{kapovich1996symplectic,Klyachko1994,hausmann1998cohomology}.  Its complexification is more naturally formulated in two stages.  The Gram matrix records a generic configuration only up to the full orthogonal group, whereas a choice of orientation retains the sign of the area-volume determinant.  We therefore distinguish
\[
  \MtetO
  :=\{(N_i)\in(\CC^3)^4:\ \textstyle\sum_iN_i=0,\ N_i\cdot N_i=B_i\}/O_3(\CC)
\]
from the oriented double cover
\[
  \MtetSO
  :=\{(N_i)\in(\CC^3)^4:\ \textstyle\sum_iN_i=0,\ N_i\cdot N_i=B_i\}/SO_3(\CC).
\]
On the generic locus their function fields satisfy
\[
   \CC(\MtetSO)=\CC(\MtetO)(\Delta_A),
   \qquad
   \Delta_A^2=D_{\mathrm{Gram}},
\]
where $D_{\mathrm{Gram}}$ is the Gram determinant and $\Delta_A$ is its signed square root.  This distinction is essential: the Gram equations live on the unoriented quotient, while the signed tetrahedral volume is a function on the oriented cover.

\begin{figure}[t]
\centering
\includegraphics[width=0.52\textwidth]{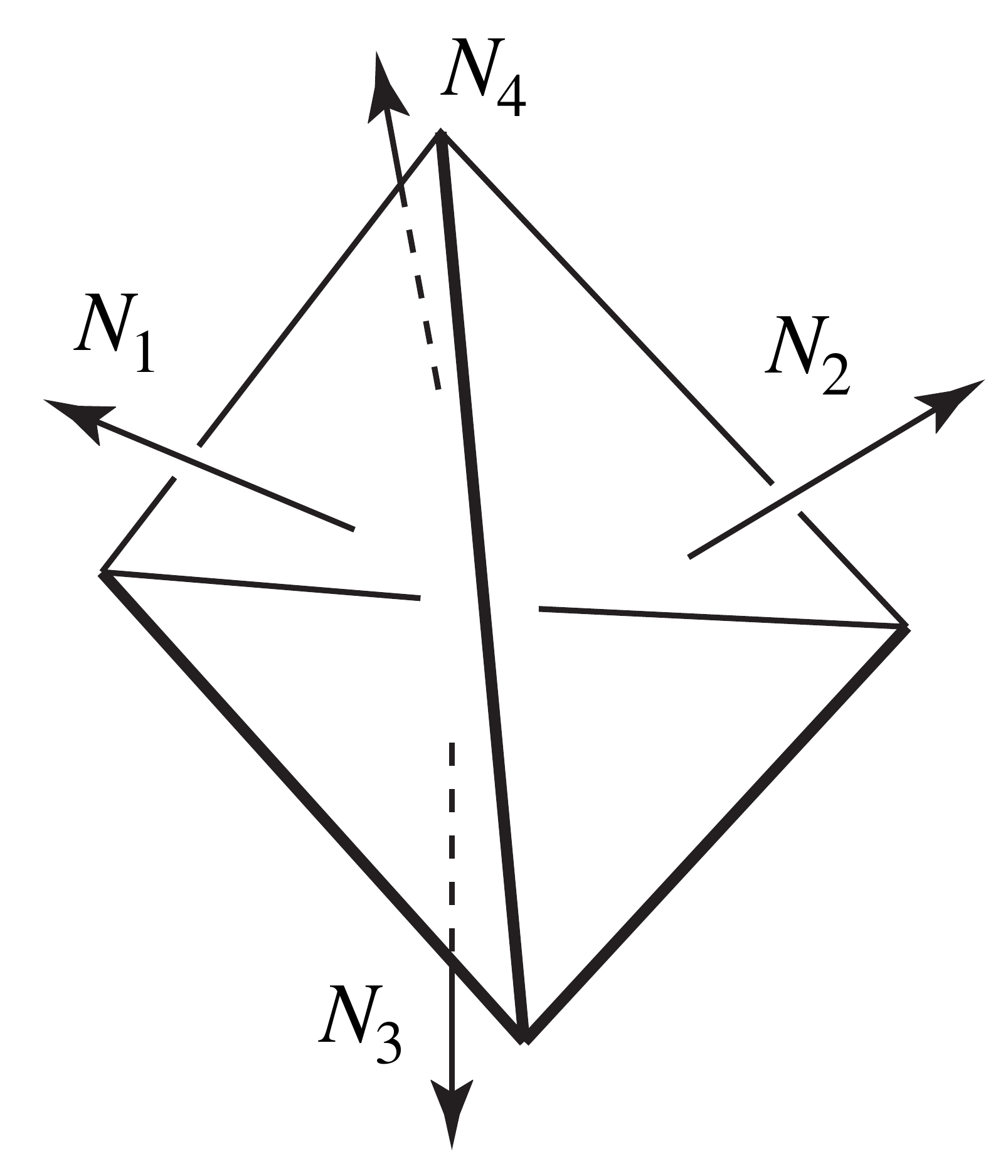}
\caption{A tetrahedron encoded by its four outward face-area vectors, with $\sum_iN_i=0$ and $B_i=N_i\cdot N_i$.}
\label{fig:area-vectors}
\end{figure}

Figure~\ref{fig:area-vectors} displays the face-area-vector encoding used throughout.  The moving Gram plane meets the rank-deficient locus in a canonical plane cubic $C_0$, the zero-volume tetrahedral cubic.  Together with a distinguished line $L$, this gives a quartic branch divisor $L+C_0$.  The cyclic cover
\[
     w^4=L C_0
\]
has only controlled rational double points for generic face-area data, and its minimal resolution is a K3 surface $X_B$ equipped with the purely non-symplectic automorphism $w\mapsto iw$.  This construction is the central object of the paper.

The real Euclidean and Lorentzian tetrahedral spaces occur as different real chambers of this complex algebraic geometry.  The complexification provides a common home for analytic continuation of volume and channel variables and organizes the elliptic curves, K3 surfaces, and arithmetic ball quotients arising from tetrahedral geometry.  Quantum tetrahedra and spin-network asymptotics provide an additional source of motivation for the fixed-area moduli problem.

\subsection{Main results}
The paper has three principal mathematical outputs.

\medskip\noindent
\fbox{\begin{minipage}{0.94\textwidth}
\textbf{Theorem A: cyclic-cover Torelli and the tetrahedral K3 lattice.}
The marked zero-volume cubic-line pair $(C_0,L)$ determines an order-four cyclic K3 surface $X_B$.  For very general fixed face-area data,
\[
     \NS(X_B)\cong U\oplus D_4(-1)^{\oplus3}.
\]
The order-four transcendental eigenspace is a Gaussian lattice of signature $(1,3)$.  The cyclic-cover period map identifies the moduli space of smooth genus-one curves with a reduced unordered divisor of degree three with the arithmetic quotient of the complement of the short-root mirrors in this complex three-ball.  The full cohomological action is obtained from the exact action on parabolic homology together with the geometric action on the elliptic trivial lattice.
\end{minipage}}

\medskip\noindent
\fbox{\begin{minipage}{0.94\textwidth}
\textbf{Theorem B: volume and channel elliptic frames.}
The K3 surface $X_B$ carries a tetrahedral volume fibration with $E_6$ frame and a distinct saturated elliptic fibration with frame $D_4^{\oplus3}$.  The latter simultaneously organizes the three opposite-edge channels and has, for very general tetrahedral data, singular-fiber configuration $3I_0^*+6I_1$.  The six nodal residual fibers are obtained geometrically from the six simple tangent directions in a marked plane-cubic projection.  The paper also constructs the three line-pencil genus-one channels and their Jacobians, whose reducible-fiber frame is of type $E_7$.
\end{minipage}}

\medskip\noindent
\fbox{\begin{minipage}{0.94\textwidth}
\textbf{Theorem C: reconstruction symmetry, discriminants, and triality.}
Let $A_i$ be signed face areas and $B_i=A_i^2$.  The signed-area space carries the reflection action of $W(F_4)$, while a squared-area tetrahedral marking retains a $W(B_4)$ frame.  The degree-three reconstruction cover is the quotient associated with
\[
       W(B_4)\subset W(F_4),
       \qquad [W(F_4):W(B_4)]=3.
\]
The short-root reflection divisor descends to the singular marked-cubic divisor $V(\Delta_{12})$, and the discriminant of the reconstruction cubic is a nonzero scalar multiple of $\Delta_{12}$.  The long-root divisor records channel-root collision inside the smooth moduli space.  The three reconstruction branches carry the canonical triality action on $W(F_4)/W(B_4)$ and, after a channel marking, are labeled by the three opposite-edge channels.
\end{minipage}}

\clearpage
The invariant quotient in Theorem~C also occurs in the invariant theory of four
qubits.  More precisely, the four-qubit representation is the order-two
Vinberg representation attached to the symmetric pair
$\mathfrak{so}_8\supset\mathfrak{so}_4\oplus\mathfrak{so}_4$; its
four-dimensional Cartan subspace has little Weyl group $W(D_4)$, and qubit
permutations enlarge the effective reflection group to $W(F_4)$
\cite{VinbergGradedLie,LuqueThibonFourQubits,ChterentalDjokovic}.  In
Proposition~\ref{prop:vinberg-four-qubit-identification} we give the explicit
coordinate and invariant comparison.  The previously known invariant quotient
is thereby separated from the new tetrahedral, cubic, and K3 geometry built
over it.

\subsection{The construction at a glance}
\begin{figure}[h]
\centering
\begin{tikzpicture}[node distance=8mm and 13mm,>=Latex,every node/.style={align=center}]
\node (vec) {face-area vectors $(N_i)$\\with fixed $B_i$};
\node (gram) [below=of vec] {unoriented Gram moduli $\MtetO$};
\node (orient) [right=of gram] {oriented cover $\MtetSO$\\$\Delta_A^2=D_{\mathrm{Gram}}$};
\node (pair) [below=of gram] {marked cubic-line pair $(C_0,L)$};
\node (cover) [below=of pair] {cyclic quartic cover $w^4=LC_0$};
\node (k3) [below=of cover] {minimal resolution $X_B$};
\node (vol) [below left=of k3] {volume frame\\$E_6$};
\node (sat) [below right=of k3] {saturated frame\\$D_4^{\oplus3}$};
\draw[->] (vec)--(gram);
\draw[->] (gram)--(orient);
\draw[->] (gram)--(pair);
\draw[->] (pair)--(cover);
\draw[->] (cover)--(k3);
\draw[->] (k3)--(vol);
\draw[->] (k3)--(sat);
\end{tikzpicture}
\caption{Logical structure of the tetrahedral construction, from fixed face-area vectors to the volume and saturated elliptic frames on $X_B$.}
\label{fig:construction-at-a-glance}
\end{figure}
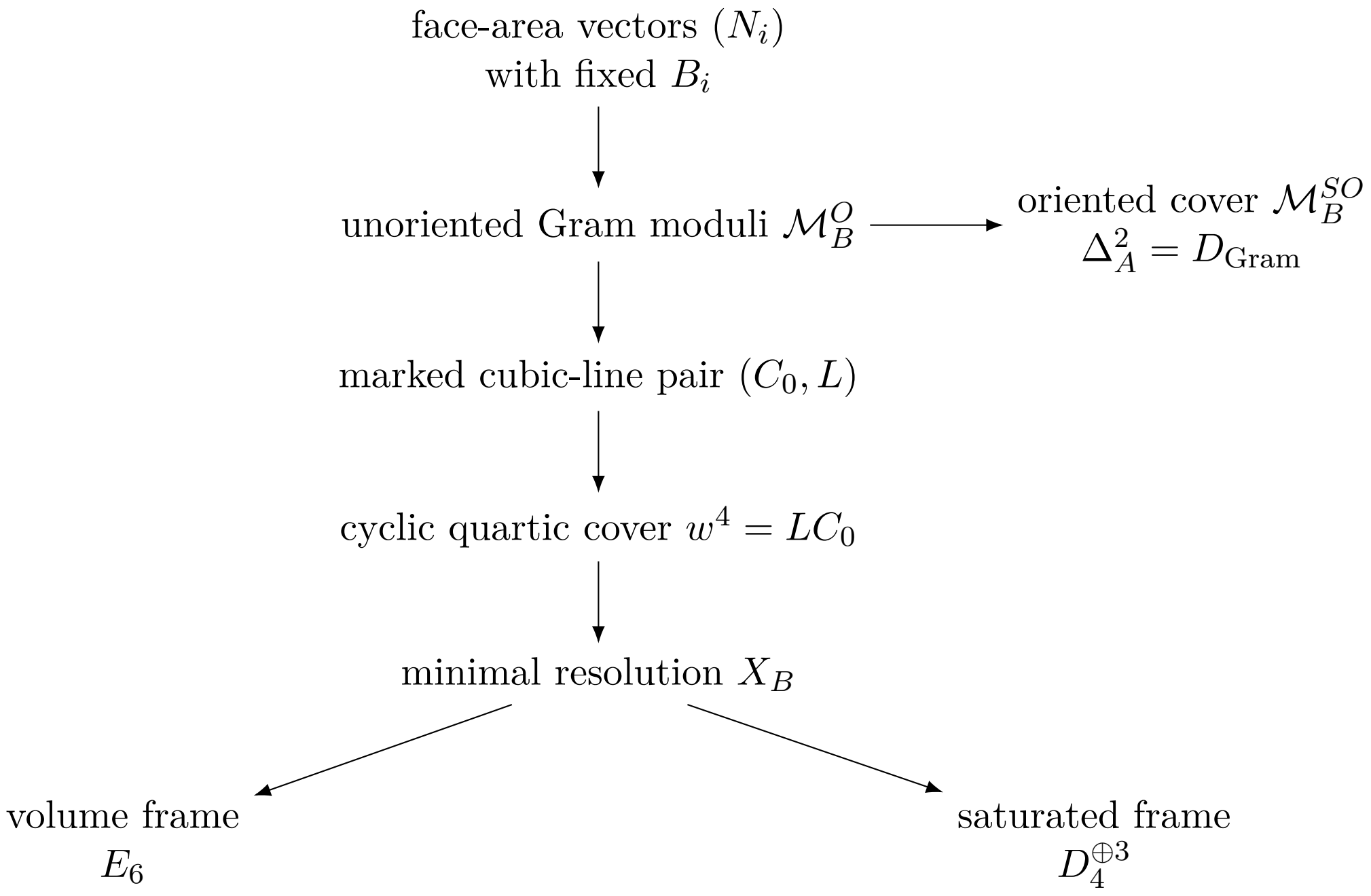

The logical order of the construction is summarized in Figure~\ref{fig:construction-at-a-glance}.

The construction uses two successive covers.  The oriented double cover remembers the sign of tetrahedral volume, and the cyclic degree-four cover of the plane is branched over $L+C_0$.

\subsection{The elliptic structures}
Several genus-one or elliptic fibrations occur on the same K3 surface.  We use the standard conventions for Kodaira fibers, Jacobian fibrations, and Weierstrass models \cite{MirandaBasicTheory,SilvermanAdvanced}.  Their roles are summarized in Table~\ref{tab:elliptic-structures}.
\begin{table}[ht]
\small
\renewcommand{\arraystretch}{1.15}
\tbl{The three elliptic structures on $X_B$ and their geometric roles.}{%
\begin{tabular}{@{}p{0.18\textwidth}p{0.24\textwidth}p{0.19\textwidth}p{0.28\textwidth}@{}}
\toprule
\textbf{structure} & \textbf{construction} & \textbf{generic configuration} & \textbf{geometric role}\\
\midrule
volume fibration & tetrahedral Gram determinant & $IV^*+16I_1$ & volume coordinate;\newline $E_6$ frame\\
line-pencil channels & pencils through the three points of $L\cap C_0$ & Jacobian frame $E_7$ & individual opposite-\newline edge channels\\
saturated fibration & primitive nef class in the saturated branch lattice & $3I_0^*+6I_1$ & simultaneous\newline $D_4^{\oplus3}$ channel frame\\
\bottomrule
\end{tabular}}
\label{tab:elliptic-structures}
\end{table}

Each line pencil isolates one marked channel.  The saturated fibration is the global K3-level structure in which the three $D_4$ configurations appear together, and its residual $6I_1$ configuration is obtained geometrically in Section~\ref{subsec:saturated-residual-fibers} from the associated plane-cubic projection.

\subsection{Notation and conventions}
Table~\ref{tab:notation} collects the notation used throughout.
\begin{table}[ht]
\small
\renewcommand{\arraystretch}{1.12}
\tbl{Notation and conventions used throughout the chapter.}{%
\begin{tabular}{@{}p{0.19\textwidth}p{0.67\textwidth}@{}}
\toprule
\textbf{symbol} & \textbf{meaning}\\
\midrule
$N_i$ & outward face-area vectors, satisfying $\sum_iN_i=0$\\
$A_i$ & signed face areas; the natural coordinates for the $W(F_4)$ action\\
$B_i=A_i^2$ & squared face areas; the coefficients visible in the Gram construction\\
$\MtetO,\MtetSO$ & fixed-$B$ unoriented Gram quotient and its oriented double cover\\
$\Mtet$ & unlabelled squared-area parameter space $\PP(1,2,3,4)$\\
$\Mtetopen$ & open tetrahedral reconstruction cover over smooth transverse marked cubics\\
$D=D_{\mathrm{Gram}}$ & common principal Gram determinant; the zero-volume coordinate\\
$\Delta_A$ & signed square root of $D$ on the oriented cover\\
$\mathcal V=4D$ & normalized volume coordinate used in the elliptic formulas\\
$\Delta_{\mathrm{Weierstrass}}$ & discriminant of a Weierstrass model; never identified with $D$\\
$X,Y,Z$ & pair-sum coordinates associated with the three opposite-edge channels\\
$C_0$ & zero-volume plane cubic\\
$L$ & distinguished line completing the quartic branch divisor $L+C_0$\\
$\Mstackoneparthree,\Moneparthree$ & stack and coarse moduli space of a smooth genus-one curve\newline with a reduced unordered divisor of degree three\\
$\overline{\Moneparthree}$ & weighted-projective compactification $\PP(1,3,4,6)$\\
$\Delta_{12}$ & weighted-degree-twelve marked-cubic discriminant;\newline the short-root and reconstruction branch divisor\\
$\Hshort$ & Dolgachev--Kond\=o eigenperiod discriminant arrangement;\newline the arithmetic lift of $V(\Delta_{12})$\\
$X_B$ & minimal resolution of the cyclic cover $w^4=LC_0$\\
$F_{\mathrm{vol}},F_{\mathrm{ch}},F_0$ & fiber classes of the volume, line-pencil channel, and saturated fibrations\\
\bottomrule
\end{tabular}}
\label{tab:notation}
\end{table}

All lattice statements use the convention that root lattices occurring in $\NS(X_B)$ are negative definite.  We distinguish a genus-one fibration from its Jacobian whenever a section has not yet been exhibited.  Likewise, linear unitary groups, their quotients by central scalars, and effective projective actions are recorded separately.

\subsection{Relation to quantum tetrahedra and further structures}
A four-valent spin-network node is interpreted semiclassically as a tetrahedron: the adjacent spins prescribe face areas and the intertwiner records the remaining shape degrees of freedom.  This motivates the fixed-area moduli problem, the volume elliptic curve, and the three opposite-edge channel variables studied here \cite{RovelliSmolin,baez1999quantum,Barbieri,bianchi2011polyhedra,bianchi2011discreteness,bianchi2012bohr,LivineSpeziale}.  The complex geometry provides a natural setting for analytic continuation and semiclassical asymptotics of $6j$-symbols and related quantum invariants \cite{roberts1999classical,aquilanti2012semiclassical}; recent spinfoam tunneling calculations make this perspective particularly pertinent \cite{dona2024tunneling,dona2025spinfoam}.

Several further structures arise from the same tetrahedral cubic.  Near the trivial character of the four-punctured-sphere character variety, it is the first residual equation in the normal cone of the Fricke family; signed face areas become exponent-normal coordinates and the Regge reflection becomes the Okamoto symmetry of Painlev\'e VI.  The same cubic is a triality slice of the Albert norm, while the branch quartic of the cyclic K3 is a one-sided slice of the Freudenthal quartic.  The Vinberg Cartan description identifies the $F_4/B_4$ reconstruction quotient with the permutation-symmetric four-qubit quotient.  On the birational side, the edge-frame Cremona model, Rudenko's rational elliptic surfaces, the weak degree-two del Pezzo surface, and the tetrahedral Landau--Ginzburg model provide complementary realizations of the volume and channel geometry.  Section~\ref{sec:rooted} assembles the exact local cyclic-cover identities into a root-stack interpretation and states the remaining global smoothing problem as a conjecture.

\subsection{Organization of the paper}
Section~\ref{sec:gram} develops the fixed-area Gram geometry, the tetrahedral cubic, and the orientation double cover.  It defines the stack and coarse moduli space of a smooth genus-one curve with a reduced unordered divisor of degree three, derives the explicit weighted-degree-twelve boundary, separates the short- and long-root reflection divisors, and proves that the reconstruction cubic realizes the degree-three quotient $W(B_4)\subset W(F_4)$.  The section also explains the Vinberg/four-qubit realization, the Painlev\'e VI normal-cone comparison, and the Albert--Freudenthal triality slice.

Section~\ref{sec:k3ball} constructs the cyclic quartic K3 surface, distinguishes its complete square-four linear system from the invariant quotient subsystem, determines the generic N\'eron--Severi and Gaussian transcendental lattices, and proves the cyclic-cover Torelli theorem and the exact arithmetic ball-quotient arrangement complement.  Section~\ref{sec:real-tetrahedral-meaning} returns to real edge, volume, and channel coordinates and compares the face-area construction with Rudenko's length--angle theory.  Section~\ref{sec:channel} constructs the three line-pencil channel fibrations, their Jacobians, the saturated $D_4^{\oplus3}$ fibration, and the volume fibration, including their singular fibers and incidence dictionary.  Section~\ref{sec:dt} relates the cyclic K3 to the weak del Pezzo, Landau--Ginzburg, and Doran--Thompson mirror constructions.  Section~\ref{sec:rooted} gives the root-stack interpretation and isolates its global smoothing statement as Conjecture~\ref{conj:root-stack-smoothing}.  Section~\ref{sec:conclusion} summarizes the unified geometric picture.  The appendices collect the edge-frame Cremona calculation, Kirchhoff and Weierstrass formulas, and the exact computational certificates for lattices, periods, monodromy, discriminant actions, area permutations, and triality.

\section{Signed face areas, Gram geometry, and the tetrahedral elliptic curve}
\label{sec:gram}

\subsection{Area-vector moduli, orthogonal quotients, and the moving Gram plane}
\label{subsec:moving-gram-plane}
Fix $B=(B_1,B_2,B_3,B_4)$ and let
\[
  \mathscr A_B=
  \left\{(N_1,\ldots,N_4)\in(\CC^3)^4:
  \sum_iN_i=0,
  \ N_i\cdot N_i=B_i\right\}.
\]
The vectors $N_i$ are complexified face-area vectors.  Retaining the notation introduced in Section~\ref{sec:introduction}, the two fixed-area quotients are
\[
  \MtetO=\mathscr A_B/O_3(\CC),
  \qquad
  \MtetSO=\mathscr A_B/SO_3(\CC).
\]
The first remembers only Gram data.  The second also remembers the orientation character and is generically a double cover of the first.  Throughout this section, statements formulated solely in Gram coordinates belong naturally to $\MtetO$; the signed quantity $\Delta_A$ belongs to $\MtetSO$.

Write $x_{ij}=N_i\cdot N_j$, for $i<j$, for the off-diagonal Gram coordinates.  The full Gram matrix is
\[
G=
\begin{pmatrix}
B_1&x_{12}&x_{13}&x_{14}\\
x_{12}&B_2&x_{23}&x_{24}\\
x_{13}&x_{23}&B_3&x_{34}\\
x_{14}&x_{24}&x_{34}&B_4
\end{pmatrix}.
\]
The closure relation $N_1+N_2+N_3+N_4=0$ is equivalent to saying that every row and every column of $G$ sums to zero: $B_i+\sum_{j\ne i}x_{ij}=0$ for $i=1,\ldots,4$.  Thus, for fixed squared face areas $B_i$, the six coordinates $x_{ij}$ lie on the affine two-plane cut out by
\[
\begin{aligned}
B_1+x_{12}+x_{13}+x_{14}&=0,\\
x_{12}+B_2+x_{23}+x_{24}&=0,\\
x_{13}+x_{23}+B_3+x_{34}&=0,\\
x_{14}+x_{24}+x_{34}+B_4&=0.
\end{aligned}
\]
Equivalently, using $N_4=-(N_1+N_2+N_3)$, one may solve
\[
x_{14}=-B_1-x_{12}-x_{13},
\quad
x_{24}=-B_2-x_{12}-x_{23},
\quad
x_{34}=-B_3-x_{13}-x_{23}.
\]
Projectively, after homogenizing by a coordinate $T$, this is a moving projective two-plane $\Pi_B\subset\PP^6$, with homogeneous coordinates $T,x_{12},x_{13},x_{14},x_{23},x_{24},x_{34}$.

\begin{lemma}[Gram quotient and orientation cover]
\label{lem:gram-orientation-cover}
Let $\mathscr A_B^{(3)}\subset\mathscr A_B$ be the locus on which the vectors $N_i$ span $\CC^3$, equivalently the locus on which a principal $3\times3$ Gram minor is nonzero.  Then:
\begin{enumerate}
\item the Gram map identifies the geometric quotient $\mathscr A_B^{(3)}/O_3(\CC)$ with the corresponding open subset of the affine Gram plane;
\item the natural map
\[
  \mathscr A_B^{(3)}/SO_3(\CC)
  \longrightarrow
  \mathscr A_B^{(3)}/O_3(\CC)
\]
is an \'etale double cover;
\item if
\[
  \Delta_A:=N_1\cdot(N_2\times N_3),
\]
then its function field is obtained by adjoining $\Delta_A$, with
\[
  \Delta_A^2=D,
\]
where $D$ is the common principal $3\times3$ Gram minor.
\end{enumerate}
The involution of this double cover is induced by any element of $O_3(\CC)\setminus SO_3(\CC)$ and sends $\Delta_A$ to $-\Delta_A$.
\end{lemma}

\begin{proof}
For two spanning triples with the same Gram matrix, the linear map carrying one ordered triple to the other preserves the bilinear form, hence lies in $O_3(\CC)$.  This proves the first assertion.  Since $O_3(\CC)/SO_3(\CC)\cong\{\pm1\}$ and a spanning configuration has trivial stabilizer in $O_3(\CC)$, the second quotient is a free degree-two cover over the rank-three locus.  Finally, the scalar triple product changes by the determinant character under $O_3(\CC)$, and the Gram determinant identity gives $\Delta_A^2=D$.
\end{proof}

The rank-two locus $D=0$ is the zero-volume boundary.  After normalization, the finite morphism obtained by adjoining $\Delta_A$ extends across this divisor as a double cover branched along $D=0$ (and possibly along boundary components introduced by a chosen compactification).  We therefore use the phrase \emph{orientation double cover} for this normalized extension, while retaining the \'etale description on the rank-three open locus.

Since $G$ has row sum zero, $\det G=0$ identically, and the meaningful determinant is any principal $3\times3$ minor.  The row-sum-zero condition makes the four principal minors equal.  We denote their common value by $D$; explicitly,
\[
D=
 \det
 \begin{pmatrix}
 B_1&x_{12}&x_{13}\\
 x_{12}&B_2&x_{23}\\
 x_{13}&x_{23}&B_3
 \end{pmatrix}
 =\bigl(N_1\cdot(N_2\times N_3)\bigr)^2.
\]
Thus $D$ is a regular function on the unoriented quotient $\MtetO$, whereas $\Delta_A$ is a regular function only on the oriented cover $\MtetSO$.  Their relation to ordinary Euclidean volume is collected in Remark~\ref{rem:euclidean-volume-normalization}.

In the full Gram-coordinate space, the same cubic is the Kirchhoff polynomial of the dual graph of the tetrahedron.  More precisely, if $K_4^\vee$ is the dual complete graph on the four faces, then, with our sign convention for Gram off-diagonal entries,
$D=-\operatorname{Kir}_{K_4^\vee}(x_{ij})$.
We recall the explicit spanning-tree expansion in Appendix~\ref{app:kirchhoff-weierstrass}; see, for example, the matrix-tree theorem in \cite{BiggsGraphTheory}.  Consequently, for fixed $B$, the tetrahedral elliptic curve is obtained by slicing a universal Kirchhoff cubic by the moving affine two-plane determined by the fixed face areas.  This construction takes place first on the unoriented Gram quotient; its pullback to the orientation cover is obtained by adjoining $\Delta_A$.

This full Gram-coordinate presentation is used again in Appendix~\ref{sec:edgeframe}.  The edge-frame and sextic-normal realization naturally involve all six $x_{ij}$, with the three pair-sum coordinates introduced next providing the primary tetrahedral chart.

\subsection{Pair-sum coordinates}
\label{subsec:pairsum}
For explicit formulas we pass from the six off-diagonal Gram coordinates to the three channel, or pair-sum, variables
\[
  X=(N_1+N_2)^2=(N_3+N_4)^2,
\]
\[
  Y=(N_2+N_3)^2=(N_1+N_4)^2,
  \qquad
  Z=(N_1+N_3)^2=(N_2+N_4)^2.
\]
Thus
\[
  X=B_1+B_2+2x_{12},\quad
  Y=B_2+B_3+2x_{23},\quad
  Z=B_1+B_3+2x_{13},
\]
and closure gives the single linear relation
\[
  X+Y+Z=\sigma_1:=B_1+B_2+B_3+B_4.
\]
Set
\[
  v_1=B_1B_2+B_3B_4,
  \quad
  v_2=B_2B_3+B_1B_4,
  \quad
  v_3=B_1B_3+B_2B_4,
\]
and let $\sigma_3=\sum_{i<j<k}B_iB_jB_k$.

\begin{proposition}[The tetrahedral cubic]
\label{prop:tetrahedral-cubic-normalization}
With $D$ denoting the principal $3\times3$ Gram determinant and $\mathcal V:=4D$, the fixed-area, fixed-volume plane cubic is
\[
  X+Y+Z=\sigma_1,
  \qquad
  XYZ-v_1X-v_2Y-v_3Z+2\sigma_3=\mathcal V.
\]
Equivalently,
\[
  4D=XYZ-v_1X-v_2Y-v_3Z+2\sigma_3.
\]
For generic $(B,\mathcal V)$ this curve is smooth of genus one.
\end{proposition}

\begin{proof}
Substitute
\[
  x_{12}=\frac{X-B_1-B_2}{2},\quad
  x_{13}=\frac{Z-B_1-B_3}{2},\quad
  x_{23}=\frac{Y-B_2-B_3}{2}
\]
into the principal Gram determinant and use $X+Y+Z=\sigma_1$.  Direct expansion gives the displayed identity, including the normalization factor $4$.  Smoothness holds off the usual discriminant hypersurface.
\end{proof}

\begin{remark}[Euclidean volume normalization]
\label{rem:euclidean-volume-normalization}
On the real Euclidean locus, with $N_i$ the usual oriented face-area vectors,
\[
  N_1\cdot(N_2\times N_3)=\pm\frac92\operatorname{Vol}_{\mathrm{Euc}}^2,
  \qquad
  \mathcal V=4D=81\operatorname{Vol}_{\mathrm{Euc}}^4.
\]
Thus $\mathcal V$ is a normalized fourth-power volume coordinate.  On the positive real branch of $\mathcal V=t^4$, one has $t=3\operatorname{Vol}_{\mathrm{Euc}}$.
\end{remark}

\subsection{The marked zero-volume cubic}
Homogenize the zero-volume member in the compactified Gram plane $\Pi_B\simeq\PP^2$.  Since $\mathcal V=4D$, the conditions $D=0$ and $\mathcal V=0$ define the same zero-volume cubic $C_0$, given by
\[
  X+Y+Z=\sigma_1T,\qquad
  XYZ-v_1XT^2-v_2YT^2-v_3ZT^2+2\sigma_3T^3=0.
\]
Let \(L=\{T=0\}\).  Then \(P_B=C_0\cap L=\{P_X,P_Y,P_Z\}\) is an unordered triple of marked points.  The three points correspond to the three pair partitions of the four face normals.

\begin{definition}[The moduli of an elliptic curve with an unordered triple]
\label{def:M13}
Let
\[
 \Mstackoneparthree:=[\mathcal M_{1,3}/S_3]
\]
be the Deligne--Mumford stack of smooth genus-one curves equipped with a
reduced unordered effective divisor of degree three.  Thus an object is a
pair
\[
 (C,D),\qquad D=P_1+P_2+P_3,
\]
with the $P_i$ pairwise distinct, and morphisms preserve the divisor as an
unordered set.  We write $\Moneparthree$ for its coarse moduli space.
Equivalently, the complete linear system $|D|$ embeds $C$ as a smooth plane
cubic and realizes $D$ as the transverse intersection with a line; hence
$\Moneparthree$ is the coarse moduli space of projective equivalence classes
of transverse pairs $(C,L)$ with $C\subset\PP^2$ a smooth cubic and $L$ a
line.
\end{definition}

\begin{proposition}
\label{prop:tetrahedral-marked-cubic}
For every $B$ for which $C_0$ is smooth and $L\cap C_0$ is reduced, the pair
$(C_0,L)$ defines a point of $\Moneparthree$.
\end{proposition}

\begin{proof}
The divisor $P_B=C_0\cap L$ consists of the three pair-partition points
$P_X,P_Y,P_Z$.  Smoothness of $C_0$ and transversality of $L$ place the pair
in the moduli problem of Definition~\ref{def:M13}.
\end{proof}

\subsection{The volume pencil}
\label{subsec:volume-pencil-early}
The Gram determinant $D$ defines the natural unoriented volume coordinate on $\mathcal M_B^O$, while the channel equation is normalized by $\mathcal V=4D$.  Pulling the pencil back to $\mathcal M_B^{SO}$ amounts to the quadratic base change $D=\Delta_A^2$.  This gives a natural elliptic pencil before any mirror-symmetry interpretation is introduced.  In the compactified Gram plane the fixed-$B$ cubic pencil is
\[
  C_D:\quad C_0-4DL^3=0,
  \qquad\Longleftrightarrow\qquad C_0-\mathcal V L^3=0.
\]
Its base scheme is the vanishing locus
\(V(C_0,L^3)\),
which has length three at each of the three points of $P=C_0\cap L$.  Blowing up this length-nine base scheme gives a rational elliptic surface
\(R_O:=\Bl_{V(C_0,L^3)}\Pi_B\longrightarrow \PP^1_D\).
Here and below, \(\Bl_{V(C_0,L^3)}\) denotes the resolved blowup of the base ideal \((C_0,L^3)\).  Equivalently, at each point of \(C_0\cap L\) it is the standard sequence of three successive infinitely near blowups resolving the cubic pencil.  Thus the notation records the complete length-nine base scheme of the pencil.

The factor $4$ fixes the convention that $D$ is the actual Gram minor while preserving the same base line.
For generic $B$, the finite discriminant has four simple roots, hence four nodal fibers.  The fiber over $D=\infty$ is represented by the triple line $L^3$ and resolves to a Kodaira fiber of type $IV^*$.  Thus the fiber configuration is \(R_O\colon IV^*+4I_1\).
This rational elliptic surface is attached to the unoriented Gram coordinate $D$.  Its quadratic pullback along $D=\Delta_A^2$ is the oriented volume-base family.  Section~\ref{sec:dt} places this family, the weak del Pezzo double cover $y^2=LC_0$, and the cyclic K3 cover $w^4=LC_0$ in one cover tower.

\subsection{Regge--Okamoto signed face-area symmetry and the tetrahedral cover of $\Moneparthree$}
\label{subsec:tet-cover}
The preceding constructions attach to fixed-area tetrahedral data a marked cubic-line pair.  We now record the converse statement needed later: a generic marked pair determines a finite set of tetrahedral squared-area realizations, forming a natural degree-three tetrahedral cover of $\Moneparthree$.

Let
\[
 \Mtet:=\PP(1,2,3,4)_{[\sigma_1:\sigma_2:\sigma_3:\sigma_4]}
 \cong \PP^3_B/S_4
\]
be the parameter space of unlabelled squared face-area data, modulo common scaling.  This space parametrizes the coefficient quadruple $\{B_i\}$ modulo scaling and permutation.  For fixed $B$, the shape quotients remain $\mathcal M_B^O$ and $\mathcal M_B^{SO}$.  The construction above gives a rational map
\(\Phi:\Mtet\dashrightarrow \Moneparthree\).

\begin{lemma}[Tetrahedral normal form]
\label{lem:tetrahedral-normal-form}
Let $(C,L,\{P_1,P_2,P_3\})$ be a smooth plane cubic together with a line $L$ meeting $C$ in the reduced unordered triple $\{P_1,P_2,P_3\}$.  After choosing an ordering of the three points, there are affine coordinates $X,Y,Z,T$ with \(L=\{T=0\}\) and \(X+Y+Z=\sigma_1T\), and a representative of the cubic equation of the form
\(XYZ-v_1XT^2-v_2YT^2-v_3ZT^2+2\sigma_3T^3=0\).
The representative is unique only modulo adding a multiple of the plane equation
\(T^2(X+Y+Z-\sigma_1T)\).
Consequently the intrinsic marked-cubic coordinates are the common-shift-invariant combinations described in Proposition~\ref{prop:normal-form-invariant-reconstruction}.
\end{lemma}

\begin{proof}
Choose coordinates on $L$ so that the three ordered points are the three coordinate directions cut out by $X=0$, $Y=0$, and $Z=0$ on the line $X+Y+Z=0$.  On the affine chart $T=1$ write the plane as
\(x+y+z=\sigma_1\).
After multiplying the defining equation by a nonzero scalar, a cubic meeting $L$ in these three points has leading cubic part at infinity exactly $-x^2y-xy^2$.  Thus the affine equation has the form
\(-x^2y-xy^2+q_2(x,y)+q_1(x,y)+q_0=0\).
The affine translation $(x,y)\mapsto(x+a,y+b)$ changes the quadratic part by the degree-two component of
\(- (x+a)^2(y+b)-(x+a)(y+b)^2 + x^2y+xy^2\),
namely
\((a,b)\longmapsto -b x^2-2(a+b)xy-a y^2\).
This map has rank two.  Hence two independent quadratic coefficients can be killed.  The remaining quadratic datum is recorded by writing the affine plane as $x+y+z=\sigma_1$, or equivalently by the homogeneous relation $X+Y+Z=\sigma_1T$.  With this normalization the cubic can be represented as
\(XYZ+T^2(\alpha_1X+\alpha_2Y+\alpha_3Z)+\alpha_0T^3=0\).
Writing $\alpha_i=-v_i$ and $\alpha_0=2\sigma_3$ gives the displayed form.

There is one further common-shift ambiguity.  Adding
\(\lambda T^2(X+Y+Z-\sigma_1T)\)
does not change the cubic on the plane, but replaces
\[
  v_i\longmapsto v_i-\lambda,
  \qquad
  \sigma_3\longmapsto \sigma_3-\frac{\lambda\sigma_1}{2}.
\]
Thus only common-shift-invariant combinations of the $v_i$ and $\sigma_3$ are intrinsic to the marked cubic.  This is the normal-form ambiguity removed in the reconstruction below.  The remaining finite ambiguity is the permutation of the three ordered points on $L$.
\end{proof}

\begin{proposition}[Regge--Okamoto symmetry on signed face areas]
\label{prop:regge-okamoto-cubic}
Let $A_i$ be signed face areas, let $B_i=A_i^2$, and set
\[
  R(A_i)=A_i-\frac12(A_1+A_2+A_3+A_4).
\]
Let
\[
  v_1=B_1B_2+B_3B_4,
  \qquad
  v_2=B_2B_3+B_1B_4,
  \qquad
  v_3=B_1B_3+B_2B_4,
\]
and let
\[
  N=XYZ-v_1XT^2-v_2YT^2-v_3ZT^2+2\sigma_3T^3.
\]
Then $R$ preserves $\sigma_1=\sum_iB_i$.  Moreover there is a common shift
\[
\begin{aligned}
\Delta={}&\frac18
(A_1-A_2-A_3+A_4)
(A_1-A_2+A_3-A_4)\\
&\times
(A_1+A_2-A_3-A_4)
(A_1+A_2+A_3+A_4)
\end{aligned}
\]
such that
\[
  v_i\circ R=v_i+\Delta\qquad (i=1,2,3),
  \qquad
  \sigma_3\circ R=\sigma_3+\frac12\sigma_1\Delta.
\]
Consequently
\[
  N\circ R=N-\Delta T^2(X+Y+Z-\sigma_1T).
\]
In particular, $R$ preserves the plane cubic cut out by $N=0$ on the Gram plane
$X+Y+Z=\sigma_1T$.
\end{proposition}

\begin{proof}
The transformation $R$ is the reflection in the half-sum root
$\frac12(1,1,1,1)$.  It is therefore one of the extra reflections which, together with signed permutations, enlarges $W(B_4)$ to $W(F_4)$.  The displayed identities are obtained by direct expansion.  The point is that the same quartic correction $\Delta$ is added to each of the three pair resolvents $v_i$, while the correction to $\sigma_3$ is exactly $\sigma_1\Delta/2$.  Hence the transformed normal-form representative differs from the original one by a multiple of the Gram-plane equation.  By Lemma~\ref{lem:tetrahedral-normal-form}, this common-shift ambiguity does not change the marked plane cubic.
\end{proof}

The Regge--Okamoto reflection is one of the additional short-root reflections that enlarge the signed-permutation group $W(B_4)$ to $W(F_4)$.  The reconstruction cover is therefore most naturally derived from the Chevalley quotients of these reflection groups.  This invariant-theoretic statement is the structural source of the degree-three map; the four-qubit interpretation below supplies a concrete Vinberg realization of the same quotient.

\begin{proposition}[The $F_4/B_4$ invariant-theoretic origin of the reconstruction]
\label{prop:f4-b4-invariant-reconstruction}
Let $A_1,\ldots,A_4$ be signed face areas, with squared face areas $B_i=A_i^2$, and let
\[
  \sigma_k=e_k(B_1,B_2,B_3,B_4).
\]
The Weyl group $W(B_4)$ acts by signed permutations of the $A_i$, and
\[
  \CC[A_1,A_2,A_3,A_4]^{W(B_4)}
  =\CC[\sigma_1,\sigma_2,\sigma_3,\sigma_4].
\]
Define the three opposite-pair resolvents
\[
  v_1=B_1B_2+B_3B_4,
  \qquad
  v_2=B_2B_3+B_1B_4,
  \qquad
  v_3=B_1B_3+B_2B_4,
\]
and set
\[
  u_i=v_i-\frac{\sigma_2}{3},
  \qquad
  p=u_1u_2+u_1u_3+u_2u_3,
  \qquad
  q=u_1u_2u_3,
\]
\[
  \tau=\sigma_3-\frac{\sigma_1\sigma_2}{6}.
\]
Then
\[
  \CC[A_1,A_2,A_3,A_4]^{W(F_4)}
  =\CC[\sigma_1,\tau,p,q].
\]
Consequently the generically degree-three map of compact invariant quotients
\[
  \Mtet=\PP(1,2,3,4)_{[\sigma_1:\sigma_2:\sigma_3:\sigma_4]}
  \dashrightarrow
  \overline{\Moneparthree}
  :=\PP(1,3,4,6)_{[\sigma_1:\tau:p:q]}
\]
is the projectivized Chevalley quotient for the standard index-three inclusion
$W(B_4)\subset W(F_4)$.  The three inverse branches are canonically the three
$B_4$-markings inside one $F_4$-symmetric marked cubic-line object.  A
tetrahedral channel marking labels these branches by the three opposite-edge
channels.
\end{proposition}

\begin{proof}
The first invariant-ring statement is the standard Chevalley--Shephard--Todd description of the invariant ring of the hyperoctahedral reflection group: signed permutations of the $A_i$ have polynomial invariants generated by the elementary symmetric functions in $A_i^2=B_i$ \cite[Sections~3.7 and~3.12]{HumphreysReflection}.  For the second statement, take the standard Hadamard transformation $h$, equivalently the half-sum reflection of Proposition~\ref{prop:regge-okamoto-cubic} composed with signed permutations.  Together with $W(B_4)$ it generates $W(F_4)$ in the usual realization of the $F_4$ Weyl group \cite[Section~2.13]{HumphreysReflection},
\[
\begin{aligned}
  h(A_1,A_2,A_3,A_4)=\frac12\big(&A_1+A_2+A_3+A_4,
   A_1+A_2-A_3-A_4,\\
  &A_1-A_2+A_3-A_4,
   A_1-A_2-A_3+A_4\big).
\end{aligned}
\]
A direct expansion gives
\[
  \sigma_1\circ h=\sigma_1,
  \qquad
  \tau\circ h=\tau,
  \qquad
  p\circ h=p,
  \qquad
  q\circ h=q.
\]
Thus $\sigma_1,\tau,p,q$ are $W(F_4)$-invariants.  Their degrees in the
signed face-area variables $A_i$ are $2,6,8,12$, the fundamental degrees of
$W(F_4)$; their product is $1152=|W(F_4)|$.  In the $B$-weight convention
these become $1,3,4,6$.  Direct differentiation gives the exact Jacobian
factorization
\[
\begin{aligned}
 \det\frac{\partial(\sigma_1,\tau,p,q)}
 {\partial(A_1,A_2,A_3,A_4)}
 ={}&-\frac83
 \prod_{i=1}^4A_i
 \prod_{1\le i<j\le4}(A_i-A_j)(A_i+A_j)\\
 &\times
 \prod_{\epsilon_2,\epsilon_3,\epsilon_4=\pm1}
 (A_1+\epsilon_2A_2+\epsilon_3A_3+\epsilon_4A_4).
\end{aligned}
\]
This is, up to the displayed scalar, the product of the positive roots of
$F_4$, so the four invariants are algebraically independent.  Chevalley's
theorem therefore gives
\(\CC[A]^{W(F_4)}=\CC[\sigma_1,\tau,p,q]\).  Since
$[W(F_4):W(B_4)]=3$, the induced quotient from the $W(B_4)$-invariant space
to the $W(F_4)$-invariant space is generically of degree three.  The three
cosets $W(F_4)/W(B_4)$ are the three possible tetrahedral markings over a
fixed $F_4$-invariant point.
\end{proof}

\paragraph{Vinberg Cartan subspace and four-qubit realization.}
The preceding Chevalley quotient is intrinsic to the reflection groups.  Vinberg's theory explains why the same invariant degrees and Weyl groups occur in a linear representation: the signed-area space is a Cartan subspace of an order-two graded Lie algebra, and the four-qubit representation is the corresponding isotropy representation.  The next proposition records this realization and separates the fundamental Vinberg structure from its four-qubit application.

\begin{proposition}[Vinberg Cartan subspace and four-qubit realization]
\label{prop:vinberg-four-qubit-identification}
Consider the order-two grading
\[
 \mathfrak{so}_8=\mathfrak g_0\oplus\mathfrak g_1,
 \qquad
 \mathfrak g_0\cong\mathfrak{so}_4\oplus\mathfrak{so}_4,
 \qquad
 \mathfrak g_1\cong M_4(\CC).
\]
Under the simply connected cover of the $\mathfrak g_0$-action,
$\mathfrak g_1$ is the four-qubit representation $(\CC^2)^{\otimes4}$.
A standard Cartan subspace is parametrized by
\[
\begin{aligned}
 \psi_{a b c d}={}&\frac{a+d}{2}
  (\lvert0000\rangle+\lvert1111\rangle)
 +\frac{a-d}{2}
  (\lvert0011\rangle+\lvert1100\rangle)\\
 &+\frac{b+c}{2}
  (\lvert0101\rangle+\lvert1010\rangle)
 +\frac{b-c}{2}
  (\lvert0110\rangle+\lvert1001\rangle).
\end{aligned}
\]
In these conventions the explicit linear identification with the tetrahedral
signed-area space is
\[
 \Phi:\CC^4_A\longrightarrow\mathfrak c,
 \qquad
 (A_1,A_2,A_3,A_4)\longmapsto\psi_{A_1A_2A_3A_4}.
\]
It identifies the local little Weyl group with the usual $W(D_4)$ action by
permutations and even sign changes.  The qubit transposition $(12)$ acts by
\[
 (a,b,c,d)\longmapsto(a,b,-c,d),
\]
so adjoining it gives the standard $W(B_4)$ of signed permutations.  The
qubit transposition $(23)$ acts by
\[
 \frac12(a+b+c+d,\ a+b-c-d,\ a-b+c-d,\ a-b-c+d),
\]
which is the Hadamard reflection used above.  Thus a second outer
transposition enlarges the chosen $W(B_4)$ to $W(F_4)$.  The three conjugate
$W(B_4)$ subgroups over $W(D_4)$ correspond to the three $2+2$ flattenings
\[
 12\mid34,\qquad 13\mid24,\qquad 14\mid23.
\]

Let $(H,\Gamma,\Sigma,\Pi)$ be the degree $(2,6,8,12)$ symmetric four-qubit
invariants in the normalization of \cite{ChterentalDjokovic}.  Under $\Phi$
the exact triangular change of generators is
\[
\begin{aligned}
 \sigma_1&=2H,\\
 \tau&=\frac{4\Gamma-H^3}{3},\\
 p&=\frac{8H\Gamma-H^4-8\Sigma}{3},\\
 q&=\frac{2}{27}
 \bigl(24\Gamma^2-12H^3\Gamma+H^6+12H^2\Sigma+32\Pi\bigr).
\end{aligned}
\]
Consequently the tetrahedral map
\[
 \PP(1,2,3,4)\dashrightarrow\PP(1,3,4,6)
\]
is exactly the projectivized passage from a chosen four-qubit flattening frame
(the corresponding $W(B_4)$ quotient) to the full permutation-symmetric
$W(F_4)$ quotient.  Equivalently, the tetrahedral reconstruction cubic is the
relative resolvent for $W(B_4)\subset W(F_4)$, and its three roots label the
three flattening frames.
\end{proposition}

\begin{proof}
The symmetric-pair realization and the diagonal Cartan subspace are the
order-two case of Vinberg's theory of graded Lie algebras
\cite{VinbergGradedLie}; the four-qubit normal form and its $W(D_4)$ and qubit
permutation actions are recorded in \cite{ChterentalDjokovic}.  Substitution
in the displayed normal form gives the two transposition formulas above.
They agree exactly with the odd sign reflection and Hadamard reflection in the
signed-area coordinates, so no further linear change of Cartan coordinates is
needed.  Direct expansion of the four-qubit invariants on this Cartan subspace
gives the displayed triangular formulas.  Since the transformation is
invertible and homogeneous, it identifies
\[
 \CC[H,\Gamma,\Sigma,\Pi]
 =\CC[\sigma_1,\tau,p,q]
 =\CC[\mathfrak c]^{W(F_4)}.
\]
Finally, $W(F_4)/W(D_4)\cong S_3$, while a chosen $W(B_4)$ is the inverse
image of a point stabilizer.  Its three cosets are therefore the three
$2+2$ pairings, which proves the final interpretation of the degree-three
resolvent.
\end{proof}

The Vinberg description identifies the quotient abstractly and linearly.  We now return to the marked cubic and show how its intrinsic normal-form invariants recover the three tetrahedral $B_4$-markings explicitly.

\begin{proposition}[Normal-form invariant reconstruction]
\label{prop:normal-form-invariant-reconstruction}
On a dense open locus, the marked cubic $(C_0,P_B)$ determines the $W(F_4)$-invariant data $(\sigma_1,\tau,p,q)$.  The squared-area data $\{B_i\}$ are recovered from this data up to the finite ambiguity of the three $W(B_4)$-branches over the corresponding $W(F_4)$-point; explicitly, these branches are the three roots of a univariate cubic equation.  On the branch selected by the original tetrahedral Gram normalization, this reconstructs the original point of $\Mtet$.
\end{proposition}

\begin{proof}
Choose an ordering of the three points of $P_B$ and a representative of the normal form from Lemma~\ref{lem:tetrahedral-normal-form}.  Set
\[
  s=v_1+v_2+v_3,
  \qquad
  \bar v=\frac{s}{3},
  \qquad
  u_i=v_i-\bar v.
\]
The centered unordered triple $\{u_1,u_2,u_3\}$ is unchanged by the common shift $v_i\mapsto v_i-\lambda$.  So are \(p=u_1u_2+u_1u_3+u_2u_3\) and \(q=u_1u_2u_3\),
and
\(\tau=\sigma_3-\sigma_1s/6\).
Indeed the same shift sends $s\mapsto s-3\lambda$ and $\sigma_3\mapsto\sigma_3-\lambda\sigma_1/2$, leaving $\tau$ fixed.  Thus the marked cubic determines \(\sigma_1\), \(p\), \(q\), and \(\tau\), up to the finite permutation ambiguity of the three marked points.  By Proposition~\ref{prop:f4-b4-invariant-reconstruction}, these are precisely the $W(F_4)$-invariant coordinates on the signed face-area space.

For tetrahedral squared-area data, the three numbers
\[
  v_1=B_1B_2+B_3B_4,
  \qquad
  v_2=B_2B_3+B_1B_4,
  \qquad
  v_3=B_1B_3+B_2B_4
\]
are the roots of the classical cubic resolvent of
\(f(u)=u^4-\sigma_1u^3+\sigma_2u^2-\sigma_3u+\sigma_4\).
Let $S$ denote the unknown value of $\sigma_2$.  Since $v_i=S/3+u_i$ and
\(\sigma_3=\tau+\sigma_1S/6\),
the resolvent identities
\(\sum_{i<j}v_iv_j=\sigma_1\sigma_3-4\sigma_4\),
\(v_1v_2v_3=\sigma_3^2+\sigma_1^2\sigma_4-4\sigma_2\sigma_4\)
can be used to eliminate $\sigma_3$ and $\sigma_4$ and give the normal-form-invariant cubic equation
\[
\begin{aligned}
0={}&64S^3-48\sigma_1^2S^2
 +(9\sigma_1^4-144\sigma_1\tau+144p)S \\
&\quad +54\sigma_1^3\tau-54\sigma_1^2p+216\tau^2-216q.
\end{aligned}
\tag{2.1}\label{eq:normal-form-invariant-cubic}
\]
For each root $S$ of this equation, set \(\sigma_2=S\) and \(\sigma_3=\tau+\sigma_1S/6\), and
\(\sigma_4=(\sigma_1\sigma_3-S^2/3-p)/4\).
Then the corresponding unordered quadruple $\{B_i\}$ is the set of roots of
\(u^4-\sigma_1u^3+\sigma_2u^2-\sigma_3u+\sigma_4=0\).
Conversely, the original tetrahedral data satisfy these equations, so the Gram construction selects one branch of the finite reconstruction.  The formulas use only the normal-form-invariant data $(\sigma_1,p,q,\tau)$ determined by the marked cubic.  Since Proposition~\ref{prop:f4-b4-invariant-reconstruction} identifies this as the field extension for $W(B_4)\subset W(F_4)$, the cubic is the minimal polynomial of $S=\sigma_2$ over the $W(F_4)$-invariant function field.
\end{proof}

The reconstruction formula determines the finite cover.  The next theorem identifies the coarse marked-cubic moduli space itself and shows that its boundary, the reconstruction branch locus, and the short-root reflection divisor are one and the same hypersurface.

\begin{theorem}[Weighted-projective marked-cubic moduli and reflection divisors]
\label{thm:M13-weighted-discriminant}
The coarse moduli space of Definition~\ref{def:M13} is the discriminant
complement
\[
 \Moneparthree
 \cong
 D_+(\Delta_{12})
 \subset \PP(1,3,4,6)_{[\sigma_1:\tau:p:q]},
\]
where, on setting
\[
 b=p-\sigma_1\tau,\qquad c=q-\tau^2,
\]
one has
\[
 \Delta_{12}
 =\sigma_1^4b^2-64b^3+\sigma_1^6c
 -72\sigma_1^2bc-432c^2.
\]
The polynomial $\Delta_{12}$ has weighted degree twelve.  Under the signed
area quotient map $q_{F_4}:\PP^3_A\to\PP(1,3,4,6)$,
\[
 q_{F_4}^*(\Delta_{12})
 =A_1^2A_2^2A_3^2A_4^2
 \prod_{\epsilon_2,\epsilon_3,\epsilon_4=\pm1}
 (A_1+\epsilon_2A_2+\epsilon_3A_3+\epsilon_4A_4)^2.
\]
Thus $V(\Delta_{12})$ is the image of the short-root reflection
arrangement.  The long-root reflection arrangement descends to
\[
 \Delta_{\mathrm{long}}:=-4p^3-27q^2=0,
\]
with
\[
 q_{F_4}^*(\Delta_{\mathrm{long}})
 =\prod_{i<j}(A_i-A_j)^2(A_i+A_j)^2.
\]
Finally, if $F(S)$ denotes the reconstruction cubic in
\eqref{eq:normal-form-invariant-cubic}, then
\[
 \operatorname{Disc}_S(F)=2^{14}3^6\Delta_{12}.
\]
Consequently the singular marked-cubic divisor, the branch divisor of the
reconstruction cover, and the short-root reflection divisor are the same
reduced hypersurface.
\end{theorem}

\begin{proof}
Use the normal form
\[
 X+Y+Z=\sigma_1T,
 \qquad
 XYZ-u_1XT^2-u_2YT^2-u_3ZT^2+2\tau T^3=0,
\]
where $u_1+u_2+u_3=0$ and
$p=\sum_{i<j}u_iu_j$, $q=u_1u_2u_3$.  On the affine chart $T=1$, a singular
point satisfies, for a Lagrange multiplier $\lambda$,
\[
 YZ-u_1=XZ-u_2=XY-u_3=\lambda.
\]
Writing $r=XYZ$, the cubic and plane equations give
$r=\tau+\sigma_1\lambda/2$.  Eliminating $X,Y,Z,r$ shows that the cubic is
singular precisely when
\[
 R(\lambda)
 =\lambda^3-\frac{\sigma_1^2}{4}\lambda^2
 +(p-\sigma_1\tau)\lambda+(q-\tau^2)
\]
has a multiple root.  The ordinary cubic discriminant satisfies
\[
 16\operatorname{Disc}_{\lambda}(R)=\Delta_{12},
\]
which proves the weighted-projective description of the smooth locus.
The normal-form construction of Lemma~\ref{lem:tetrahedral-normal-form}
shows that every transverse cubic-line pair lies on this chart after a
finite choice of ordering, and the $S_3$ quotient removes that choice.
This agrees with Liu's Vinberg--Bhargava--Ho description of the same
$F_4$ invariant quotient: the nonsingular locus embeds in
$\PP(1,3,4,6)$ with complement a hypersurface of weighted degree twelve
\cite{LiuSubadjointModuli}.  The formula above identifies that hypersurface
explicitly in the tetrahedral invariant coordinates.

The two pullback factorizations follow by substituting the definitions of
$\sigma_1,\tau,p,q$ in the signed variables and factoring.  Their linear
factors are exactly the two $W(F_4)$-orbits of reflection hyperplanes: the
coordinate and half-sum hyperplanes form the short-root orbit, while
$A_i\pm A_j=0$ form the long-root orbit.  Direct calculation of the
univariate discriminant of \eqref{eq:normal-form-invariant-cubic} gives
$2^{14}3^6\Delta_{12}$.
\end{proof}

\begin{corollary}[The tetrahedral degree-three cover]
\label{cor:tet-degree-three-cover}
The rational map
\(\Phi:\Mtet\dashrightarrow \Moneparthree\)
is generically of degree three.  More precisely, over the dense open where the cubic in \eqref{eq:normal-form-invariant-cubic} is separable and its three roots give distinct quartics, the three inverse branches are precisely the three $W(B_4)$-cosets in the $W(F_4)$-orbit described in Proposition~\ref{prop:f4-b4-invariant-reconstruction}.  The original tetrahedral Gram normalization selects one such $B_4$-marking.
\end{corollary}

\begin{proof}
Equation \eqref{eq:normal-form-invariant-cubic} is the minimal polynomial of
$S=\sigma_2$ over the $W(F_4)$-invariant field
\[
  \CC(\sigma_1,\tau,p,q).
\]
For each root $S$, the normal-form-invariant reconstruction of
Proposition~\ref{prop:normal-form-invariant-reconstruction} gives
\[
  (\sigma_1,\sigma_2,\sigma_3,\sigma_4)
\]
and hence an unordered quadruple $\{B_i\}$, equivalently a point of $\Mtet$.  Conversely every tetrahedral preimage has the same $W(F_4)$-invariant data and therefore gives one of these roots.  Since $[W(F_4):W(B_4)]=3$, the generic fiber consists of exactly the three $W(B_4)$-markings over the fixed $W(F_4)$-point.
\end{proof}

\begin{corollary}[The triality coset action on the reconstruction cover]
\label{cor:reconstruction-cubic-triality}
The branch monodromy of the reconstruction cubic is the natural permutation action of $W(F_4)$ on the three-element coset space
\[
  W(F_4)/W(B_4).
\]
Under the standard identification
\[
  W(F_4)/W(D_4)\cong \operatorname{Out}(D_4)\cong S_3,
\]
this is the usual triality permutation representation; in particular, an order-three outer automorphism cyclically permutes the three sheets.
\end{corollary}

\begin{proof}
By Proposition~\ref{prop:f4-b4-invariant-reconstruction}, the reconstruction cover is the quotient map associated with $W(B_4)\subset W(F_4)$.  The subgroup $W(D_4)$ is normal in $W(F_4)$ with quotient $S_3$, and $W(B_4)$ is the inverse image of a point stabilizer in this quotient.  Therefore the three sheets are canonically the three cosets $W(F_4)/W(B_4)$, and their monodromy is the standard three-point action of $S_3$.

For completeness, the transpositions and three-cycle can be seen on a generic affine slice of the reconstruction cubic.  Set
\[
  \sigma_1=1,\qquad p=1,\qquad \tau=0,
\]
and let $q$ vary.  Then \eqref{eq:normal-form-invariant-cubic} becomes
\[
  64S^3-48S^2+153S-54-216q=0.
\]
Its two simple branch values in the $q$-line are
\[
  q_{\pm}=-\frac{71}{864}\pm \frac{47\sqrt{47}}{864}i.
\]
Small positively oriented lollipop loops based at $q=0$ and circling $q_+$ and $q_-$ give the two transpositions of the three roots; their product gives a three-cycle.  The long-root divisor $\Delta_{\mathrm{long}}=0$ meets the same slice at $q=\pm 2i/(3\sqrt3)$, distinct from $q_\pm$, so these loops isolate the reconstruction-branch monodromy.  Since \eqref{eq:normal-form-invariant-cubic} is the Chevalley minimal polynomial for $W(B_4)\subset W(F_4)$, this root cycle is the same three-cycle as the triality action on $W(F_4)/W(B_4)$, up to relabeling.
\end{proof}

\begin{remark}[Geometric channel interpretation]
The algebraic coset identification above is canonical.  A channel marking labels the three outer nodes of $D_4$ and thereby identifies the three elements of $W(F_4)/W(B_4)$ with the three opposite-edge channel polarizations.
\end{remark}

\subsection{A Painlev\'e VI normal-cone comparison}
\label{subsec:pvi-normal-cone}
The tetrahedral cubic also appears as the first residual equation of the Fricke family at the trivial character.  The following exact normal-cone identity records this relationship with the four-punctured-sphere character variety.  Let $a_i$ be the four local trace parameters and let $x,y,z$ be the three pairwise trace coordinates.  In the standard Fricke coordinates the relative character surface is
\[
  F=x^2+y^2+z^2+xyz-\mathcal A x-\mathcal B y-\mathcal C z-\mathcal D=0,
\]
where
\[
  \mathcal A=a_1a_2+a_3a_4,
  \qquad
  \mathcal B=a_2a_3+a_1a_4,
  \qquad
  \mathcal C=a_1a_3+a_2a_4,
\]
and
\[
  \mathcal D=4-a_1^2-a_2^2-a_3^2-a_4^2-a_1a_2a_3a_4.
\]
This is the cubic-surface family appearing in the Painlev\'e VI character-variety description \cite{CantatLoray}.  Set
\[
  a_i=2+\varepsilon B_i,
  \qquad
  x=2+\varepsilon X,
  \quad
  y=2+\varepsilon Y,
  \quad
  z=2+\varepsilon Z.
\]
\begin{proposition}[Fricke normal cone]
With the preceding substitutions, direct expansion gives the exact Rees identity
\[
  \frac{F}{\varepsilon^2}
  =
  (X+Y+Z-\sigma_1)^2
  +\varepsilon
  \bigl(
  XYZ-v_1X-v_2Y-v_3Z+2\sigma_3
  \bigr)
  +\varepsilon^2\sigma_4.
\]
Thus the tangent cone at the trivial character is the double Gram plane, and the first residual equation on the reduced tangent plane is precisely the tetrahedral cubic of Proposition~\ref{prop:tetrahedral-cubic-normalization}.
\end{proposition}

\begin{remark}[Scope of the Painlev\'e VI comparison]
The proposition identifies the formal normal forms and their associated graded Poisson structures; this is the precise Painlev\'e VI comparison used in the paper.
\end{remark}

The compatibility with signed face areas is visible in exponent coordinates.  If
\[
  a_i=2\cos(2\pi\theta_i),
  \qquad
  \theta_i=\lambda A_i,
\]
then
\[
  a_i=2-4\pi^2\lambda^2A_i^2+O(\lambda^4).
\]
Thus the signed face areas $A_i$ are projectively the exponent-normal coordinates at the trivial character, while the squared face areas $B_i=A_i^2$ are the corresponding trace-normal coordinates, up to the harmless scalar $-4\pi^2$.  In these variables the half-sum transformation of Proposition~\ref{prop:regge-okamoto-cubic} is the finite Regge--Okamoto reflection; Boalch relates this Regge symmetry of $6j$-symbols to the Okamoto symmetry of Painlev\'e VI \cite{BoalchReggeOkamoto}.

The same computation also matches the Poisson geometry.  The Goldman bracket on the Fricke cubic is the Jacobian bracket
\[
  \{x,y\}=\frac{\partial F}{\partial z},
  \qquad
  \{y,z\}=\frac{\partial F}{\partial x},
  \qquad
  \{z,x\}=\frac{\partial F}{\partial y}.
\]
Writing $P=X+Y+Z-\sigma_1$, one obtains
\[
  \{x,y\}=2\varepsilon P+\varepsilon^2(XY-v_3),
\]
and cyclically.  Passing to the associated graded reduced tangent plane $P=0$ gives
\[
  \{X,Y\}_{\rm gr}=XY-v_3,
  \qquad
  \{Y,Z\}_{\rm gr}=YZ-v_1,
  \qquad
  \{Z,X\}_{\rm gr}=ZX-v_2.
\]
These are exactly
\[
  \frac{\partial N_{\rm tet}}{\partial Z},
  \qquad
  \frac{\partial N_{\rm tet}}{\partial X},
  \qquad
  \frac{\partial N_{\rm tet}}{\partial Y},
\]
where
\[
  N_{\rm tet}=XYZ-v_1X-v_2Y-v_3Z+2\sigma_3.
\]
Equivalently, the residual symplectic form is
\[
  \omega_{\rm gr}
  =
  \frac{dX\wedge dY}{XY-v_3}
  =
  \frac{dX\wedge dY}{\partial N_{\rm tet}/\partial Z}.
\]

The compactification has the same boundary behavior.  Homogenizing the Fricke cubic gives
\[
  x^2t+y^2t+z^2t+xyz-\mathcal Axt-\mathcal Byt-\mathcal Czt-\mathcal Dt^3=0,
\]
whose boundary at $t=0$ is the triangle $xyz=0$.  In the tetrahedral normal-cone compactification this boundary reduces to
\[
  T=0,
  \qquad
  XYZ=0,
  \qquad
  X+Y+Z=0,
\]
namely the three marked points
\[
  [1:-1:0:0],
  \qquad
  [1:0:-1:0],
  \qquad
  [0:1:-1:0]
\]
of $L\cap C_0$.

\subsection{Albert--Freudenthal triality slice}
\label{subsec:albert-freudenthal-envelope}
The residual cubic embeds as a triality slice of the standard Albert--Freudenthal invariants.  Let $8_v,8_s,8_c$ denote the three eight-dimensional representations of $\operatorname{Spin}(8)$.  Their invariant ring is polynomial on the three quadratic norms and the triality trilinear invariant,
\[
  \CC[8_v\oplus 8_s\oplus 8_c]^{\operatorname{Spin}(8)}
  =
  \CC[q_v,q_s,q_c,\Theta],
\]
a coregular representation in Schwarz's list \cite{SchwarzInvariant}.  In triality coordinates an Albert algebra element may be written
\[
\mathsf X=
\begin{pmatrix}
X & c & \bar b\\
\bar c & Y & a\\
b & \bar a & Z
\end{pmatrix},
\qquad
  a\in 8_v,
  \quad b\in 8_s,
  \quad c\in 8_c.
\]
With the standard determinant convention for the complex Albert algebra \cite{SpringerVeldkamp},
\[
  N_J(\mathsf X)=XYZ-Xq_v(a)-Yq_s(b)-Zq_c(c)+2\Theta(a,b,c).
\]
On the triality slice
\[
  q_v=v_1,
  \qquad
  q_s=v_2,
  \qquad
  q_c=v_3,
  \qquad
  \Theta=\sigma_3,
\]
this determinant is exactly $N_{\rm tet}$.  Thus the tetrahedral cubic is the diagonal triality slice of the Albert cubic norm.

The branch quartic used to define the K3 surface is the corresponding one-sided Freudenthal boundary slice.  We use the standard cubic-Jordan notation of \cite{SpringerVeldkamp,Krutelevich}: $\langle \mathsf X,\mathsf Y\rangle=\operatorname{Tr}(\mathsf X\circ\mathsf Y)$ is the trace pairing, and $\mathsf X^\#$ is the quadratic adjoint characterized by
\[
  \mathsf X\circ\mathsf X^\#=N_J(\mathsf X)\,1.
\]
For the Freudenthal space
\[
  \mathcal F(J)=\CC_\alpha\oplus\CC_\beta\oplus J_{\mathsf X}\oplus J_{\mathsf Y},
\]
the quartic invariant is
\[
\begin{aligned}
  Q(\alpha,\beta,\mathsf X,\mathsf Y)
  ={}&(\alpha\beta-\langle \mathsf X,\mathsf Y\rangle)^2\\
  &-4\bigl(\alpha N_J(\mathsf X)+\beta N_J(\mathsf Y)
  -\langle \mathsf X^\#,\mathsf Y^\#\rangle\bigr).
\end{aligned}
\]
Restricting to
\[
  \beta=0,
  \qquad
  \mathsf Y=0,
  \qquad
  \alpha=T,
\]
gives
\[
  Q(T,0,\mathsf X,0)=-4T\,N_J(\mathsf X).
\]
Thus the exceptional-group hierarchy
\[
  \operatorname{Spin}(8)\subset F_4\subset E_6\subset E_7
\]
organizes, respectively, triality, the Albert algebra, its cubic norm, and the Freudenthal quartic.  The branch divisor $TC_0=0$ of the cyclic K3 cover is the tetrahedral triality slice of this Freudenthal boundary quartic.

\paragraph{Edge-length viewpoint.}
The main argument now proceeds through the marked cubic-line pair and its cyclic K3 cover.  For readers coming from classical tetrahedral geometry, Section~\ref{sec:real-tetrahedral-meaning} explains how the same construction is seen in edge-length, dihedral-angle, and opposite-edge channel variables.  Appendix~\ref{sec:edgeframe} supplies the algebraic verification: the quadratic passage between edge-frame and area-Gram variables is the Type~IV quadro-quadric Cremona involution of Pirio--Russo, equivalently the adjugate map on \(\PP(\operatorname{Sym}_3)\), and the same elliptic curves appear as sextic normal curves under the second Veronese embedding \cite{PirioRussoJC}.

\section{Cyclic K3 surfaces, lattices, and ball quotients}
\label{sec:k3ball}

\subsection{The cyclic quartic cover}
Let $\bar X_B\subset\PP^3_{[x_0:x_1:x_2:w]}$ denote the (generally singular) cyclic quartic surface
\[
  w^4=LC_0,
\]
and let $\pi:X_B\to\bar X_B$ be its minimal resolution.  We write
\(\bar q:\bar X_B\to\PP^2\) for the cyclic quotient map and
\(q:=\bar q\circ\pi:X_B\to\PP^2\).  From the normal-cone comparison above, the three points $L\cap C_0$ are the tetrahedral remnants of the boundary triangle of the compactified Fricke cubic surface.
At each point of $L\cap C_0$ the local equation is
\(w^4=uv\).
Thus the singularity is of type $A_3$.  Resolving the three $A_3$-points gives a K3 surface.  The automorphism
\(w\longmapsto iw\)
has order four and acts on the holomorphic two-form by multiplication by $i$.

The same surface arises from the volume pencil.  The rational elliptic surface
\(R_B\to \PP^1_D\)
is obtained from
\[
  C_0-4DL^3=0,
  \qquad\text{equivalently } C_0-\mathcal V L^3=0.
\]
After the base change $\mathcal V=4D=t^4$ the equation becomes
\(C_0-t^4L^3=0\).
Multiplying by $L$ and setting $w=tL$ gives
\(w^4=LC_0\).

\subsection{Relation with cyclic quartic K3 surfaces}
The construction places the tetrahedral family in a well-studied tradition of K3 surfaces with purely non-symplectic automorphisms.  For a smooth plane quartic $Q\subset\PP^2$, the cyclic cover
\(w^4=Q\)
is a K3 surface with an order-four automorphism.  Kond\=o used this construction to give ball-quotient descriptions of moduli of plane quartics, and the relationship between plane quartics, degree-two del Pezzo surfaces, and their order-four cyclic K3 covers is a standard model in the subject \cite{KondoPlaneQuartics,KondoK3Book}.  Artebani and Sarti classify non-symplectic automorphisms of order four on K3 surfaces and describe the corresponding fixed-locus and lattice data \cite{ArtebaniSarti}.  In the invertible-polynomial setting, the compatibility between BHK mirror symmetry and lattice-polarized K3 mirror symmetry for order-four automorphisms is established by Bott--Comparin--Priddis \cite{BottComparinPriddis}; Chiodo--Kalashnikov's order-four Fermat example gives a complementary cohomological fixed-locus calibration \cite[Example~48]{ChiodoKalashnikov}.

For the tetrahedral family the branch quartic is the normal-crossing union $L+C_0$.  The three points of $L\cap C_0$ produce three local singularities
\(w^4=uv\),
whose resolutions are $A_3$-chains.  Thus, the Euclidean tetrahedral family is a boundary or log version of the smooth cyclic-quartic construction.  The order-four automorphism and the Gaussian period ball are inherited from this same cyclic-cover mechanism, while the special form $L+C_0$ encodes the tetrahedral geometry and the marked divisor on $C_0$.

\subsection{The distinguished polarization and the two projective models}
\label{subsec:polarization-models}
The cyclic-cover construction carries a distinguished primitive nef class
\[
  H:=q^*\OO_{\PP^2}(1)\in\NS(X_B).
\]
It is important to distinguish the complete linear system of $H$ from its
invariant subsystem.  The former recovers the quartic model in $\PP^3$;
the latter recovers the quotient plane.

\begin{proposition}[Polarization and projective models]
\label{prop:polarization-projective-models}
For a generic member of the tetrahedral family, the class $H$ is primitive,
nef, and satisfies $H^2=4$.  Moreover,
\[
  h^0(X_B,H)=4,
  \qquad
  H^0(X_B,H)=V_1\oplus V_i,
  \qquad
  \dim V_1=3,\quad \dim V_i=1,
\]
where $V_\chi$ denotes the $\chi$-eigenspace for the order-four
automorphism $\sigma:w\mapsto iw$.  Under the cyclic-cover coordinates,
$V_1$ is spanned by the three linear forms on $\PP^2$, while $V_i$ is
spanned by $w$.  Consequently:
\begin{enumerate}
\item the complete linear system $|H|$ defines the morphism
\[
  \varphi_{|H|}:X_B\longrightarrow\bar X_B\subset\PP^3,
  \qquad
  p\longmapsto[x_0(p):x_1(p):x_2(p):w(p)],
\]
which contracts precisely the exceptional curves of
$\pi:X_B\to\bar X_B$ and realizes $\bar X_B$ as the quartic surface
$w^4=LC_0$;
\item the invariant subsystem $\PP(V_1^\vee)\cong\PP^2$ defines the cyclic
quotient morphism
\[
  q:X_B\longrightarrow\PP^2,
  \qquad
  p\longmapsto[x_0(p):x_1(p):x_2(p)].
\]
Its branch divisor is the reduced quartic $L+C_0$.
\end{enumerate}
\end{proposition}

\begin{proof}
Since $H=q^*\OO_{\PP^2}(1)$ and $q$ has degree four, the projection formula
gives $H^2=4$.  If $H=mD$ with $m>1$, then $m=2$ and $D^2=1$, contradicting the evenness of the K3 lattice; hence $H$ is primitive.  The cyclic-cover algebra is
\[
  \bar q_*\OO_{\bar X_B}
  \cong
  \OO_{\PP^2}\oplus\OO_{\PP^2}(-1)
  \oplus\OO_{\PP^2}(-2)\oplus\OO_{\PP^2}(-3),
\]
with the four summands carrying the four characters of $\langle\sigma\rangle$.
Tensoring by $\OO_{\PP^2}(1)$ and taking global sections yields
\[
  H^0(X_B,H)
  \cong H^0(\PP^2,\OO(1))\oplus H^0(\PP^2,\OO),
\]
because the remaining two summands have no global sections.  The first
summand is invariant and the second is generated by the cyclic coordinate
$w$, on which $\sigma$ acts by $i$.  This proves the asserted eigenspace
decomposition.  The four sections give the defining quartic morphism to
$\bar X_B\subset\PP^3$; on the minimal resolution this morphism contracts
the three $A_3$-chains and no additional curve on the generic locus.  The
three invariant sections forget the $w$-coordinate and therefore give the
quotient map $q$.  Finally, the cyclic cover is ramified exactly over
$L+C_0$.
\end{proof}

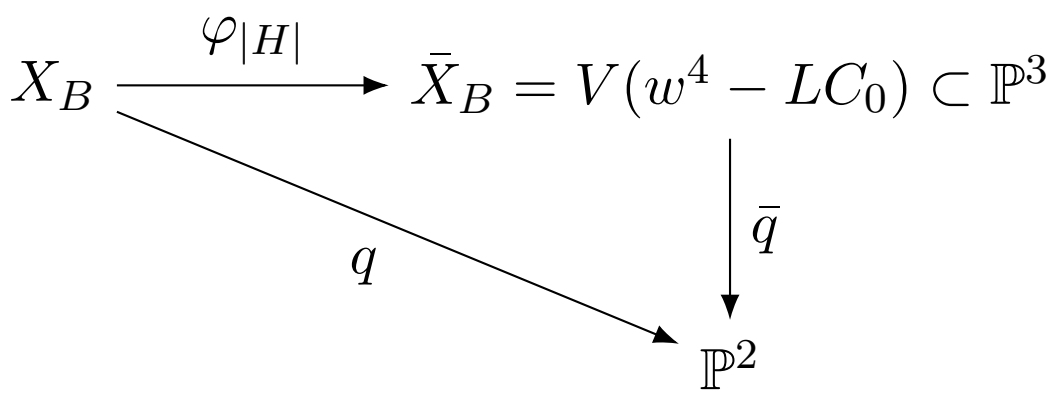
\begin{figure}[h]
\centering
\begin{tikzpicture}[node distance=12mm and 18mm,>=Latex]
\node (X) {$X_B$};
\node (barX) [right=of X] {$\bar X_B=V(w^4-LC_0)\subset\PP^3$};
\node (P2) [below=of barX] {$\PP^2$};
\draw[->] (X) -- node[above] {$\varphi_{|H|}$} (barX);
\draw[->] (barX) -- node[right] {$\bar q$} (P2);
\draw[->] (X) -- node[below left] {$q$} (P2);
\end{tikzpicture}
\caption{The complete square-four model and the invariant quotient map of $X_B$.}
\label{fig:projective-models}
\end{figure}

Thus the projective geometry is summarized in Figure~\ref{fig:projective-models}.

The upper arrow is determined by the complete system $|H|$, whereas the
diagonal arrow is determined by the invariant subsystem $V_1$.  We use
this distinction in the Torelli reconstruction argument below.

\subsection{Lattices and period domain}
\label{subsec:lattice-consequences}
We separate here the exact computational input from its lattice-theoretic
consequences.  The companion calculation is invoked only through the next
statement; all subsequent arguments in this subsection are independent of
how its hypotheses were obtained.

\begin{certifiedproposition}[Interface A: integral lattices and periods]
\label{cert:lattice-period-interface}
At a certified generic base point, the companion computation supplies:
\begin{enumerate}
\item a specified elliptic-surface model, parabolic-homology basis, and
integral period basis;
\item the Picard--Fuchs operator, normalized Frobenius basis, exact
change-of-basis data, and certified interval continuations along the chosen
loop system;
\item recognition bounds proving uniqueness of the recovered Gaussian
entries;
\item the exact integral order-four action
\[
 \sigma_{\mathrm{par},*}\in
 O\bigl(H^2_{\mathrm{par}}(X_B,\ZZ)\bigr),
 \qquad \sigma_{\mathrm{par},*}^4=1,
\]
on the rank-fourteen parabolic lattice;
\item the primitive negative eigenspace
\[
 L_-:=\ker(\sigma_{\mathrm{par},*}^2+1)
 \cong U(2)^{\oplus2}\oplus D_4(-1);
\]
\item its primitive orthogonal complement in the K3 lattice,
\[
 L_+:=L_-^\perp\cong U\oplus D_4(-1)^{\oplus3};
\]
\item the induced Gaussian Hermitian form on the $i$-eigenspace of
$L_-\otimes\CC$, of signature $(1,3)$;
\item on the generic one-parameter test line, a nonzero certified period
Wronskian, which excludes a fixed additional algebraic class along that
line.
\end{enumerate}
The archival certificate consists of the analytic continuation and
recognition data, exact integral matrices, Gram and Smith data,
discriminant forms, and explicit integral isometries.  The passage from the
parabolic action to the full cohomological action is supplied by
Lemma~\ref{lem:parabolic-extension}.
\end{certifiedproposition}

\begin{lemma}[Extension from parabolic homology]
\label{lem:parabolic-extension}
For the volume elliptic surface, the deck automorphism
\(\sigma:w\mapsto iw\) preserves the fiber, zero-section, and every
irreducible component of the \(IV^*\) fiber.  Hence it acts trivially on the
trivial lattice
\[
 \operatorname{Triv}=U\oplus E_6(-1),
\]
and the action certified on parabolic homology determines the negative
\(\sigma^2\)-eigenspace in the full K3 lattice.  In particular,
\[
 \ker(\sigma^{*2}+1)=L_-,
 \qquad
 \ker(\sigma^{*2}-1)=L_-^\perp=L_+.
\]
\end{lemma}

\begin{proof}
The fibration is the cyclic base change of the rational volume pencil, and
its chosen zero-section is the pullback of a section of that pencil.  It is
therefore preserved by the deck transformation.  The \(IV^*\) components
are the strict transform of the distinguished branch line together with the
exceptional components over the three points of \(C_0\cap L\).  Locally at
such a point the cover has the toric form
\[
 w^4=uv,
 \qquad
 \sigma(u,v,w)=(u,v,iw).
\]
The diagonal torus action lifts to the minimal toric resolution and preserves
each exceptional divisor.  Thus every component class of the \(IV^*\) fiber,
as well as the fiber and zero-section classes, is fixed.  This is compatible
with the general component analysis for order-four non-symplectic
K3 automorphisms in \cite{ArtebaniSarti}.

The parabolic lattice is the orthogonal complement of this trivial lattice.
Since the trivial lattice is fixed by \(\sigma^2\), the negative eigenspace of
\(\sigma^2\) lies entirely in parabolic homology and is exactly the computed
lattice \(L_-\).  Its primitive orthogonal complement is therefore the full
positive eigenspace \(L_+\).
\end{proof}

\begin{lemma}[The invariant lattice is algebraic and primitive]
\label{lem:invariant-lattice-algebraic}
Let $X$ be a K3 surface with an automorphism $\sigma$ of order four acting by
$i$ on $H^{2,0}(X)$.  Then
\[
  L_+(X):=\ker(\sigma^{*2}-1)\subset H^2(X,\ZZ)
\]
is a primitive sublattice contained in $\NS(X)$.
\end{lemma}

\begin{proof}
The kernel of an endomorphism of a free abelian group is primitive.  Since
$\sigma^{*2}$ acts by $-1$ on $H^{2,0}(X)$ and on $H^{0,2}(X)$, its
$+1$-eigenspace is contained in $H^{1,1}(X)$.  Every integral class in that
eigenspace is therefore algebraic by the Lefschetz $(1,1)$ theorem.
\end{proof}

\begin{lemma}[Generic equality with the invariant lattice]
\label{lem:generic-ns-invariant}
Let $\pi:\mathcal X\to S$ be an irreducible family of K3 surfaces with a
fiberwise order-four automorphism acting by $i$ on the holomorphic two-form.
Assume that the primitive lattice $L_+$ is locally constant in the integral
cohomology local system and that the period map contains a nonempty analytic
open subset of the period domain for $L_+^\perp$.  Then
\[
  \NS(X_s)=L_+
\]
for $s$ outside a countable union of proper analytic hypersurfaces in $S$.
\end{lemma}

\begin{proof}
By Lemma~\ref{lem:invariant-lattice-algebraic}, $L_+\subset\NS(X_s)$ for
every fiber.  An additional integral algebraic class is represented by a
nonzero vector $v\in L_+^\perp$ satisfying
\[
  (v,\omega_s)=0.
\]
For fixed $v$, this is a rational hyperplane section of the period domain.
There are only countably many integral vectors $v$, and no such hyperplane
contains a nonempty analytic open subset of the period domain.  The assumed
full-rank period variation therefore implies that the inverse image of each
hyperplane is proper.  Outside their countable union there is no additional
integral $(1,1)$-class.
\end{proof}

\begin{theorem}[Generic N\'eron--Severi and transcendental lattices]
\label{thm:generic-ns-lattice}
For a very general member of the tetrahedral K3 family,
\[
  \NS(X_B)\cong U\oplus D_4(-1)^{\oplus3},
  \qquad
  T(X_B)\cong U(2)^{\oplus2}\oplus D_4(-1).
\]
In particular the generic Picard rank is $14$.
\end{theorem}

\begin{proof}
Apply Lemmas~\ref{lem:parabolic-extension}, \ref{lem:invariant-lattice-algebraic}, and~\ref{lem:generic-ns-invariant} to the exact lattice data of Computer-Certified Proposition~\ref{cert:lattice-period-interface}.
The statement about $T(X_B)$ follows by orthogonal complement in the K3
lattice.
\end{proof}

\begin{remark}
The phrase ``very general'' is essential.  Special members may acquire
additional algebraic classes along Noether--Lefschetz divisors.  The theorem identifies the minimal N\'eron--Severi lattice.  It has Picard
rank $14$ away from the Noether--Lefschetz divisors, whose points acquire
additional algebraic classes.
\end{remark}

The order-four automorphism makes the relevant transcendental periods
naturally Gaussian.  Let
\[
 T_i:=\{\xi\in T(X_B)\otimes\CC:\sigma^*\xi=i\xi\}.
\]
The cup product induces on the corresponding $\ZZ[i]$-lattice a Hermitian
form $h$; we denote this Gaussian Hermitian lattice by $\Lambda$.  By
Proposition~\ref{cert:lattice-period-interface},
$\operatorname{sig}(\Lambda,h)=(1,3)$, and hence the period domain is
\[
  \BB^3=\{[\omega]\in\PP(\Lambda\otimes_{\ZZ[i]}\CC):
  h(\omega,\omega)>0\}.
\]
The discriminant group is
$A_T=T^\vee/T\cong(\ZZ/2)^6$.  Its monodromy action is measured by the
linear discriminant representation
\[
  \rho_{\mathrm{disc}}:U^0(\Lambda)\longrightarrow O(A_T,q_T),
\]
where $U^0(\Lambda)$ preserves the chosen ball component and chamber data.
The exact Gaussian matrices and their reductions are isolated in
Computer-Certified Propositions~\ref{cert:monodromy-interface} and~\ref{cert:discriminant-interface} below and in
Appendix~\ref{app:monodromy}.  Once those matrices are supplied, every
subsequent statement about arithmetic groups is finite group theory and
integral lattice theory.  For the role of lattice polarizations in families with nontrivial monodromy, see \cite{DHNTMonodromy}.

\subsection{Arithmetic groups and marking conventions}
Let
\(B_i=A_i^2\).
The signed face-area space is $\PP^3_A$, the labelled squared-area space is $\PP^3_B$, and the unlabelled tetrahedral squared-area space is
\(\Mtet=\PP^3_B/S_4\cong\PP(1,2,3,4)\).

\begin{certifiedproposition}[Interface B: monodromy computation]
\label{cert:monodromy-interface}
With respect to the Gaussian basis displayed in
Appendix~\ref{app:monodromy}, the companion computation supplies the
recognized loop matrices $M_j\in\operatorname{GL}_4(\ZZ[i])$ and verifies
exactly that
\[
  M_j^*HM_j=H.
\]
It also identifies which loops encircle signed face-area walls and which
encircle the four coordinate-boundary components $B_i=0$.  Numerical
analytic continuation enters only in recognizing the matrices; after
recognition, the unitary identities are checked by exact arithmetic in
$\ZZ[i]$.  No discriminant-group or finite-group conclusion is included in
this interface.
\end{certifiedproposition}

\begin{certifiedproposition}[Interface C: discriminant computation]
\label{cert:discriminant-interface}
With respect to the discriminant basis displayed in
Appendix~\ref{app:monodromy}, the companion exact computation supplies the
following statements.
\begin{enumerate}
\item Signed face-area wall monodromies reduce trivially on $A_T$, while
the four coordinate-boundary monodromies generate a subgroup
$N\cong(\ZZ/2)^4$.
\item The central scalar $-I$ acts trivially on $A_T$, whereas $iI$ acts
as the nontrivial central involution $c$ displayed in
Lemma~\ref{lem:central-unit-discriminant-action}.
\item The exact finite enumeration gives
\[
\begin{aligned}
 |O(A_T,q_T)|&=51840=|W(E_6)|,\\
 |\operatorname{Norm}_{O(A_T,q_T)}(N)|&=384=|W(B_4)|.
\end{aligned}
\]
\end{enumerate}
All assertions are checked by exact arithmetic in $\ZZ$, $\mathbb F_2$,
and the finite quadratic space $(A_T,q_T)$.
\end{certifiedproposition}

\begin{certifiedproposition}[Auxiliary symmetry calculation: area permutations and triality]
\label{cert:permutation-triality}
The exact Gaussian lifts and discriminant actions displayed in
Appendix~\ref{app:area-triality} have the following properties.
\begin{enumerate}
\item The permutations of the four squared-area labels normalize $N$ and
generate
\[
  N\rtimes S_4\cong W(B_4),\qquad |W(B_4)|=384.
\]
The displayed permutation lifts are determined only up to multiplication by
monodromy.
\item The exact order-three triality matrix $\tau_{\mathrm{tr}}$ is
unitary, has the displayed integral and discriminant actions, and enlarges
the finite image to
\[
  \langle W(B_4),\tau_{\mathrm{tr}}\rangle\cong W(F_4),
  \qquad |W(F_4)|=1152.
\]
\end{enumerate}
This auxiliary symmetry calculation is separate from Interfaces~A--C.
\end{certifiedproposition}

The certificate distinguishes two wall types:
\begin{itemize}
\item signed face-area walls $\pm A_1\pm A_2\pm A_3\pm A_4=0$, which reduce trivially on $A_T$;
\item coordinate boundary components $B_i=0$, whose monodromies generate $(\ZZ/2)^4$.
\end{itemize}
The group $(\ZZ/2)^4$ in the second bullet is the discriminant image generated by the four local coordinate-boundary monodromies.  The projective squaring map has deck group
\[
  \PP^3_A\longrightarrow \PP^3_B,
  \qquad [A_1:\cdots:A_4]\longmapsto[A_1^2:\cdots:A_4^2],
\]
namely $(\ZZ/2)^4/\langle(-1,-1,-1,-1)\rangle\cong(\ZZ/2)^3$; the fourth discriminant generator is the local monodromy class of the coordinate boundary.

\paragraph{Linear unitary groups, central units, and effective ball actions.}
Let
\[
  U^0(\Lambda)\subset U(\Lambda)
\]
be the arithmetic unitary group preserving the chosen component of the
period ball and the chamber data used to rigidify the ample cone.  The
finite discriminant representation is a representation of the \emph{linear}
unitary group,
\[
  \rho_{\mathrm{disc}}:U^0(\Lambda)\longrightarrow O(A_T,q_T).
\]
The central Gaussian units
\(\mu_4=\{\pm1,\pm i\}\subset U^0(\Lambda)\)
act trivially on the ball.  Their discriminant action retains the order-two
image of $iI$, so the discriminant representation is first defined on the
linear unitary group.  The exact lattice calculation in
Lemma~\ref{lem:central-unit-discriminant-action} gives
\[
  \rho_{\mathrm{disc}}(-I)=1,
  \qquad
  c:=\rho_{\mathrm{disc}}(iI)\ne1,
  \qquad c^2=1.
\]
Thus \(\rho_{\mathrm{disc}}\) factors through
\(U^0(\Lambda)/\{\pm I\}\).  Projectivization induces the quotient-valued
representation
\[
 \bar\rho_{\mathrm{disc}}:
 PU^0(\Lambda)\longrightarrow
 O(A_T,q_T)/\langle c\rangle.
\]
This distinction is responsible for the factor of two between the orders of
the linear discriminant images and the orders of the corresponding effective
projective deck groups.

\begin{lemma}[Central Gaussian units on the discriminant group]
\label{lem:central-unit-discriminant-action}
For the refined integral basis $e_1,\ldots,e_8$ of Appendix~\ref{app:monodromy}, use the final worksheet discriminant basis
\[
\begin{aligned}
 d_1&=e_1/2, & d_2&=e_2/2, & d_3&=e_3/2,\\
 d_4&=e_4/2, & d_5&=(e_5-e_6)/2,
 & d_6&=(e_7-e_8)/2.
\end{aligned}
\]
With respect to this basis, the scalar \(-I\) acts trivially
on \(A_T\), whereas the scalar \(iI\), represented on the underlying integral
lattice by \(\sigma_T\), acts by the involution
\[
 C_i=
 \begin{pmatrix}
 0&1&0&0&0&0\\
 1&0&0&0&0&0\\
 0&0&0&1&0&0\\
 0&0&1&0&0&0\\
 0&0&0&0&1&0\\
 0&0&0&0&0&1
 \end{pmatrix}
 \in O(A_T,q_T).
\]
In particular \(C_i\ne I\) and \(C_i^2=I\).
\end{lemma}

\begin{proof}
The discriminant group is two-elementary, so multiplication by \(-1\) is the
identity.  Applying the displayed integral matrix \(\sigma_T\) to the six
discriminant generators \(d_1,\ldots,d_6\) in the final basis and reducing modulo the lattice gives
\[
 d_1\leftrightarrow d_2,\qquad d_3\leftrightarrow d_4,\qquad
 d_5\mapsto d_5,\qquad d_6\mapsto d_6,
\]
which is the displayed matrix \(C_i\).  Direct multiplication gives \(C_i^2=I\), and
preservation of the discriminant quadratic form follows because
\(\sigma_T\in O(T)\).
\end{proof}

\paragraph{Stable-marked period covers.}
Define the linear stable subgroup and its effective projective image by
\[
  \widetilde\Gamma_{\mathrm{st}}
  :=\ker(\rho_{\mathrm{disc}})\subset U^0(\Lambda),
  \qquad
  \Gamma_{\mathrm{st}}
  :=\operatorname{pr}(\widetilde\Gamma_{\mathrm{st}})
  \subset PU^0(\Lambda),
\]
where \(\operatorname{pr}:U^0(\Lambda)\to PU^0(\Lambda)\) is
projectivization.  Since
\(\widetilde\Gamma_{\mathrm{st}}\cap\mu_4=\{\pm I\}\), one has
\[
  \Gamma_{\mathrm{st}}
  \cong \widetilde\Gamma_{\mathrm{st}}/\{\pm I\}.
\]
A point of the stable-marked open moduli problem is represented by a tuple
\[
  (X,\sigma,H,\eta,\mathcal C),
\]
where $X$ is a member of the cyclic K3 family, $\sigma$ is the order-four
non-symplectic automorphism, $H$ is the distinguished primitive nef class of
square four, $\eta$ is the stable lattice marking, and $\mathcal C$ is the
chosen ample-cone chamber data.  The exact open period domain and its
cubic-line interpretation are established in
Theorem~\ref{thm:cyclic-cover-torelli}.

\begin{lemma}[Forgetting the stable marking]
\label{lem:stable-marking-completion}
Let \(G\subset O(A_T,q_T)\) be a finite discriminant image containing the
central involution \(c=\rho_{\mathrm{disc}}(iI)\).  Put
\[
 \widetilde\Gamma_G:=\rho_{\mathrm{disc}}^{-1}(G)
 \subset U^0(\Lambda),
 \qquad
 \Gamma_G:=\operatorname{pr}(\widetilde\Gamma_G)
 \subset PU^0(\Lambda).
\]
Then
\[
  \Gamma_G\cong\widetilde\Gamma_G/\mu_4,
  \qquad
  \Gamma_G/\Gamma_{\mathrm{st}}
  \cong G/\langle c\rangle,
\]
and
\[
 (\Gamma_{\mathrm{st}}\backslash\BB^{3,\circ})/
      (G/\langle c\rangle)
 \cong
 \Gamma_G\backslash\BB^{3,\circ}.
\]
Thus \(|G|\) is the order of the linear discriminant image, whereas
\(|G|/2\) is the order of the effective projective deck group over the
stable-marked ball quotient.
\end{lemma}

\begin{proof}
Because \(c\in G\), the full central group \(\mu_4\) lies in
\(\widetilde\Gamma_G\), and projectivization therefore gives
\(\Gamma_G\cong\widetilde\Gamma_G/\mu_4\).  The quotient
\(\widetilde\Gamma_G/\widetilde\Gamma_{\mathrm{st}}\) is naturally $G$.
After projectivization the additional central coset represented by $iI$
becomes trivial on the ball, so the residual quotient is
\(G/\langle c\rangle\).  This gives the displayed quotient identity.
\end{proof}

\begin{theorem}[Cyclic-cover Torelli reconstruction]
\label{thm:cyclic-cover-torelli}
Let $\rho$ be the cohomological order-four action realized by the minimal
resolution of the cyclic cover of a smooth cubic and a transverse line.  Put
\[
 M:=\ker(\rho-1),\qquad N:=M^\perp,
\]
and also
\[
 S:=\ker(\rho^2-1),\qquad
 T:=S^\perp=\ker(\rho^2+1).
\]
For this action,
\[
 \rk M=10,\qquad \rk S=14,
 \qquad T\cong U(2)^{\oplus2}\oplus D_4(-1).
\]
The $i$-eigenspace $N_i=T_i\subset N\otimes\CC$ has Hermitian signature
$(1,3)$ and defines the complex ball
\[
 \BB^3=\PP\{\omega\in N_i:(\omega,\bar\omega)>0\}.
\]
Choose the component and the $M$-ample chamber containing the tetrahedral
family, together with the three marked $A_3$ resolution configurations.
Let
\[
 \Hrho
 :=\bigcup_{\substack{\delta\in N\\ \delta^2=-2}}
       (\delta^\perp\cap\BB^3)
\]
be the Dolgachev--Kond\=o discriminant arrangement for this eigenperiod
problem.  Then the cyclic-cover period map identifies the stable-marked
moduli of smooth cubic-line pairs with transverse intersection with
$\BB^3\setminus\Hrho$.  After forgetting the stable marking and rigidifying
the central deck group, it induces an isomorphism of complex analytic
orbifolds
\[
 \Mstackoneparthree^{\mathrm{an}}
 \cong
 [\Gamma_{1,(3)}\backslash(\BB^3\setminus\Hrho)]
\]
and an isomorphism of coarse analytic spaces
\[
 \Moneparthree^{\mathrm{an}}
 \cong
 \Gamma_{1,(3)}\backslash(\BB^3\setminus\Hrho).
\]
Moreover,
\[
 (\Hrho/\Gamma_{1,(3)})_{\mathrm{red}}
 =V(\Delta_{12}).
\]
Thus $\Hrho$ is the arithmetic lift of the short-root reflection divisor;
we denote it henceforth by $\Hshort$.
\end{theorem}

\begin{proof}
We combine the eigenperiod Torelli theorem with the geometry of this cyclic
cover.  Dolgachev--Kond\=o define $(\rho,M)$-marked K3 surfaces for a cyclic
action whose fixed lattice is $M$.  Their Theorem~11.2 constructs the
cyclic automorphism from an eigenperiod outside the root arrangement by
global Torelli, and Theorem~11.3 identifies the arithmetic quotient of the
eigenperiod complement with the isomorphism classes of ample
$(\rho,M)$-polarized K3 surfaces
\cite[Section~11, Theorems~11.2--11.3]{DolgachevKondoBall}.

We first place the cubic-line construction in this eigenperiod moduli
problem.  For a transverse pair $(C,L)$, the normal cover
\[
 \bar X=\{w^4=LC\}\subset\PP^3
\]
has three singularities analytically isomorphic to $w^4=uv$, hence three
rational double points of type $A_3$.  Its minimal resolution $X$ is a K3
surface, and $w\mapsto iw$ induces a purely non-symplectic automorphism
$\sigma$ of order four.  Artebani--Sarti's classification gives
\[
 (m,r,l,n,k,a)=(4,10,4,6,1,0)
\]
for this action and records the fixed locus as one elliptic curve, one
rational curve, and six isolated points; their Example~4.2 realizes the
same row by a quartic equal to a smooth cubic and a transverse line
\cite[Theorem~0.1, Table~1 and Example~4.2]{ArtebaniSarti}.  The three
exceptional chains determine the marked $A_3^{\oplus3}$ configuration in
$M$.  Averaging an ample class over $\langle\sigma\rangle$ gives an ample
class in $M\otimes\QQ$.  If the period lay on $\delta^\perp$ for a root
$\delta\in N$, then $\delta$ would be algebraic; Riemann--Roch would make
one of $\pm\delta$ effective, while the invariant ample class is orthogonal
to it.  This contradiction shows that the period lies in
$\BB^3\setminus\Hrho$.

Conversely, let $[\omega]\in\BB^3\setminus\Hrho$.  By
Dolgachev--Kond\=o there is a unique equivariant $M$-marked K3 surface
$(X,\sigma)$ in the chosen ample chamber with this period.  The chosen
simple roots of the three marked $A_3$ systems are effective and
indecomposable in that chamber, so the standard K3 cone description
represents them by three chains of smooth rational curves
\cite[Section~10]{DolgachevKondoBall}.  Their classes are fixed by $\sigma$, and the
fixed-locus type above determines the standard equivariant incidence along
each chain.  Contracting the chains gives an equivariant morphism
\[
 \varepsilon:X\longrightarrow\bar X
\]
onto a normal K3 surface with three $A_3$ singularities.  At each contracted
chain the completed local pair is
\[
 (\bar X,\sigma)\cong
 (\{w^4=uv\},(u,v,w)\mapsto(u,v,iw)).
\]
This is the toric contraction of the standard $A_3$ resolution; it is also
the local model in Artebani--Sarti's cubic-line example.

Form the quotient
\[
 \pi:\bar X\longrightarrow Y:=\bar X/\langle\sigma\rangle.
\]
It is smooth along the branch curves, and at a contracted chain one has
\[
 (\CC[[u,v,w]]/(w^4-uv))^{\mu_4}=\CC[[u,v]],
\]
so $Y$ is smooth.  The fixed lattice has rank ten, and contracting the nine
independent exceptional classes leaves a one-dimensional invariant
N\'eron--Severi space.  For a finite quotient, pullback identifies
$\NS(Y)_\QQ$ with $\NS(\bar X)_\QQ^{\langle\sigma\rangle}$; hence
$\rho(Y)=1$.

The quotient is a normal cyclic cover.  In the eigensheaf notation for
cyclic covers
\cite[Section~2]{PardiniAbelianCovers},
\[
 \pi_*\OO_{\bar X}
 =\OO_Y\oplus\mathcal L^{-1}\oplus\mathcal L^{-2}
 \oplus\mathcal L^{-3},
 \qquad B\in|\mathcal L^{\otimes4}|,
\]
and the canonical bundle formula is
\[
 K_{\bar X}=\pi^*(K_Y+3\mathcal L).
\]
The Du Val singularities of $\bar X$ are canonical and its resolution is a
K3 surface, so $K_Y\equiv-3\mathcal L$.  The fixed-locus classification
supplies two divisorial branch components, one smooth of genus one and one
smooth rational, meeting at the images of the three contracted chains.
Their local equation is $uv=0$, so all three intersections are transverse.
The branch divisor therefore has arithmetic genus
\[
 p_a(B)=1+0+3-2+1=3.
\]
Since $B\sim4\mathcal L$, adjunction gives
\[
 3=1+\frac{B(B+K_Y)}2=1+2\mathcal L^2,
\]
whence $\mathcal L^2=1$.  The class $\mathcal L$ lies on the positive ray of
the rank-one N\'eron--Severi group and is ample.  Thus $Y$ is a smooth del
Pezzo surface of index three and degree nine, so
\[
 Y\cong\PP^2,
 \qquad \mathcal L\cong\OO_{\PP^2}(1).
\]
The branch divisor is a plane quartic.  Its smooth genus-one component has
degree three by the plane genus formula, and the rational component has
degree one.  Hence
\[
 B=C+L
\]
with $C$ a smooth plane cubic and $L$ a line.  The local equations above and
B\'ezout's theorem show that $C\cap L$ consists of three distinct transverse
points.

The two constructions are inverse.  Local Torelli makes the stable-marked
period map locally biholomorphic, global Torelli makes it injective, and the
eigenperiod theorem supplies surjectivity.  Quotienting by the marking group
and rigidifying the central deck automorphism gives the asserted orbifold
and coarse-space isomorphisms.

It remains to identify the divisor.  A general point of the boundary of the
cubic-line moduli has one additional ordinary node in the quartic branch
curve.  The cyclic cover has a transverse smoothing
\[
 w^4=uv+t.
\]
Its $A_3$ vanishing lattice contributes a one-dimensional $i$-eigenline, so
local monodromy is a complex reflection and its fixed hyperplane is a
component of $\Hrho$.  Conversely, every component of the
Dolgachev--Kond\=o root arrangement is excluded precisely because the
invariant polarization ceases to be ample; the quotient reconstruction
above then acquires an additional branch singularity.  Theorem
\ref{thm:M13-weighted-discriminant} identifies the reduced boundary of the
cubic-line moduli with the irreducible hypersurface $V(\Delta_{12})$, and
its pullback to signed-area coordinates is the short-root reflection
arrangement.  Therefore
\[
 (\Hrho/\Gamma_{1,(3)})_{\mathrm{red}}=V(\Delta_{12}),
\]
which proves the final assertion and justifies the notation $\Hshort$.
\end{proof}

\paragraph{Finite discriminant images and marking groups.}
Let
\[
 N\cong(\ZZ/2)^4\subset O(A_T,q_T)
\]
be the subgroup generated by the four coordinate-boundary monodromies, and
let $c\in N$ be the central involution induced by the Gaussian unit $i$.
The linear finite images and their effective projective quotients are summarized in Table~\ref{tab:finite-discriminant-images}.
\begin{table}[ht]
\tbl{Finite discriminant images and their effective projective marking groups.}{%
\begin{tabular}{@{}c|c|c|c@{}}
\toprule
\text{moduli level}&\text{linear image }$G$&$|G|$&$G/\langle c\rangle$\\
\midrule
\text{labelled squared areas}&$N$&16&$(\ZZ/2)^3$ of order 8\\
\text{unlabelled tetrahedra}&$W(B_4)=N\rtimes S_4$&384&$W(B_4)/\langle c\rangle$ of order 192\\
\text{unordered marked cubics}&$W(F_4)$&1152&$W(F_4)/\langle c\rangle$ of order 576\\
\bottomrule
\end{tabular}}
\label{tab:finite-discriminant-images}
\end{table}

The scalar $-I\in U(\Lambda)$ acts trivially on the discriminant group,
whereas $iI$ induces $c$; projectivization removes both scalars from the
ball action in the manner described by
Lemma~\ref{lem:stable-marking-completion}.

Define
\[
\begin{aligned}
 \widetilde\Gamma_A&:=\widetilde\Gamma_{\mathrm{st}},\\
 \widetilde\Gamma_B^*&:=\rho_{\mathrm{disc}}^{-1}(N),\\
 \widetilde\Gamma_B&:=\rho_{\mathrm{disc}}^{-1}(W(B_4)),\\
 \widetilde\Gamma_{1,(3)}&:=\rho_{\mathrm{disc}}^{-1}(W(F_4)),
\end{aligned}
\]
and let $\Gamma_A,\Gamma_B^*,\Gamma_B,\Gamma_{1,(3)}$ be their effective
projective images.  Then
\[
 \Gamma_A\subset\Gamma_B^*\subset\Gamma_B\subset\Gamma_{1,(3)},
 \qquad [\Gamma_{1,(3)}:\Gamma_B]=3.
\]

\begin{theorem}[Arithmetic ball quotients and tetrahedral reconstruction]
\label{thm:ball-quotients}
Let
\[
 \Mtetopen:=\Phi^{-1}(\Moneparthree)\subset\Mtet
\]
be the open tetrahedral reconstruction cover over smooth transverse marked
cubics.  Then
\[
 (\Mtetopen)^{\mathrm{an}}
 \cong \Gamma_B\backslash(\BB^3\setminus\Hshort),
\]
\[
 \Moneparthree^{\mathrm{an}}
 \cong \Gamma_{1,(3)}\backslash(\BB^3\setminus\Hshort).
\]
The map $\Mtetopen\to\Moneparthree$ is induced by the index-three inclusion
$\Gamma_B\subset\Gamma_{1,(3)}$ and agrees with the Chevalley
reconstruction cover for $W(B_4)\subset W(F_4)$.  The long-root mirrors are
retained in the ball complement; their image is the smooth enhanced-symmetry
divisor $V(-4p^3-27q^2)$.
\end{theorem}

\begin{proof}
The second isomorphism is Theorem~\ref{thm:cyclic-cover-torelli}.  The exact
discriminant calculation gives the linear image $W(B_4)$ for a chosen
tetrahedral reconstruction branch and $W(F_4)$ after forgetting that
branch.  Lemma~\ref{lem:stable-marking-completion} converts these linear
images to the effective projective groups.  The common central involution is
removed on both sides, so the inclusion remains of index three.  Theorem
\ref{thm:M13-weighted-discriminant} identifies the deleted short-root
mirrors with $V(\Delta_{12})$ and the retained long-root mirrors with
$V(-4p^3-27q^2)$.
\end{proof}

These arithmetic ball quotients give a Gaussian instance of Brent Doran's descendant version of the Deligne--Mostow hypergeometric story \cite{DeligneMostow,ACT,DoranCubic,DoranPullback,DoranThesis,DDH}.  They also fit the broader theme that explicit Picard--Fuchs systems and modular subvarieties can give concrete period uniformizations for special lattice-polarized K3 and Calabi--Yau moduli problems \cite{ClingherDoranSiegel,DDH}.  In the classical Deligne--Mostow construction, a cyclic-cover eigenspace local system over a configuration space of weighted points on $\PP^1$ carries a Hermitian form and, for special weights, has complex-ball monodromy.  Doran's descendant framework studies ball quotients obtained from such automorphism-eigenspace variations by finite pullback, specialization to constrained subfamilies, and finite quotient or enlargement of the marking group; depending on the automorphism, the natural arithmetic structure is Gaussian or Eisenstein.  In the present tetrahedral family the automorphism is $w\mapsto iw$, so the $i$-eigenspace of the K3 variation is a rank-four Gaussian local system with Hermitian signature $(1,3)$.  The tetrahedral constraints select the cover $\Mtetopen$, whose discriminant image is $W(B_4)$.  Forgetting which tetrahedral reconstruction branch has been chosen is exactly the invariant-theoretic passage from a $B_4$-marking to the $F_4$ quotient, so the full unordered marked-cubic space has discriminant image $W(F_4)$.  Thus the ball quotients above are a concrete Gaussian descendant: the cyclic-cover mechanism supplies the ball, while tetrahedral invariant theory and the discriminant calculation determine the precise arithmetic subgroups $\Gamma_B$ and $\Gamma_{1,(3)}$.  The channel Jacobians in Section~\ref{sec:channel} make this descendant structure explicit: their isotrivial $j=1728$ models have branch weights $(3,1^5)/4$ and Kodaira fibers $III^*+5III$.

\section{Real tetrahedral meaning: edge and channel coordinates}
\label{sec:real-tetrahedral-meaning}
This section has two purposes.  First, it explains why the algebraic variables used above are genuinely tetrahedral: the volume coordinate is the normalized Euclidean volume on the real chamber, and the three variables $X,Y,Z$ are the opposite-edge recoupling channels.  Second, it separates our face-area/volume K3 construction from Rudenko's non-Euclidean edge/angle theory while identifying the flat cofactor relation that connects them.  The $W(F_4)$ symmetry used in the reconstruction theorem is the finite Regge--Okamoto symmetry on signed face areas $A_i$; Rudenko's $W(D_6)$ symmetry acts on the six non-Euclidean edge/angle variables.

On the real Euclidean chamber, the fixed squared face areas $B_i$ give the classical two-dimensional shape space of a tetrahedron; the level sets of the normalized volume coordinate
\[
  \mathcal V=4D=81\operatorname{Vol}_{\mathrm{Euc}}^4
\]
are the real loci of the elliptic curves in the volume pencil.  The channel coordinates $X,Y,Z$ are the squared lengths of the three pair sums of face-area vectors, and so are the classical opposite-edge recoupling channels familiar from angular-momentum theory.

There is also an edge-length description.  Let $g_{ij}$ denote the homogeneous squared-edge coordinate opposite the pair of faces complementary to $\{i,j\}$; equivalently
\[
  g_{ij}=B_kB_l-x_{kl}^2,
  \qquad \{k,l\}=\{1,2,3,4\}\setminus\{i,j\}.
\]
The passage between area-Gram data and these edge-frame coordinates is quadratic in both directions.  After a linear normalization it is the Type~IV quadro-quadric Cremona transformation, or adjugate map, on $\PP(\operatorname{Sym}_3)$.  Appendix~\ref{sec:edgeframe} records the precise Heron identities and polynomial verification statements.  Thus the same elliptic curve can be read either as a fixed-area/fixed-volume cubic or as a sextic-normal edge-frame curve.

\paragraph{Kapovich--Millson edge bending.}
Choose the opposite edges $12$ and $34$, and orient the remaining four edge vectors as
\[
  \ell_1=\overrightarrow{13},\qquad
  \ell_2=\overrightarrow{32},\qquad
  \ell_3=\overrightarrow{24},\qquad
  \ell_4=\overrightarrow{41}.
\]
They form a closed spatial quadrilateral,
$\ell_1+\ell_2+\ell_3+\ell_4=0$, whose two diagonals are
\[
  \ell_1+\ell_2=\overrightarrow{12},
  \qquad
  \ell_2+\ell_3=\overrightarrow{34}.
\]
On the moduli space of spatial quadrilaterals with side lengths fixed, the diagonal length
$J_{12}=|\ell_1+\ell_2|$ is the Kapovich--Millson bending Hamiltonian: its flow rotates the first two edges rigidly about the diagonal axis while the complementary subpolygon is held fixed modulo overall rotation \cite{kapovich1996symplectic}.  In tetrahedral language this opens the dihedral angle about edge $12$ and varies the opposite diagonal $34$.  This gives an edge-frame counterpart of the familiar bending flows of the closed face-area polygon and supplies the real Hamiltonian comparison with the fixed-area K3 geometry.

The K3 surface organizes two coordinate polarizations of the same complexified tetrahedral phase space: an edge/Regge polarization and an opposite-edge channel polarization.  Here ``polarization'' means a choice of Darboux/Lagrangian coordinates in the symplectic and geometric-quantization sense.  Their local semi-flat relation supplies the phase-space mirror comparison, while Section~\ref{sec:rooted} develops the algebraic K3-level root-stack formulation.  Locally, if $\lambda_{\rm Regge}=\sum_e\theta_e\,d\ell_e$ denotes the Schlaefli one-form and $(J,\phi_J)$ is one channel pair, the change of polarization has the semi-flat form
\begin{equation*}
\begin{aligned}
  dG^{(J)}&=\sum_e\theta_e\,d\ell_e-J\,d\phi_J,\\
  d\widetilde G^{(J)}&=\sum_e\theta_e\,d\ell_e+\phi_J\,dJ.
\end{aligned}
\end{equation*}
This local semi-flat formula records the symplectic relation between the edge/Regge and opposite-edge channel polarizations.

\subsection*{Comparison with Rudenko's rational elliptic surfaces}
Rudenko attaches to a non-Euclidean tetrahedron a rational elliptic surface whose period data record six edge lengths and six dihedral angles, and whose Regge symmetries are related to a $W(D_6)$ action on the Picard lattice \cite{rudenko2022rational}.  His length--angle polarization and our face-area--channel polarization provide complementary elliptic realizations of tetrahedral geometry.  Our construction starts from four face areas, the volume determinant, and three opposite-edge channels and produces order-four K3 surfaces with finite images $W(B_4)\subset W(F_4)$.  Their bridge is the flat additive limit of polar duality.  If $G_\kappa$ is the spherical or hyperbolic vertex Gram matrix with edge lengths scaled by $\varepsilon$, then a direct expansion gives
\[
  \operatorname{adj}(G_\kappa)=4\varepsilon^4\operatorname{Gram}(N_i)+O(\varepsilon^6).
\]
In this sense the area-Gram Cremona transformation used here is the flat face-area/channel manifestation of the non-Euclidean length/angle correspondence in Rudenko's theory.  This expansion is a direct symbolic consequence of the cofactor formula.

\section{Channel fibrations and saturated lattice frames}
\label{sec:channel}

This section identifies three elliptic structures on the same cyclic K3 surface: the line-pencil channels, the saturated $D_4^{\oplus3}$ fibration, and the tetrahedral volume fibration.  These elliptic frames organize complementary parts of the saturated N\'eron--Severi lattice.  We also record the tetrahedral meaning of the saturated fibration: it is the K3-level organization of the edge-contraction and opposite-dihedral-degeneration boundary divisors in the three opposite-edge channels.

The K3 $X_B$ also carries three line-pencil, or channel, genus-one fibrations.  They are obtained by projecting the plane pair $(C_0,L)$ from the three points $P_X,P_Y,P_Z\in L\cap C_0$.  Equivalently, the affine pencil $X=\mathrm{constant}$ compactifies to the pencil of lines through $P_X$, and similarly for $Y$ and $Z$.  For the $X$-channel one obtains a binary quartic model
\(U_X^2+4XW_X^4=\Delta_X(X)\),
where
\[
\Delta_X(X)=
\prod_{\pm}\bigl(X-(A_1\pm A_2)^2\bigr)
             \bigl(X-(A_3\pm A_4)^2\bigr),
\]
and equivalently
\[
\Delta_X(X)=
\bigl(X^2-\sigma_1X+v_2-v_3\bigr)^2
-4X\bigl(X(v_1-v_3)+\sigma_1v_3-2\sigma_3\bigr).
\]
After the quartic base change
\(q_X^4=\Delta_X(X)/(4X)\),
the fiber becomes the fixed elliptic curve
\(\eta^2+\xi^4=1\),
of $j$-invariant $1728$.

\subsection{Channel covers and the eight-point Gaussian ancestor}
If one passes to the square-root channel coordinate $J$ with $X=J^2$, then the four branch values \((A_1\pm A_2)^2\) and \((A_3\pm A_4)^2\) become the eight points \(J=\pm(A_1\pm A_2)\) and \(J=\pm(A_3\pm A_4)\) on the $J$-line.  Thus each channel remembers a constrained eight-point configuration on \(\PP^1\), with the extra tetrahedral structure given by the two pairings
\[
  \{\pm(A_1+A_2),\pm(A_1-A_2)\},\qquad
  \{\pm(A_3+A_4),\pm(A_3-A_4)\}.
\]
This is the first place where the Gaussian descendant picture becomes visible inside the elementary channel geometry.  The Gaussian ancestral Deligne--Mostow case is the degree-four cyclic-cover local system with eight equal weights
\((1^8)/4=(1/4,\ldots,1/4)\),
equivalently the order-four cyclic cover of \(\PP^1\) branched at eight points with exponent one.  Kond\=o's ball uniformization of the moduli of eight ordered points on the projective line realizes this same Gaussian period problem by K3 surfaces \cite{KondoEightPoints}.  In elliptic-surface language, a convenient model is the isotrivial $j=1728$ K3 fibration
\(y^2=x^3+A_8(t)x\),
where $A_8$ has eight simple zeros; the eight simple zeros give Kodaira fibers $8III$.  The line-pencil Jacobians below are the stable-collision descendants of this picture: three of the eight simple branch points have coalesced into a single weight-$3/4$ point, and the fiber configuration changes from $8III$ to $III^*+5III$.

\subsection{Bisection lattice and the Jacobian}
The channel fibration over the original $X$-line is a genus-one fibration with bisection.  Its Jacobian, which carries the chosen section, has fiber type
\(III^*+5III\).
This distinction is essential for the lattice calculation.

Let $F$ be the fiber class and let $B$ be a rational bisection.  Then \(F^2=0\), \(F\cdot B=2\), and \(B^2=-2\).
Thus the fiber-bisection lattice is
\[
H_2=\begin{pmatrix}0&2\\2&-2\end{pmatrix}.
\]
The reducible-fiber root lattice of the Jacobian type is
\(R=E_7(-1)\oplus A_1(-1)^5\).
The unsaturated genus-one frame lattice is
\(M_0=H_2\oplus E_7(-1)\oplus A_1(-1)^5\),
with determinant
\(\det M_0=(-4)\cdot2\cdot2^5=-256\).
There is an index-two gluing class
\(h=F/2+\eta_{E_7}+\alpha_1+\cdots+\alpha_5\)
which is isotropic in the discriminant group.  Here $F/2$ denotes the nontrivial class contributed by the fiber-bisection lattice $H_2$, $\eta_{E_7}$ is the generator of the discriminant group of $E_7(-1)$, and the $\alpha_i$ are the five generators of the discriminant groups of the five $A_1(-1)$ summands.  With the standard discriminant quadratic forms, the displayed sum has value zero in $\QQ/2\ZZ$, so adjoining it gives an even overlattice.  The resulting overlattice $M$ has
\(\det M=-64\),
$A_M\cong(\ZZ/2)^6$, and its discriminant form is the direct sum of three copies of the discriminant form of $D_4(-1)$.  Thus $M$ is an indefinite even $2$-elementary lattice with signature $(1,13)$, length $a=6$, and parity invariant $\delta=0$.  Since $\operatorname{rk}M=14>a+2$, Nikulin's uniqueness theorem for indefinite even $2$-elementary lattices \cite{NikulinIntegral} applies: the invariants $(t_+,t_-,a,\delta)=(1,13,6,0)$ determine the isometry class.  Hence
\(M\cong U\oplus D_4(-1)^3\).
Thus
\[
  \left(H_2\oplus E_7(-1)\oplus A_1(-1)^5\right)^{\mathrm{sat}}
  \cong U\oplus D_4(-1)^3.
\]
By contrast, the Jacobian with section has trivial lattice
\(U\oplus E_7(-1)\oplus A_1(-1)^5\),
and its visible $2$-torsion section gives an index-two overlattice of discriminant $-16$.  The tetrahedral K3 itself has discriminant $-64$.

\subsection{Line pencils through branch points: the $E_7$ channel}
\label{subsec:line-pencil-gt}
The preceding channel fibrations concentrate the cyclic-four ramification into a $III^*$ fiber.  A closely related construction is obtained by fixing a point
\(p_i\in P=L\cap C_0\)
and taking the pencil of lines through $p_i$.  This construction is completely geometric downstairs in the plane pair $(L,C_0)$ and exposes the full weak-degree-two-del-Pezzo $E_7$ channel.  The next subsection constructs the saturated K3-level fibration realizing the $D_4$ mirror-complement lattice.

Choose coordinates so that \(p_i=[0:0:1]\) and \(L=\{X=0\}\).  A line through $p_i$ is written \(\ell_{[S:T]}\colon TX-SY=0\),
and may be parametrized by
\([X:Y:Z]=[SU:TU:V]\).
Since $p_i\in C_0$, the restriction of the cubic has a fixed factor $U$:
\(C_0(SU,TU,V)=UQ_{[S:T]}(U,V)\),
where
\(Q_{[S:T]}(U,V)=A(S,T)U^2+B(S,T)UV+\Gamma(S,T)V^2\)
is a binary quadratic, with $A,B,\Gamma$ homogeneous of degrees $3,2,1$ in $S,T$.  Restricting the cyclic cover
\(w^4=LC_0\)
to the line $\ell_{[S:T]}$ gives
\(w^4=S\,U^2Q_{[S:T]}(U,V)\).
For a general value of $[S:T]$ this is a smooth genus-one curve.  Geometrically, the branch divisor on the line has the form
\(2p_i+q+r\),
where $q+r$ is the residual intersection of $\ell_{[S:T]}$ with $C_0$ after subtracting the fixed point $p_i$.

The special values of this pencil have a simple interpretation.  Projection from $p_i$ defines a degree-two map
\(C_0\longrightarrow \PP^1_{[S:T]}\).
By Riemann--Hurwitz its ramification divisor has degree four.  These four ramification values are the tangent directions from $p_i$ to the cubic, counted with multiplicity.  The three points $L\cap C_0$ supply the branch-crossing lattice configurations, while the four tangent directions arise from the residual degree-two projection of the smooth cubic from the chosen point $p_i$.

\begin{proposition}[Jacobian of the line-pencil fibration]
\label{prop:line-pencil-jacobian}
For generic $(L,C_0,p_i)$, the Jacobian of the pencil-through-$p_i$ genus-one fibration on $X_B:w^4=LC_0$ is an isotrivial elliptic K3 fibration with $j=1728$ and singular fibers
\(III^*+5III\).
Its reducible-fiber root lattice is
\(E_7\oplus A_1^{\oplus5}\).
\end{proposition}

\begin{proof}
The Jacobian may be computed from the binary-quartic invariant of the curve
\(w^4=S\,U^2(AU^2+BUV+\Gamma V^2)\).
On the chart $V=1$, put $u=U/V$ and set $r=w^2/u$.  Then the intermediate conic is
\(r^2=S(Au^2+Bu+\Gamma)\).
Over the quadratic extension generated by $\alpha^2=S\Gamma$, the point $(u,r)=(0,\alpha)$ parametrizes this conic.  The resulting cubic invariant descends to the base and gives a $j=1728$ Jacobian \(J_i\colon y^2=x^3+\mathcal A_i(S,T)x\).
With the Weierstrass normalization used in this section, the coefficient is
\[
\begin{aligned}
  \mathcal A_i(S,T)&=S^3\Gamma(S,T)\Delta_i(S,T),\\
  \Delta_i(S,T)&=4A(S,T)\Gamma(S,T)-B(S,T)^2.
\end{aligned}
\]
Changing the Weierstrass coordinates by $x=u^2x'$, $y=u^3y'$ replaces $\mathcal A_i$ by $u^{-4}\mathcal A_i$, so only fourth-power rescalings are coordinate changes; the displayed normalization fixes this ambiguity.
The form $\mathcal A_i$ has degree
\(3+1+4=8\),
as required for a $j=1728$ elliptic K3 fibration over $\PP^1$.  For a model
\(y^2=x^3+\mathcal A(t)x\)
with $j=1728$, a simple zero of $\mathcal A$ gives a fiber of type $III$, while a triple zero gives a fiber of type $III^*$.  For generic data, the factor $S$ is triple, the linear factor $\Gamma$ is simple, and the quartic $\Delta_i$ has four simple roots.  Hence the singular fibers are
\(III^*+III+4III=III^*+5III\).
The corresponding root lattice is $E_7\oplus A_1^{\oplus5}$.
\end{proof}

\subsection{The channel Jacobian as a Gaussian descendant}
\label{subsec:channel-gaussian-descendant}
The preceding proposition identifies the channel Jacobian with the stable-collision descendant of the eight-point Gaussian ancestor described above.  Let
\(\mathcal A_i(S,T)=S^3\Gamma(S,T)\Delta_i(S,T)\)
be the degree-eight coefficient of the $j=1728$ Jacobian.  The factor $S^3$ records a triple branch point, while the linear factor $\Gamma$ and the four roots of $\Delta_i$ give five further simple branch points.  Thus the associated degree-four cyclic cover of the genus-zero base, \(C_i\colon z^4=\mathcal A_i(S,T)\), understood as the normalization of this equation in the total space of $\mathcal O_{\PP^1}(2)$, has Deligne--Mostow weight vector
\((3,1,1,1,1,1)/4=(3,1^5)/4\).
Equivalently, it is obtained from the Gaussian ancestral case $(1^8)/4$ by colliding three weight-$1/4$ branch points into one weight-$3/4$ branch point.  The Kodaira transition \(3III\rightsquigarrow III^*\) for the isotrivial $j=1728$ elliptic surface is the elliptic-surface manifestation of this stable collision; the remaining five simple branch points give the five $III$ fibers.

A Chevalley--Weil count gives the expected Gaussian ball dimension; see, for example, \cite{CandeloriChevalleyWeil} for this standard eigenspace formula in the setting of cyclic covers.  For the deck transformation $z\mapsto iz$, the Chevalley--Weil dimensions are
\[
  \dim H^{1,0}(C_i)_i=-1+\frac34+5\cdot\frac14=1,\qquad
  \dim H^{1,0}(C_i)_{-i}=-1+\frac14+5\cdot\frac34=3.
\]
Thus the corresponding Gaussian Hermitian eigenspace has signature $(1,3)$, matching the three-dimensional ball in the tetrahedral K3 period calculation.

The same cyclic curve also trivializes the isotrivial Jacobian.  After the base change $C_i\to\PP^1$, the equation \(J_i\colon y^2=x^3+\mathcal A_i(S,T)x\) becomes
\(y^2=x^3+z^4x\).
Setting $x=z^2X$ and $y=z^3Y$ gives the constant elliptic curve \(E_i\colon Y^2=X^3+X\),
so, over the smooth locus, $J_i\times_{\PP^1}C_i\cong E_i\times C_i$.  The deck transformation $z\mapsto iz$ acts in these product coordinates as
\((X,Y,z)\longmapsto(-X,iY,iz)\),
and $J_i$ is recovered, after resolving the quotient singularities, as the corresponding diagonal $\mu_4$ quotient of $E_i\times C_i$.  This product description concerns the Jacobian fibration; the original channel fibration is the associated genus-one torsor with bisection, whose lattice contribution is the $H_2$ term above.

Thus the elementary line pencil sees the full $E_7$ geometry of the weak degree-two del Pezzo.  For $p_i=P_X,P_Y,P_Z$ these are the geometric line-pencil realizations of the three $X$-, $Y$-, and $Z$-channel fibrations discussed above; the binary-quartic channel equations are the corresponding explicit coordinate presentations.  The $D_4$ mirror complement is realized by the saturated K3-level fibration constructed below.

\begin{lemma}[Sections from divisibility one]
\label{lem:divisibility-one-section}
Let $X$ be a K3 surface and let $F\in\NS(X)$ be a primitive nef isotropic
class.  Then $|F|$ defines a genus-one fibration.  Its multisection index is
\(\operatorname{div}(F)=\gcd\{F\cdot x:x\in\NS(X)\}\).  In particular, if
\(\operatorname{div}(F)=1\), the fibration has a section and is elliptic.
\end{lemma}

\begin{proof}
A primitive nef isotropic class on a K3 surface is semiample and its complete
linear system defines a genus-one fibration.  The degrees of divisor classes
on the generic fiber are exactly the integers $F\cdot x$, so their positive
generator is the index of the generic genus-one curve.  If this generator is
one, a divisor of fiber degree one restricts to a rational point on the
generic fiber; after subtracting vertical components and taking the effective
representative supplied by Riemann--Roch, its horizontal component is a
section.
\end{proof}

\begin{certifiedproposition}[Auxiliary saturated-lattice calculation]
\label{cert:saturated-fibration}
In the saturated basis used below, the companion exact lattice calculation
certifies the following statements.
\begin{enumerate}
\item The displayed classes $F_0$ and $F_{\mathrm{vol}}$ are primitive,
isotropic, and have divisibility one.
\item The effective roots perpendicular to $F_0$, modulo $\ZZ F_0$, are
exactly three mutually orthogonal $D_4$ systems, with the displayed simple
roots.
\item The effective roots perpendicular to $F_{\mathrm{vol}}$, modulo
$\ZZ F_{\mathrm{vol}}$, form exactly one $E_6$ system.
\item The stated pairwise intersection numbers among the volume, channel, and
saturated fiber classes hold in the integral N\'eron--Severi lattice.
\end{enumerate}
These statements consist of the integral Gram matrix, the coordinates of the
fiber and root classes, the chamber inequalities, and exhaustive root
enumerations.  The text proves geometric effectivity and nefness.  Section~\ref{subsec:saturated-residual-fibers} proves the residual singular-fiber types geometrically; the certificate supplies the integral lattice and root-enumeration data.
\end{certifiedproposition}

\subsection{The saturated $D_4^{\oplus3}$ fibration}
\label{subsec:saturated-d4-channel}
The marked weak degree-two del Pezzo has three distinguished $A_1$ roots coming from the three branch-crossing points.  Inside the $E_7$ root lattice of a degree-two del Pezzo their orthogonal complement is
\((A_1^{\oplus3})^\perp_{E_7}\cong D_4\).
The corresponding mirror lattice is therefore $D_4$.  The saturated N\'eron--Severi lattice of the cyclic K3 realizes this channel as the elliptic fibration constructed below.

Let
\(q_Y:X_B\longrightarrow Y_B\)
denote the quotient by the involution $w\mapsto -w$, followed by the minimal resolution on the weak degree-two del Pezzo side.  We write $h,e_1,\ldots,e_7$ for the usual degree-two del Pezzo basis, with $h$ the pullback of a line and the $e_i$ exceptional classes in the chosen tetrahedral marking.

The symbols $E_{1,a},E_{2,a},E_{3,a}$ denote the three components of the $A_3$ resolution chain over the branch-crossing point $a\in\{X,Y,Z\}$, ordered from the $L$-side to the $C_0$-side.  The class $\Theta_L$ is the global parity class that saturates the visible branch divisor lattice.  We use the saturated basis
\[
q_Y^*h,\\ q_Y^*e_2,\ldots,q_Y^*e_7,
E_{1,X},E_{1,Y},E_{1,Z},
E_{2,X},E_{2,Y},E_{2,Z},
\Theta_L,
\]
where
\(\Theta_L=(q_Y^*e_1-E_{1,X}-E_{1,Y}-E_{1,Z})/2\).
Equivalently,
\(q_Y^*e_1=2\Theta_L+E_{1,X}+E_{1,Y}+E_{1,Z}\).
The class
\(F_0=q_Y^*(h-e_1)\)
therefore becomes
\(F_0=q_Y^*h-E_{1,X}-E_{1,Y}-E_{1,Z}-2\Theta_L\).
It is primitive and isotropic: \(F_0^2=0\) and \(\operatorname{div}(F_0)=1\).
It is also perpendicular to the three visible $A_3$ chains over the points $X,Y,Z$ of $L\cap C_0$.  In the saturated lattice these three $A_3$ chains complete to three $D_4$ frames.

\begin{theorem}[Saturated $D_4^{\oplus3}$ elliptic fibration]
\label{thm:saturated-d4-fibration}
For very general tetrahedral data, the class
\(F_0=q_Y^*(h-e_1)\)
defines an elliptic fibration on $X_B$ with exactly three reducible fibers,
each of type $I_0^*$.  Its frame root lattice is
$D_4(-1)^{\oplus3}$ and its Mordell--Weil group is trivial.  The remaining
singular fibers have total Euler number six.
\end{theorem}

\begin{proof}
On the weak degree-two del Pezzo surface, $h-e_1$ is the base-point-free pencil
of lines through the point represented by $e_1$.  Pulling this pencil to the
K3 surface and removing the local fixed contributions gives
\[
F_0=q_Y^*h-E_{1,X}-E_{1,Y}-E_{1,Z}-2\Theta_L.
\]
Thus $F_0$ is effective and nef.  By the exact intersection calculation in
Proposition~\ref{cert:saturated-fibration}, it is primitive, isotropic, and has
divisibility one.  Lemma~\ref{lem:divisibility-one-section} therefore gives an
elliptic fibration with a section.

The three local $A_3$ chains are completed by the effective roots
\[
\beta_X=q_Y^*e_2,\qquad \beta_Y=q_Y^*e_4,\qquad \beta_Z=q_Y^*e_6.
\]
For each $a=X,Y,Z$, the four roots
\(E_{1,a},E_{2,a},E_{3,a},\beta_a\)
have negative $D_4$ Cartan matrix, with $\beta_a$ meeting only the middle
component $E_{2,a}$.  Proposition~\ref{cert:saturated-fibration} certifies both
effectivity in the $F_0$-chamber and exhaustion: there are no further
reducible-fiber roots in $F_0^\perp/\ZZ F_0$.  Hence the reducible fibers are
exactly three fibers of type $I_0^*$.

For a very general member, $\rho(X_B)=14$.  The trivial lattice of this
elliptic fibration is therefore
\[
\operatorname{Triv}(F_0)=U\oplus D_4(-1)^{\oplus3},
\]
which already equals $\NS(X_B)$.  The Shioda--Tate formula gives Mordell--Weil
rank zero, and equality of the trivial and N\'eron--Severi lattices rules out
nontrivial torsion.  Thus $\operatorname{MW}(F_0)=0$.

Finally, the three $I_0^*$ fibers contribute Euler number $18$, leaving residual Euler number $6$.  The next subsection identifies the residual Kodaira types geometrically.
\end{proof}

\subsection{The residual singular fibers}
\label{subsec:saturated-residual-fibers}
The saturated fibration admits a second presentation in which the residual
singular fibers are visible as tangent members of a plane-cubic projection.
Introduce the smooth one-Eckardt cubic surface
\[
  \mathcal S_B:\qquad C_0-LW^2=0.
\]
Blowing up its Eckardt point gives the marked weak degree-two del Pezzo surface
$Y_B$ used above.  In the exceptional system adapted to $F_0$, the marked
blow-down
\[
  \beta_B:Y_B\longrightarrow\PP^2
\]
contracts the seven curves $e_1,\ldots,e_7$.  The curve $e_1$ is the exceptional
curve over the Eckardt point, while $e_2,\ldots,e_7$ are the strict transforms
of the six pairwise skew lines in the chosen compatible sixer on
$\mathcal S_B$.  Put
\[
  p_1(B):=\beta_B(e_1).
\]
The ramification section $W=0$ maps to a smooth plane cubic
$\mathcal C_B\subset\PP^2$ which does not contain $p_1(B)$.  The pencil
$|h-e_1|$ becomes the pencil of lines through $p_1(B)$.  Away from the three
vertical Eckardt directions which produce the already identified $I_0^*$
fibers, the corresponding fiber of $X_B$ is the double cover of a line
$\ell$ through $p_1(B)$ branched over
\[
  p_1(B)+(\ell\cap\mathcal C_B).
\]
Thus the residual degenerations are governed by the degree-three projection
\[
  \rho_B:\mathcal C_B\longrightarrow\PP^1,
  \qquad
  x\longmapsto \overline{p_1(B)x}.
\]

Let $\mathcal P$ denote the moduli space of pairs $(C,p)$ consisting of a
smooth plane cubic and a point $p\in\PP^2\setminus C$, modulo projective
equivalence.

\begin{lemma}[Dominance of the projection-pair construction]
\label{lem:projection-pair-dominance}
After passing to the finite exceptional-system cover on which the classes
$h,e_1,\ldots,e_7$ are labelled, the marked blow-down construction defines a
dominant rational map
\[
  \Psi:\Mtet\dashrightarrow\mathcal P,
  \qquad
  B\longmapsto(\mathcal C_B,p_1(B)).
\]
\end{lemma}

\begin{proof}
The marked cubic-line pair $(C_0,L)$ determines the one-Eckardt cubic surface
$\mathcal S_B$ and its Eckardt point.  Choosing a compatible sixer is a finite
marking choice.  Blowing down that sixer and then the exceptional curve over
the Eckardt point gives the pair $(\mathcal C_B,p_1(B))$ described above.
Conversely, on the open locus where the cubic is smooth, the projection center
lies off it, and the exceptional configuration is in general position, this
is the standard reversible change between the marked one-Eckardt cubic-surface
presentation and the marked weak-del-Pezzo blow-down presentation.  Hence it
is a generically finite change of presentation on the three-dimensional marked
moduli space.  Since the tetrahedral map
$\Phi:\Mtet\dashrightarrow\Moneparthree$ is generically finite and dominant by
Corollary~\ref{cor:tet-degree-three-cover}, the composite map $\Psi$ is
dominant.
\end{proof}

\begin{lemma}[The flex-tangent exceptional divisor]
\label{lem:flex-tangent-divisor}
Let $\mathcal T\subset\mathcal P$ be the locus of pairs $(C,p)$ for which $p$
lies on the tangent line to $C$ at a flex point.  Then $\mathcal T$ is a proper
closed subset of $\mathcal P$.
\end{lemma}

\begin{proof}
In the universal smooth plane cubic, the flex scheme is finite of degree nine
over the cubic-moduli base.  Taking the tangent line at each flex and then its
incidence with the projection center gives a closed incidence locus whose
image in $\mathcal P$ is $\mathcal T$.  For a fixed smooth cubic this image is
the union of its nine flex tangents, so a general point of the plane avoids it.
Thus $\mathcal T$ is proper.
\end{proof}

\begin{proposition}[Ramification of a generic cubic projection]
\label{prop:generic-cubic-projection}
If $(C,p)\in\mathcal P\setminus\mathcal T$, projection from $p$ defines a
degree-three map $\rho:C\to\PP^1$ with six simple ramification points and six
distinct branch values.
\end{proposition}

\begin{proof}
Riemann--Hurwitz gives $\deg R_\rho=6$.  A ramification point is a point at
which the line through $p$ is tangent to $C$.  Ramification is non-simple
exactly when this tangent has contact order at least three, that is, when it is
a flex tangent through $p$.  This is excluded outside $\mathcal T$.  Two
distinct ramification points cannot have the same branch value, since that
would give a line tangent to a plane cubic at two distinct points, contrary to
B\'ezout.  This is the classical projection geometry used by
McMullen--Mukamel--Wright; see \cite[Section~7]{McMullenMukamelWright}.
\end{proof}

\begin{lemma}[A simple tangency gives an $I_1$ fiber]
\label{lem:simple-tangency-I1}
In the double-cover pencil above, a simple tangency of a line through $p_1(B)$
to $\mathcal C_B$ produces an irreducible nodal fiber, hence a Kodaira fiber of
type $I_1$.
\end{lemma}

\begin{proof}
Choose a local coordinate $x$ on the moving line near the tangency point and a
base coordinate $t$ centered at the tangent member.  Simple tangency puts the
two colliding branch points in the form $x^2-t=0$.  The other two branch
points remain distinct and contribute a unit, which can be absorbed after an
analytic change of the double-cover coordinate.  The total space is therefore
locally
\[
  z^2=x^2-t.
\]
It is smooth, while the central fiber has one ordinary node.  No additional
component is introduced, so the minimal elliptic fiber is of type $I_1$.
\end{proof}

\begin{theorem}[Residual fibers of the saturated fibration]
\label{thm:saturated-residual-I1}
For very general tetrahedral data, the saturated elliptic fibration has
singular-fiber configuration
\[
  3I_0^*+6I_1.
\]
\end{theorem}

\begin{proof}
By Lemma~\ref{lem:projection-pair-dominance}, a very general tetrahedral point
maps outside the proper flex-tangent locus of
Lemma~\ref{lem:flex-tangent-divisor}.  Proposition~\ref{prop:generic-cubic-projection}
then gives six distinct simple tangent directions for $\rho_B$.  Avoidance of
the three vertical Eckardt directions is an additional open condition, and
holds on the same very general locus.  By
Lemma~\ref{lem:simple-tangency-I1}, these six tangent members give six fibers
of type $I_1$.

Theorem~\ref{thm:saturated-d4-fibration} already gives exactly three reducible
fibers of type $I_0^*$ and leaves residual Euler number six.  Since the six
nodal fibers contribute precisely six, there are no further singular fibers.
The equality
\[
  3\cdot e(I_0^*)+6\cdot e(I_1)=3\cdot6+6=24=e(X_B)
\]
therefore supplies an independent consistency check for the
residual Kodaira types.
\end{proof}

This is the additive fibration that realizes, in the tetrahedral family, the $D_4$ mirror-complement lattice predicted by the Giovenzana--Thompson perspective.  Each $I_0^*$ fiber carries a $D_4$ root lattice, matching the $D_4$ complement of the marked $A_1^{\oplus3}\subset E_7$ weak del Pezzo data.  The three copies reflect the three branch-crossing points of the tetrahedral cubic-line pair.  Notice that this fibration is invisible in the naive branch divisor lattice; it uses the parity class $\Theta_L$ and hence belongs intrinsically to the saturated K3 lattice.

\paragraph{Tetrahedral meaning of the $I_0^*$ fibers.}
Choose signed face areas $A_i$ with $B_i=A_i^2$.  The $X$-channel remembers the opposite-edge pairing $(12|34)$ through
\[
  X=(N_1+N_2)^2=(N_3+N_4)^2,
\]
and its four special channel values split into the two quadratic boundary factors
\[
  G_{12}=(X-(A_1+A_2)^2)(X-(A_1-A_2)^2),
\]
\[
  G_{34}=(X-(A_3+A_4)^2)(X-(A_3-A_4)^2).
\]
Similarly the $Y$-channel has the two factors $G_{14}$ and $G_{23}$, and the $Z$-channel has the two factors $G_{13}$ and $G_{24}$.  Thus a single line-pencil channel packages an opposite-edge pair, while the two quadratic factors distinguish the two complementary boundary degenerations in that pair.  In geometric terms, one factor records contraction of one member of the opposite-edge pair, equivalently degeneration of the dihedral angle associated with the other member.  The complementary factor interchanges the two roles.  This is the distinction that is lost if one only says ``the dihedral angle goes to zero'' without specifying the opposite-edge pair.

The saturated $D_4^{\oplus3}$ fibration is the K3-level, sheet-resolved edge-contraction fibration.  Each of its three $I_0^*$ fibers contains the local $A_3$ chain resolving the cyclic cover singularity and one additional saturated root selecting one of the two complementary edge-contraction boundary divisors in the corresponding channel.

The Cremona edge frame makes this boundary interpretation concrete.  On the standard affine chart $L=1$, the cofactor identities give
\[
  4g_{12}=-G_{34},\qquad 4g_{34}=-G_{12},
\]
and similarly in the other two channels.  Thus the two quadratic factors in one area channel are, up to normalization, the homogeneous squared lengths of the two omitted opposite edges.  The additional saturated root in each $I_0^*$ fiber may therefore be read as selecting one of the two endpoint degenerations of the corresponding Kapovich--Millson edge-bending channel.  This identifies the boundary geometry of the saturated fibration with the endpoint degenerations of the Kapovich--Millson edge-bending channels.

The intrinsic base coordinate is determined by the primitive nef lattice class above.  A compatible pencil on the weak degree-two del Pezzo model would express it as a contact-conic formula in the plane variables $X,Y,Z,w$.

\subsection{The volume fiber in the saturated lattice}
\label{subsec:volume-fiber-saturated}
We now mark the distinct volume fiber in the same saturated basis, making its relation to the Giovenzana--Thompson picture explicit.

Let $R_L$ and $R_C$ denote the strict transforms on the order-four cover of the ramification curves over $L$ and $C_0$, respectively.  The volume root coordinate is
\(t=w/L\) and \(t^4=\mathcal V=C_0/L^3=4D\).
The fiber over $t=0$ is the ramification curve over $C_0$, so the geometric volume fiber class is
\(F_{\mathrm{vol}}=R_C\).
In the saturated basis used above this class is
\(F_{\mathrm{vol}}=(0,0,0,0,0,0,0,2,2,2,1,1,1,3)\).
Since $R_L=\Theta_L$, this may be written in the affine $IV^*$ form
\[
  F_{\mathrm{vol}}=3R_L+\sum_{a=X,Y,Z}(2E_{1,a}+E_{2,a}).
\]

\begin{theorem}[The volume elliptic fibration]
\label{thm:volume-fiber-saturated}
For generic tetrahedral data, the class $F_{\mathrm{vol}}=R_C$ defines an
elliptic fibration with singular fibers
\[
IV^*+16I_1.
\]
Its reducible-fiber root lattice is $E_6(-1)$, and for a very general member
its Mordell--Weil rank is six.
\end{theorem}

\begin{proof}
The local resolution of $w^4=uv$ has multiplicities $3,2,1$ from the
$L$-branch side and $1,2,3$ from the $C_0$-branch side.  Consequently
\[
  \operatorname{div}(L)=4R_L+
  \sum_a(3E_{1,a}+2E_{2,a}+E_{3,a}),
\]
and, after expressing the cubic in the class $3h$,
\[
  3\operatorname{div}(L)=4R_C+
  \sum_a(E_{1,a}+2E_{2,a}+3E_{3,a}).
\]
Together with
\(q_Y^*e_1=2\Theta_L+E_{1,X}+E_{1,Y}+E_{1,Z}\),
these relations identify $R_L=\Theta_L$ and give
\[
F_{\mathrm{vol}}=R_C
 =3R_L+\sum_{a=X,Y,Z}(2E_{1,a}+E_{2,a}).
\]
The class is the fiber over $t=0$ of the resolved rational map
\(t=w/L\), so it is effective and nef.  Proposition~\ref{cert:saturated-fibration}
certifies that it is primitive, isotropic, and of divisibility one; hence
Lemma~\ref{lem:divisibility-one-section} supplies a section.

The displayed components form the affine $E_6$ diagram of a fiber of type
$IV^*$.  The exhaustive chamber calculation in
Proposition~\ref{cert:saturated-fibration} shows that $E_6$ is the complete
reducible-fiber root system.

The geometric construction determines the residual fibers and the Euler
number alone.  Downstairs, the tetrahedral rational elliptic surface has
configuration $IV^*+4I_1$, because the finite discriminant of the volume
pencil has four simple roots.  The K3 volume fibration is obtained by the
cyclic degree-four volume-base change, ramified only at the zero and infinite
volume points.  For generic $B$, the four nodal values avoid the branch
points, and each has four distinct preimages.  They therefore yield sixteen
$I_1$ fibers, while the resolved fiber at infinity is the displayed $IV^*$
fiber.  This proves the claimed configuration.

For a very general member, $\rho(X_B)=14$.  Since the only reducible-fiber
root lattice has rank six, the Shioda--Tate formula gives
\[
\operatorname{rank}\operatorname{MW}(F_{\mathrm{vol}})=14-2-6=6.
\]
No assertion about the torsion subgroup is needed here; an exact torsion
identification, if desired, should be supplied separately from an explicit
Weierstrass model.
\end{proof}

\subsection{The $2,3,4$ incidence dictionary}
\label{subsec:volume-rooted-d4-correspondence}
The volume, line-pencil channel, and saturated $D_4^{\oplus3}$ fibrations are related by their intersection pairing and shared branch configurations.  Let $F_{\mathrm{ch},a}$ denote the fiber class of one of the three channel fibrations, for $a=X,Y,Z$, and let $F_0=q_Y^*(h-e_1)$ denote the saturated $D_4^{\oplus3}$ fiber class.  In the saturated lattice one computes
\[
  F_{\mathrm{vol}}\cdot F_{\mathrm{ch},a}=2,
  \qquad
  F_{\mathrm{vol}}\cdot F_0=3,
  \qquad
  F_{\mathrm{ch},a}\cdot F_0=4.
\]
Thus the three elliptic structures see one another by degree $2$, $3$, and $4$ maps on their generic fibers.

Concretely, a generic volume fiber is the plane cubic in the volume pencil.  The channel coordinate restricts to the degree-two projection from one of the base points $P_X,P_Y,P_Z$, so channel fibers cut a $g^1_2$ on a volume fiber.  The saturated $D_4^{\oplus3}$ fibration cuts a $g^1_3$ on a volume fiber, reflecting the equality $F_{\mathrm{vol}}\cdot F_0=3$.

Conversely, on a channel genus-one fiber, the volume coordinate is again a degree-two function, while the saturated $D_4^{\oplus3}$ coordinate is a degree-four function.  Finally, on a generic fiber of the saturated $D_4^{\oplus3}$ fibration, the volume coordinate has degree three and each channel coordinate has degree four.  The incidence dictionary is therefore recorded in Table~\ref{tab:incidence-dictionary}.
\begin{table}[ht]
\small
\renewcommand{\arraystretch}{1.15}
\tbl{Incidence degrees among the volume, channel, and saturated $D_4^{\oplus3}$ elliptic structures.}{%
\begin{tabular}{@{}ccc@{}}
\toprule
fiber of & first remaining system & second remaining system\\
\midrule
volume & channel $g^1_2$ & $D_4$ $g^1_3$\\
channel & volume $g^1_2$ & $D_4$ $g^1_4$\\
$D_4$ & volume $g^1_3$ & channel $g^1_4$\\
\bottomrule
\end{tabular}}
\label{tab:incidence-dictionary}
\end{table}

This dictionary is a useful way of remembering the geometry: volume, recoupling channel, and edge-contraction data are three different elliptic structures on the same K3, and their pairwise incidence degrees are $2$, $3$, and $4$.

The volume and saturated $D_4^{\oplus3}$ fibrations also share the branch subsystem
\(A_2^{\oplus3}\), generated by
\[
  \langle E_{1,X},E_{2,X}\rangle
  \oplus
  \langle E_{1,Y},E_{2,Y}\rangle
  \oplus
  \langle E_{1,Z},E_{2,Z}\rangle.
\]
The volume fibration uses these three $A_2$ arms together with the central component $\Theta_L=R_L$ to form the affine $IV^*$ fiber with class \(3\Theta_L+\sum_a(2E_{1,a}+E_{2,a})\).  The saturated $D_4^{\oplus3}$ fibration instead keeps the branch arms, includes the outer $A_3$ components, and attaches one saturated extra root to each branch-crossing lattice configuration to produce three $D_4$ frames.  In this precise sense the saturated transition is \(E_6\leadsto D_4^{\oplus3}\) through the shared subsystem $A_2^{\oplus3}$.

The two nef isotropic classes are distinct, meet in degree three, and organize the same branch data in complementary ways.

\subsection{Compatibility with the root-stack model}
The saturated $D_4^{\oplus3}$ fibration, the volume fibration, and the root-stack model play different roles.  The root-stack construction identifies the common K3 surface:
\[
  \text{weak del Pezzo}
  \quad\rightsquigarrow\quad
  X_B:w^4=LC_0
  \quad\leftarrow\quad
  \text{resolved plane}.
\]
The volume fibration on this K3 has frame $E_6$, while the saturated $D_4^{\oplus3}$ fibration has frame $D_4^{\oplus3}$.  The weak del Pezzo component has three marked $A_1$ curves, and
\((A_1^{\oplus3})^\perp_{E_7}\cong D_4\).
Thus the $D_4$ mirror complement appears as the root lattice of an $I_0^*$ fiber on the same K3 produced by the root-stack cyclic smoothing.  The elementary line-pencil Jacobians $III^*+5III$ remain important: they exhibit the ambient $E_7$ channel associated with the weak degree-two del Pezzo.  The volume fibration exhibits the ordinary additive $E_6$ channel.  The saturated $D_4^{\oplus3}$ fibration exhibits the root-stack mirror-complement lattice $D_4$ channel and has the tetrahedral meaning of an edge-contraction/dihedral-degeneration fibration.  Together these fibrations show that the same common order-four cyclic K3 carries the weak del Pezzo lattice, the volume additive channel, and the root-stack mirror-complement lattice, but in distinct elliptic fibrations.

This completes the fibration-and-lattice analysis.  The next section constructs a root-stack model whose index-one generic fiber is the same cyclic K3 surface; after that construction is in place, we return to the GT interpretation of the saturated lattice frames.

\section{The weak del Pezzo side and the Doran--Thompson mirror}
\label{sec:dt}

Throughout this section, the phrase \emph{weak del Pezzo side} refers to the weak degree-two del Pezzo surface $Y_B$ as the lattice-polarized quasi-Fano surface in the Doran--Thompson mirror-symmetry proposal.  It is distinct from the oriented double cover of the tetrahedral volume base discussed below.

\subsection{The weak degree-two del Pezzo surface}
Let $\bar Y_B\to\PP^2$ be the double cover \(\bar Y_B\colon y^2=LC_0\).
Equivalently, $\bar Y_B$ is the double cover branched over the quartic divisor $L+C_0$.  We write $Y_B$ for its minimal resolution.  Since $K_{\bar Y_B}=\pi^*(K_{\PP^2}+2H)=-\pi^*H$, the minimal resolution $Y_B$ has $-K_{Y_B}$ big and nef and $K_{Y_B}^2=2$; hence $Y_B$ is a weak degree-two del Pezzo surface.  At the three points of $L\cap C_0$, the branch divisor has ordinary normal crossings, and the double cover has $A_1$-singularities.  Resolving them gives three disjoint $(-2)$-curves \(F_X\), \(F_Y\), and \(F_Z\).
Thus
\[
  L_{\mathrm{tet}}=\langle F_X,F_Y,F_Z\rangle\cong A_1^{\oplus3}.
\]
For a degree-two weak del Pezzo, the orthogonal complement of the canonical class in the Picard lattice is the $E_7$ root lattice.  The $D_4$ complement can be checked explicitly in a standard degree-two marking.  Write
\[
  \Pic(Y_B)=\ZZ h\oplus\ZZ e_1\oplus\cdots\oplus\ZZ e_7,
  \qquad
  K_{Y_B}=-3h+e_1+\cdots+e_7,
\]
with $h^2=1$, $e_i^2=-1$, $h\cdot e_i=0$, and $e_i\cdot e_j=0$ for $i\neq j$.  The Weyl group $W(E_7)$ acts transitively on primitive orthogonal $A_1^{\oplus3}$ root subsystems whose orthogonal complement is of type $D_4$; this is the standard $D_4\oplus A_1^{\oplus3}$ root-subsystem orbit in the $E_7$ root lattice, in the usual Weyl-group classification of root subsystems \cite[Section~1.10]{HumphreysReflection}.  Therefore, after applying a Weyl-group change of degree-two marking, the three branch $A_1$-curves may be represented by the mutually orthogonal roots
\[
\begin{aligned}
  f_X&=2h-e_2-e_3-e_4-e_5-e_6-e_7,\\
  f_Y&=h-e_1-e_6-e_7,\\
  f_Z&=e_6-e_7.
\end{aligned}
\]
These three classes have square $-2$, are orthogonal to $K_{Y_B}$, and are pairwise orthogonal.  Their orthogonal complement inside $K_{Y_B}^{\perp}\cong E_7$ contains the four simple roots
\[
\begin{aligned}
  \delta_1&=-h+e_1+e_4+e_5,\\
  \delta_2&=-h+e_1+e_2+e_3,\\
  \delta_3&=-e_2+e_3,\\
  \delta_4&=h-e_1-e_3-e_4,
\end{aligned}
\]
whose intersection matrix is the negative $D_4$ Cartan matrix, with $\delta_4$ the central node.  Hence, in this Weyl-normal-form marking,
\(L_{\mathrm{tet}}^{\perp}\subset E_7\)
is isomorphic to $D_4$.

For the saturated fibration $F_0=q_Y^*(h-e_1)$, however, one should use an $F_0$-adapted representative of the same Weyl orbit.  In such a marking the three vertical branch $A_1$ classes may be taken as
\[
  F_X=h-e_1-e_2-e_3,
  \qquad
  F_Y=h-e_1-e_4-e_5,
  \qquad
  F_Z=h-e_1-e_6-e_7.
\]
They satisfy
\[
  (h-e_1)\cdot F_X=(h-e_1)\cdot F_Y=(h-e_1)\cdot F_Z=0.
\]
Thus the displayed normal-form roots $f_X,f_Y,f_Z$ are useful for checking the abstract $D_4$ complement in $E_7$, while the centered roots $F_X,F_Y,F_Z$ are the marking adapted to the explicit fiber class $F_0$.  This distinction prevents one from mistaking the line-pencil $E_7$ channel for the saturated $D_4^{\oplus3}$ fibration.

\subsection{Doran--Thompson prediction}
Doran and Thompson formulate mirror symmetry for lattice-polarized weak del Pezzo surfaces in terms of rational elliptic Landau--Ginzburg models \cite[Definition~3.1, Tables~3.1 and~4.1, Conjecture~5.1]{DoranThompson}, in a framework compatible with the broader Doran--Harder--Thompson Tyurin/Landau--Ginzburg gluing principle \cite{DHTTyurin}.  In degree $2$ the weak del Pezzo side has root lattice $E_7$.  For
\(L=A_1^{\oplus3}\subset E_7\)
the mirror-complement lattice is
\(\check L=L^\perp\cong D_4\).
Thus, the ordinary Doran--Thompson dictionary predicts a type-two $D_4$-polarized rational elliptic Landau--Ginzburg model.  In the tetrahedral family this gives the lattice-polarized mirror guide.  The tetrahedral rational elliptic surface constructed below has the additive fiber $IV^*$, and the $D_4$ mirror complement is realized only after passing to the common order-four K3 root cover.  On that K3, the elementary line-pencil fibrations exhibit the ambient $E_7$ geometry, while the saturated $D_4^{\oplus3}$ fibration of Section~\ref{subsec:saturated-d4-channel} realizes the mirror-complement lattice predicted by the marked weak degree-two del Pezzo.

\subsection{The tetrahedral LG surface}
The rational elliptic surface constructed in Section~\ref{subsec:volume-pencil-early} is the tetrahedral Landau--Ginzburg surface.  Namely, the volume pencil is
\[
  C_0-4DL^3=0,
  \qquad\Longleftrightarrow\qquad C_0-\mathcal V L^3=0\text{ with }\mathcal V=4D,
\]
and its resolved base-ideal blowup
\(R_B=\Bl_{V(C_0,L^3)}\PP^2\)
has fiber configuration \(R_B\colon IV^*+4I_1\).
In this section the cubic pencil is viewed as the tetrahedral Landau--Ginzburg model.

The Landau--Ginzburg superpotential is
\(W_{\mathrm{tet}}=D=(C_0/L^3)/4\).
Equivalently the channel pencil coordinate is $\mathcal V=C_0/L^3=4D$.

\subsection{Orientation double cover and the natural moduli base}
The distinction between the $O(3,\CC)$ and $SO(3,\CC)$ quotients is visible on the base of this pencil, but the coordinate should be stated carefully.  The $O(3,\CC)$ quotient forgets the sign of the oriented area-vector triple product
\(\Delta_A=N_1\cdot(N_2\times N_3)\),
and hence the natural unoriented coordinate is
\(D=\Delta_A^2\).
This is the base on which the tetrahedral volume pencil above has fiber configuration
\(IV^*+4I_1\).

The $SO(3,\CC)$ quotient remembers the orientation character.  It is therefore the quadratic base change
\(D=\Delta_A^2\).
This cover is branched over $D=0$ and $D=\infty$.  For generic $B$, the fiber over $D=0$ is the smooth zero-volume cubic $C_0$, while the fiber over $D=\infty$ is the additive $IV^*$ fiber.  Under the ramified quadratic base change,
\(IV^*\longmapsto IV\),
while the four finite nodal fibers split into eight nodal fibers.  Thus the oriented area-volume rational elliptic surface has fiber configuration
\(IV+8I_1\).
The orientation double cover records the sign of $\Delta_A$.  The weak del Pezzo surface $Y_B:y^2=LC_0$ and the fourth-root base change $\mathcal V=4D=t^4$, with $t^2=2\Delta_A$, form the subsequent cyclic root tower leading to the K3 surface.
$X_B$ is the cyclic root-stack refinement of the oriented tetrahedral moduli surface obtained by adjoining the additional root datum above the oriented area-volume determinant $\Delta_A$.

\begin{proposition}[Common cyclic-cover identity]
\label{prop:common-cyclic-cover-identity}
The weak degree-two del Pezzo cover
\[
  Y_B:\ y^2=LC_0
\]
and the fourth-root base change of the tetrahedral volume pencil produce the same order-four K3 surface.  Explicitly, adjoining $y=w^2$ on the first side and making the base change
\[
  \mathcal V=4D=t^4,\qquad w=tL
\]
on the second side both give
\[
  X_B:\ w^4=LC_0.
\]
\end{proposition}

\begin{remark}[Mirror interpretation]
Proposition~\ref{prop:common-cyclic-cover-identity} gives the exact algebraic identity underlying the root-stack mirror correspondence developed in Section~\ref{sec:rooted}.
\end{remark}

\subsection{The common order-four cyclic K3}
\label{sec:selfmirror}

The common order-four root feature is most simply seen at the level of the fourth-root equation.

On the weak del Pezzo side, $Y_B$ is the intermediate double cover \(Y_B\colon y^2=LC_0\).
Taking the next square root, $y=w^2$, gives \(X_B\colon w^4=LC_0\).

On the Landau--Ginzburg mirror side, the coordinate is
\(\mathcal V=4D=C_0/L^3\).
Taking the fourth-root base change
\(\mathcal V=4D=t^4\)
and setting
\(w=tL\)
gives
\(w^4=t^4L^4=\mathcal V L^4=(C_0/L^3)L^4=LC_0\).
Thus both sides produce the same K3 surface
\(X_B:w^4=LC_0\).

The two ordinary rational elliptic surfaces retain their respective fiber configurations.  A generic anticanonical line-pencil blowup of the weak del Pezzo gives an elliptic surface with fibers
\(3I_2+6I_1\),
whereas the tetrahedral LG surface has
\(IV^*+4I_1\).
Their common $\ZZ/4\ZZ$ root construction is the order-four cyclic K3 $X_B$.

\section{Root-stack interpretation and open smoothing problem}
\label{sec:rooted}
We now formulate the root-stack interpretation of Proposition~\ref{prop:common-cyclic-cover-identity}.  The local cyclic-cover construction is exact, and Conjecture~\ref{conj:root-stack-smoothing} states the corresponding global semistable smoothing problem.  The exact cyclic cover appearing throughout is
\[
  X_B:\quad w^4=LC_0.
\]
We separate three levels of assertion: the proved half-boundary identity, the local Kummer equation, and the proposed global gluing/smoothing picture.  Only the first two are established in this section.

\subsection{The coarse surfaces and the half-boundary identity}
Let $Y_B$ be the weak degree-two del Pezzo double cover
\[
  y^2=LC_0.
\]
Blowing up the three points of $L\cap C_0$ in the way dictated by the volume pencil gives a rational surface $S_Y$ whose boundary contains the strict transform $C_Y$ of the elliptic curve, the strict transform $R_L$ of the ramification line, and three exceptional chains.  The boundary class on $S_Y$ satisfies
\[
  -K_{S_Y}\sim 2R_L+\sum_i A_i',
  \qquad
  C_Y\sim 3R_L+\sum_i A_i',
\]
and hence
\[
  K_{S_Y}+\frac12\left(C_Y+R_L+\sum_iA_i'\right)\sim0.
\]
Thus the natural log Calabi--Yau structure requires the root-stack structure.  On the plane side the corresponding root-stack structure is obtained from
\[
  \mathcal V=t^4,
  \qquad
  w=tL,
\]
while on the weak del Pezzo side the same order-four root is obtained by adjoining $w$ with $y=w^2$.

\subsection{Proposed root-stack central model}
The proposed central object would be obtained by gluing the root-stack weak-del-Pezzo side to the root-stack volume side along the elliptic curve, with the fourth-root coordinate identified on both sides.  Locally at a branch crossing the index-one cover has the standard Kummer form
\[
  w^4=uv,
\]
where $u=0$ and $v=0$ are the two local boundary branches.  Away from the branch crossings the construction is the ordinary fourth-root cover of the boundary divisor.  The compatibility of these local charts is encoded by the same root data that define
\[
  X_B:\quad w^4=LC_0.
\]
These local identities give the common cyclic-cover equation and the local models for the global gluing problem.

\begin{proposition}[Local fourth-root model]
\label{prop:rooted-index-one-cover-model}
At each transverse branch crossing of $L+C_0$, the cyclic K3 cover has the local equation
\[
  w^4=uv.
\]
The minimal resolution is an $A_3$ chain, and the three such chains are among the effective roots used in the saturated $D_4^{\oplus3}$ calculation of Section~\ref{subsec:saturated-d4-channel}.
\end{proposition}

\begin{proof}
Choose local coordinates in which the two reduced branch components are $u=0$ and $v=0$.  The fourth-root cover of their union is $w^4=uv$, an $A_3$ singularity.  Its minimal resolution gives the stated chain.  The global identification of these exceptional curves with the roots used in Section~\ref{subsec:saturated-d4-channel} follows from the cyclic-cover resolution already used there.
\end{proof}

\begin{conjecture}[Root-stack gluing and smoothing]
\label{conj:root-stack-smoothing}
The weak-del-Pezzo and volume-pencil root constructions admit a compatible global root-stack gluing along the common elliptic boundary, and this glued object has a smoothing whose generic cyclic cover is $X_B:w^4=LC_0$.
\end{conjecture}

The local equations and the line-bundle identities above motivate this conjecture, but a complete proof would require a global construction of the root stacks, verification of the gluing cocycle, and a deformation-theoretic smoothing argument.  None of these claims is used in the preceding theorems.

\subsection{Proposed root-stack GT dictionary}
The tetrahedral example gives a root-stack prototype for the Doran--Thompson/Giovenzana--Thompson picture.  The weak degree-two del Pezzo carries an $A_1^{\oplus3}$ marking, whose mirror-complement lattice is $D_4^{\oplus3}$ after taking the cyclic index-one cover and saturating.  The volume fibration supplies the Landau--Ginzburg side, while the saturated $D_4^{\oplus3}$ fibration supplies the saturated mirror-complement lattice frame.  The dictionary suggested by this example is summarized in Table~\ref{tab:root-stack-gt-dictionary}.
\begin{table}[ht]
\tbl{Proposed root-stack Giovenzana--Thompson dictionary for the tetrahedral K3 construction.}{%
\begin{tabular}{@{}p{0.31\textwidth}|p{0.58\textwidth}@{}}
\toprule
\textbf{ordinary GT ingredient} & \textbf{tetrahedral root-stack interpretation}\\
\midrule
weak del Pezzo pair & $(Y_B,L+C_0)$ with fourth-root boundary\\
LG pencil & $C_0-\mathcal V L^3=0$, $\mathcal V=t^4$\\
common K3 & $X_B:w^4=LC_0$\\
mirror-complement lattice & saturated $D_4^{\oplus3}$ frame\\
\bottomrule
\end{tabular}}
\label{tab:root-stack-gt-dictionary}
\end{table}

The remaining global problem is to formulate root-stack Tyurin/GT data for cyclic covers, prove the corresponding gluing and smoothing theorem, and compute the mirror lattices after saturation on the cover.

\section{Concluding perspective}
\label{sec:conclusion}
The fixed-area tetrahedral problem leads naturally from a two-dimensional Gram quotient to a three-dimensional moduli space of cyclic K3 surfaces.  The zero-volume cubic and its marked line provide the bridge: their cyclic degree-four cover carries the distinguished square-four polarization, the order-four automorphism, and the elliptic structures through which tetrahedral volume and recoupling channels become visible on one surface.

The moduli statement is explicit on both sides.  The coarse space of smooth genus-one curves with a reduced unordered divisor of degree three is the complement of the weighted-degree-twelve hypersurface $V(\Delta_{12})$ in $\PP(1,3,4,6)$.  The cyclic-cover Torelli theorem identifies this space with the complement of the short-root mirrors in a Gaussian arithmetic ball quotient.  The reconstruction cubic realizes the index-three passage $W(B_4)\subset W(F_4)$, its discriminant is $2^{14}3^6\Delta_{12}$, and its three branches carry the triality action.  The long-root divisor remains inside the smooth moduli space as an enhanced-symmetry locus.

For a very general member, the saturated N\'eron--Severi lattice is
\[
  U\oplus D_4(-1)^{\oplus3},
\]
while the Gaussian transcendental lattice has signature $(1,3)$.  The volume fibration, the three line-pencil channel fibrations and their Jacobians, and the saturated $D_4^{\oplus3}$ fibration give complementary geometric frames on this lattice.  Together they distinguish the volume coordinate, the individual opposite-edge channels, and the simultaneous channel configuration without conflating their associated genus-one structures.

The invariant-theoretic and exceptional-algebra comparisons place this geometry in a broader hierarchy.  Vinberg's graded-Lie-theoretic construction is the structural origin of the $F_4/B_4$ quotient, with the four-qubit representation providing its Cartan realization.  The tetrahedral cubic is also the normal-cone residual equation of the Painlev\'e VI Fricke family and a triality slice of the Albert cubic norm; the cyclic branch quartic is the corresponding one-sided Freudenthal slice.  On the real chambers, these structures retain their original meaning in terms of face areas, Euclidean volume, edge variables, and quantum recoupling channels.

The weak del Pezzo, Landau--Ginzburg, and volume-pencil models suggest a further global synthesis through a root-stack Tyurin degeneration.  The exact local cover and divisor identities established here motivate Conjecture~\ref{conj:root-stack-smoothing}; constructing its global gluing and smoothing is a separate degeneration problem.  The present paper supplies the invariant quotient, K3 Torelli theorem, lattice and monodromy certificates, and elliptic geometry needed to formulate that next step precisely.

\section*{Acknowledgments}
The research of C.F.D. was supported by the Natural Sciences and Engineering Research Council of Canada through the NSERC Discovery Grant ``Fibration and Degeneration in Calabi--Yau Geometry'' (RGPIN-2024-05855), and by the NSERC Alliance--Alberta Innovates Advance Program (252608224). C.F.D. also acknowledges support from the Center of Mathematical Sciences and Applications at Harvard University and the Distinguished Visiting Professorship of Mathematics and Physics at Bard College.

This work was initiated while H.M.H. was supported by John Templeton Foundation Grant No.~62312 as part of the project ``The Quantum Information Structure of Spacetime'' (QISS).  The opinions expressed in this work are those of the authors and do not necessarily reflect the views of the John Templeton Foundation.  H.M.H. also gratefully acknowledges support from the Perimeter Institute for Theoretical Physics through its affiliation program.  Research at Perimeter Institute is supported by the Government of Canada through Industry Canada and by the Province of Ontario through the Ministry of Economic Development and Innovation.

E.~P.-P. has received support from the Agence nationale de la recherche (ANR), grant agreements ANR-19-CE40-0018 (De Rerum Natura) and ANR-20-CE40-0026-01 (Symmetries and moduli spaces in algebraic geometry and physics), and from the European Research Council under the European Union's Horizon Europe research and innovation programme, grant agreement 101040794 (10000 DIGITS).  E.~P.-P. is currently funded by the European Union through ERC Synergy Grant MaScAmp 101167287.  The views and opinions expressed are those of the authors only and do not necessarily reflect those of the European Union or the European Research Council; neither the European Union nor the granting authority can be held responsible for them.

\appendix
\renewcommand{\thesection}{A.\arabic{section}}
\setcounter{equation}{0}
\setcounter{table}{0}
\setcounter{figure}{0}
\renewcommand{\theequation}{A.\arabic{equation}}
\renewcommand{\thetable}{A.\arabic{table}}
\renewcommand{\thefigure}{A.\arabic{figure}}

\section{Edge-frame coordinates and the Cremona transformation}
\label{sec:edgeframe}
This appendix records a concise summary of the edge-frame identities used in Section~\ref{sec:real-tetrahedral-meaning}.

For a tetrahedron with squared face areas $B_i$ and Gram coordinates $x_{ij}$, define homogeneous squared-edge coordinates
\[
  g_{ij}=B_kB_l-x_{kl}^2,
  \qquad \{k,l\}=\{1,2,3,4\}\setminus\{i,j\}.
\]
These are quadratic functions of the area-Gram coordinates.  Conversely, the cofactors of the edge Gram matrix recover the face-area Gram coordinates, again quadratically.  After a linear change of coordinates this mutual quadratic transformation is the adjugate map on $\PP(\operatorname{Sym}_3)$, hence the Type~IV quadro-quadric Cremona transformation of Pirio--Russo \cite{PirioRussoJC}.

\begin{proposition}[Homogeneous Heron and channel identities]
\label{prop:homogeneous-heron-identities}
Let $H(a,b,c)=2ab+2ac+2bc-a^2-b^2-c^2$ be the homogeneous Heron polynomial.  With $\mathcal V=4D$, the edge-frame coordinates satisfy
\[
  H(g_{23},g_{24},g_{34})=B_1\mathcal V,
  \qquad \ldots,
  \qquad
  H(g_{12},g_{13},g_{23})=B_4\mathcal V,
\]
where the omitted identities are obtained by permuting the face labels.  The three opposite-edge channel quadrics satisfy
\[
  X\mathcal V=16Q_X,
  \qquad
  Y\mathcal V=16Q_Y,
  \qquad
  Z\mathcal V=16Q_Z,
\]
for explicit quadratic forms $Q_X,Q_Y,Q_Z$ in the six $g_{ij}$.
\end{proposition}

\begin{proof}
Substitute $g_{ij}=B_kB_l-x_{kl}^2$, impose the closure linear equations, and use the determinant identity of Proposition~\ref{prop:tetrahedral-cubic-normalization}.  The verification is a direct substitution in the polynomial ring over $\QQ[B_i,x_{12},x_{13},x_{23}]$, where the displayed differences vanish identically.
\end{proof}

The second Veronese embedding of the channel cubic maps the elliptic curve to a sextic normal curve in the edge-frame space.  The three channel pencils correspond to the three opposite-edge pairings
\[
  (12|34),\qquad (13|24),\qquad (14|23).
\]
The common conic at infinity and the two edge-contraction boundary strata in each opposite-edge channel are the edge-frame manifestations of the branch subsystem used in the saturated $D_4^{\oplus3}$ lattice frame.  These two boundary strata distinguish the two members of an opposite-edge pair: one may describe either the contraction of one edge or the degeneration of the dihedral angle measured along the opposite edge.  The contact-conic equations provide an explicit plane realization of these two edge-contraction strata.

\section{Kirchhoff, Weierstrass, and binary quartic formulas}
\label{app:kirchhoff-weierstrass}
The Kirchhoff polynomial of the dual complete graph $K_4^\vee$ is the spanning-tree polynomial in the six Gram variables $x_{ij}$:
\[
\begin{aligned}
\operatorname{Kir}_{K_4^\vee}(x_{ij})={}&
 x_{12}x_{13}x_{14}+x_{12}x_{13}x_{24}+x_{12}x_{13}x_{34}
+x_{12}x_{14}x_{23}\\
&+x_{12}x_{14}x_{34}+x_{12}x_{23}x_{24}+x_{12}x_{23}x_{34}
+x_{12}x_{24}x_{34}\\
&+x_{13}x_{14}x_{23}+x_{13}x_{14}x_{24}+x_{13}x_{23}x_{24}
+x_{13}x_{23}x_{34}\\
&+x_{13}x_{24}x_{34}+x_{14}x_{23}x_{24}+x_{14}x_{23}x_{34}
+x_{14}x_{24}x_{34}.
\end{aligned}
\]
With the Gram sign convention used in the main text, the common principal minor of the row-sum-zero Gram matrix is
\(D=-\operatorname{Kir}_{K_4^\vee}(x_{ij})\).
Restricting this cubic to the moving Gram plane determined by the four fixed-area equations and then passing to the pair-sum coordinates $X,Y,Z$ gives
\(4D=XYZ-v_1X-v_2Y-v_3Z+2\sigma_3\).
Thus the compact tetrahedral channel cubic uses the coordinate $\mathcal V=4D$.

The volume pencil downstairs has a Weierstrass model
\(y^2=4x^3-g_2(\mathcal V)x-g_3(\mathcal V)\), where
\(\mathcal V=4D\) and \(s_2=\sigma_1^2-4\sigma_2\).  In one
normalization over the coefficient field,
\[
\begin{aligned}
 g_2(\mathcal V)&=\frac{s_2^2}{12}+16\sigma_4-2\sigma_1\mathcal V,\\
 g_3(\mathcal V)&=-\frac{s_2^3}{216}+\frac83\sigma_4s_2
 +\left(\frac{\sigma_1s_2}{6}+4\sigma_3\right)\mathcal V-\mathcal V^2.
\end{aligned}
\]
Indeed, eliminating $Z$ from the tetrahedral cubic and completing the
square gives the monic quartic
\[
 q_{\mathcal V}(X)=
 (X^2-\sigma_1X+v_2-v_3)^2
 -4X\bigl(X(v_1-v_3)+\sigma_1v_3-2\sigma_3+\mathcal V\bigr).
\]
For its coefficients $a,b,c,d,e$ in descending degree, the binary quartic
invariants are $I=12ae-3bd+c^2$ and
$J=72ace+9bcd-27ad^2-27b^2e-2c^3$.  The displayed coefficients are
$g_2=I/12$ and $g_3=J/432$; the monic quartic has a rational point at
infinity.  The finite discriminant is
\[
 \Delta_{\mathcal V}(\mathcal V)=g_2(\mathcal V)^3-27g_3(\mathcal V)^2
 =\frac{4I^3-J^2}{6912}.
\]
For generic $B$ it has four simple roots.  The volume fibration on $X_B$ is obtained by the base change $\mathcal V=t^4$.

The channel quartic for $X$ is
\[
\Delta_X(X)=
\bigl(X^2-\sigma_1X+v_2-v_3\bigr)^2
-4X\bigl(X(v_1-v_3)+\sigma_1v_3-2\sigma_3\bigr).
\]
The formulas for $Y,Z$ are obtained by relabelling.

\section{Certified computational input}
\label{sec:computational-certificate}
\label{app:monodromy}
This appendix records the exact computational inputs used by the mathematical
arguments in the body of the paper.  Eric Pichon-Pharabod's companion
SageMath worksheet is organized into three interfaces: integral lattices and
periods, monodromy, and discriminant computations.  It also records the
area-permutation and triality lifts.  The saturated-fibration statement is
isolated as a separate exact lattice certificate.  All geometric,
lattice-theoretic, Torelli, and group-theoretic consequences are proved in the
body of the paper.

\subsection{Interface A: integral lattices and periods}
\label{app:interface-a}
The companion worksheet contains the chosen generic parameter and
elliptic-surface model; the rank-fourteen parabolic-homology basis and
integral period basis with their intersection pairings; the Picard--Fuchs
operator; the normalized Frobenius basis; the exact change-of-basis matrix;
the loop system; certified interval continuations; and entrywise Gaussian
recognition bounds.  It reconstructs the exact integral order-four action
on parabolic homology and records the Gram and Smith data of
$L_-=\ker(\sigma_{\mathrm{par},*}^2+1)$, its isometry with
$U(2)^{\oplus2}\oplus D_4(-1)$, the primitive orthogonal complement
$L_+\cong U\oplus D_4(-1)^{\oplus3}$, the discriminant forms, and the
Gaussian Hermitian form of signature $(1,3)$.  On the generic test line the
worksheet also records the nonzero period Wronskian used in
Lemma~\ref{lem:generic-ns-invariant}.  Lemma~\ref{lem:parabolic-extension}
combines this parabolic action with the geometric action on the elliptic
trivial lattice to determine the full action on $H^2(X_B,\ZZ)$.  These files
certify Proposition~\ref{cert:lattice-period-interface}.

\subsection{Interface B: monodromy computation}
\label{app:interface-b}
The companion worksheet contains the recognized Gaussian loop matrices, the chosen
loop system and wall identifications, the exact identities
$M_j^*HM_j=H$, and the recognition bounds proving uniqueness of every
Gaussian entry.  These files certify
Proposition~\ref{cert:monodromy-interface}.  The exact matrices required by
the paper are printed below.

\subsection{Interface C: discriminant computations}
\label{app:interface-c}
The companion worksheet contains the reductions of the loop monodromies on the
discriminant form, the central-unit action, the generators of
$N\cong(\ZZ/2)^4$, and the exact finite enumeration of
$O(A_T,q_T)$ and $\operatorname{Norm}_{O(A_T,q_T)}(N)$.  These files certify
Proposition~\ref{cert:discriminant-interface}.  The area-permutation and
triality lifts are recorded in Subsection~\ref{app:area-triality}.

\subsection{Auxiliary saturated-fibration lattice data}
\label{app:saturated-fibration-certificate}
A separate exact lattice calculation records the saturated N\'eron--Severi
Gram matrix, the coordinates of $F_0$, $F_{\mathrm{vol}}$, and the displayed
root classes, the chamber inequalities, exhaustive effective-root
enumerations for the $D_4^{\oplus3}$ and $E_6$ frames, and the relevant
divisibility and intersection calculations.  This certificate supports
Proposition~\ref{cert:saturated-fibration} and supplies the exact lattice,
chamber, divisibility, root-enumeration, and intersection data for the
saturated fibration.  The geometric cubic-projection argument of Section~\ref{subsec:saturated-residual-fibers} establishes the residual configuration $6I_1$, while the degree-four base-change argument establishes the volume-fibration configuration $IV^*+16I_1$.

\subsection{Shared computational workflow}
One first chooses a generic tetrahedral parameter and an explicit
elliptic-surface model.  The holomorphic form is represented by residues and
a period matrix is computed on parabolic homology using the semi-numerical
elliptic-surface period algorithm of Pichon-Pharabod
\cite{PichonPharabodEllipticSurfacePeriods}.  The order-four automorphism is recovered on the integral parabolic lattice;
Lemma~\ref{lem:parabolic-extension} supplies its action on the trivial lattice.  The $i$-eigenspace and its Gaussian
Hermitian form are extracted, and the family is restricted to a generic
parameter line.  A Picard--Fuchs equation is computed using holonomic
creative telescoping \cite{KoutschanHolonomicFunctions}; its solutions are
continued along a Voronoi loop system using rigorous $D$-finite integration
with certified error bounds \cite{MezzarobbaDFiniteSage}.  The resulting
interval matrices are then recognized uniquely as Gaussian-integer
matrices.

After this recognition step, no floating-point calculation enters the
paper.  Smith normal forms, inverse Gram matrices, discriminant forms,
central-unit actions, finite group orders, and Hermitian identities are all
computed exactly.  The executed companion worksheet
\cite{PichonPharabodTetrahedralK3Worksheet} preserves the period-basis data,
recognition bounds, and exact outputs used here.  Its metadata records
SageMath~10.6 and Python~3.12.5; the code records
\texttt{lefschetz-family}~0.1.16 and \texttt{ore\_algebra}~0.5.

\subsection{Exact data for Interfaces B and C}
\paragraph{Basis and matrix conventions.}
All matrices below act on column vectors.  Let $e_1,\ldots,e_8$ be the refined integral basis in which the transcendental Gram matrix is $Q_T$ and the order-four action is $\sigma_T$.  The Gaussian period basis is the $i$-eigenbasis in which the Hermitian matrix is $H$, with
\[
  M^*=\overline M^{\,t},
  \qquad
  M^*HM=H.
\]
The discriminant group $A_T=T^\vee/T$ is written in the final worksheet basis
\[
\begin{aligned}
 d_1&=e_1/2, & d_2&=e_2/2, & d_3&=e_3/2,\\
 d_4&=e_4/2, & d_5&=(e_5-e_6)/2,
 & d_6&=(e_7-e_8)/2.
\end{aligned}
\]
The same bases are used in Lemma~\ref{lem:central-unit-discriminant-action}, the monodromy matrices, the area-permutation lifts, and the triality calculation.

The order-four automorphism on the generic K3 gives a Gaussian Hermitian lattice of signature $(1,3)$.  The reductions of the monodromy matrices below generate an elementary abelian subgroup
\[
  N\subset O(A_T,q_T),
  \qquad |N|=16.
\]
The exact finite enumeration gives
\[
  |O(A_T,q_T)|=51840=|W(E_6)|,
  \qquad
  |\operatorname{Norm}_{O(A_T,q_T)}(N)|=384=|W(B_4)|.
\]
In fact the full automorphism group of the discriminant form is isomorphic to $W(E_6)$.  Thus the tetrahedral reconstruction branch has linear finite discriminant image $W(B_4)$ of order $384$; after quotienting by the central involution $c=\rho_{\mathrm{disc}}(iI)$, its effective projective image has order $192$.

In the refined transcendental basis the intersection form is
\[
Q_T=
\begin{pmatrix}
0&0&0&2&0&0&0&0\\
0&0&-2&0&0&0&0&0\\
0&-2&0&0&0&0&0&0\\
2&0&0&0&0&0&0&0\\
0&0&0&0&-2&0&1&-1\\
0&0&0&0&0&-2&1&1\\
0&0&0&0&1&1&-2&0\\
0&0&0&0&-1&1&0&-2
\end{pmatrix}.
\]
The order-four automorphism is
\[
\sigma_T=
\begin{pmatrix}
0&-1&0&0&0&0&0&0\\
1&0&0&0&0&0&0&0\\
0&0&0&-1&0&0&0&0\\
0&0&1&0&0&0&0&0\\
0&0&0&0&0&-1&0&0\\
0&0&0&0&1&0&0&0\\
0&0&0&0&0&0&0&-1\\
0&0&0&0&0&0&1&0
\end{pmatrix}.
\]
On the $i$-eigenspace we use column vectors and the standard convention
\[
  h(v,w)=v^*Hw,
  \qquad
  U(H)=\{M\in\operatorname{GL}_4(\ZZ[i]):M^*HM=H\}.
\]
With respect to the displayed Gaussian basis, the Hermitian matrix is
\[
H=
\begin{pmatrix}
0&4&0&0\\
4&0&0&0\\
0&0&-4&2+2i\\
0&0&2-2i&-4
\end{pmatrix}.
\]
Its eigenvalue signature is $(1,3)$.  Notice that the lower $2\times2$ block is Hermitian: the $(3,4)$ and $(4,3)$ entries are complex conjugates.
The following exact Gaussian matrices are representative nontrivial loop monodromies in the $i$-eigenspace basis:
\[
M_1=\begin{pmatrix}
1&2&i\text{-}1&\text{-}i\text{+}1\\
0&1&0&0\\
0&2&i&\text{-}i\text{+}1\\
0&\text{-}2i&i\text{+}1&\text{-}i
\end{pmatrix},
\quad
M_2=\begin{pmatrix}
3&2&i\text{-}3&2\\
2&3&i\text{-}3&2\\
4&4&2i\text{-}5&4\\
\text{-}2i&\text{-}2i&3i\text{+}1&\text{-}2i\text{+}1
\end{pmatrix}.
\]
\[
M_3=\begin{pmatrix}
1&\text{-}i\text{+}1&i\text{-}1&1\\
0&1&0&0\\
0&\text{-}i\text{+}1&i&1\\
0&0&0&1
\end{pmatrix},
\quad
M_4=\begin{pmatrix}
\text{-}i\text{+}2&\text{-}i\text{+}1&i\text{-}1&\text{-}i\\
\text{-}i\text{+}1&\text{-}i\text{+}2&i\text{-}1&\text{-}i\\
-3i\text{+}1&-3i\text{+}1&3i&\text{-}2i\text{-}1\\
\text{-}2i\text{-}2&\text{-}2i\text{-}2&2i\text{+}2&\text{-}1
\end{pmatrix}.
\]
\[
M_5=\begin{pmatrix}
1&0&0&0\\
\text{-}i\text{+}1&1&i\text{-}1&1\\
\text{-}i\text{+}1&0&i&1\\
0&0&0&1
\end{pmatrix},
\quad
M_6=\begin{pmatrix}
1&0&0&0\\
0&1&0&0\\
0&0&i&1\\
0&0&0&1
\end{pmatrix}.
\]
\[
M_7=\begin{pmatrix}
1&0&0&0\\
2&1&i\text{-}1&\text{-}i\text{+}1\\
2&0&i&\text{-}i\text{+}1\\
\text{-}2i&0&i\text{+}1&\text{-}i
\end{pmatrix},
\quad
M_8=\begin{pmatrix}
1&0&0&0\\
0&1&0&0\\
0&0&\text{-}i&i\text{-}1\\
0&0&\text{-}i\text{-}1&i
\end{pmatrix}.
\]
A direct exact calculation in $\ZZ[i]$ gives
\[
  M_j^*HM_j=H\qquad (j=1,\ldots,8).
\]
Thus the displayed matrices act on column period vectors by isometries of the corrected Hermitian form.  Their reductions modulo the discriminant group generate the monodromy subgroup $N$ used in the construction of $\Gamma_B$.

\subsection{Area permutations and triality}
\label{app:area-triality}
The companion worksheet records exact Gaussian lifts of the permutations of
the four squared-area labels, their discriminant actions, and the independent
order-three triality lift.  The permutation lifts are determined only up to
multiplication by monodromy.  Together these data certify
Proposition~\ref{cert:permutation-triality}.

We continue to use the discriminant basis fixed in the basis ledger above.  To keep the permutation lifts in the same representation as the monodromy
matrices $M_j$, we display them in the Gaussian period basis as well as
through their reductions on $A_T$.  The final companion matrix sheet gives,
up to multiplication by monodromy,
\[
P_{(12)}=\begin{pmatrix}
1&0&0&0\\
1&1&i&1-i\\
2&0&i&1-i\\
1-i&0&0&-i
\end{pmatrix},\qquad
P_{(13)}=\begin{pmatrix}
1&1&0&-i\\
0&1&0&0\\
0&1+i&-i&0\\
0&0&-1-i&i
\end{pmatrix},
\]
\[
P_{(14)}=\begin{pmatrix}
0&1&0&0\\
1&2&-1+i&1-i\\
0&2&i&1-i\\
0&-2i&1+i&-i
\end{pmatrix}.
\]
Their reductions in the displayed discriminant basis normalize the monodromy
image $N$ and generate the $S_4$ permutation part of the tetrahedral
$W(B_4)$ action.  The exact $\mathbb F_2$ reductions are retained in the
companion worksheet; the Gaussian matrices shown here carry the full
integral-unitary information.

The following exact order-three matrix gives the independent triality
certificate used to pass from $W(B_4)$ to $W(F_4)$.

\begin{proposition}[Discriminant realization of tetrahedral triality]
\label{prop:triality-lift}
In the same Gaussian basis, let $\tau_{\mathrm{tr}}$ be the Gaussian-unitary matrix
\[
\tau_{\mathrm{tr}}=
\begin{pmatrix}
1&0&0&0\\
0&1&0&0\\
0&0&0&-1\\
0&0&1&-1
\end{pmatrix}.
\]
Then
\[
  \tau_{\mathrm{tr}}^3=I,
  \qquad
  \tau_{\mathrm{tr}}^*H\tau_{\mathrm{tr}}=H,
  \qquad
  (\tau_{\mathrm{tr}})_{\ZZ}^{t}Q_T(\tau_{\mathrm{tr}})_{\ZZ}=Q_T.
\]
With respect to the discriminant basis displayed above, its action is the final worksheet matrix
\[
\widetilde T=
\begin{pmatrix}
1&0&0&0&0&0\\
0&1&0&0&0&0\\
0&0&1&0&0&0\\
0&0&0&1&0&0\\
0&0&0&0&0&1\\
0&0&0&0&1&1
\end{pmatrix},
\]
so, for the column-vector convention,
\[
 d_1\mapsto d_1,\quad d_2\mapsto d_2,\quad
 d_3\mapsto d_3,\quad d_4\mapsto d_4,\quad
 d_5\mapsto d_6,\quad d_6\mapsto d_5+d_6.
\]
The pure finite-group certificate verifies
\[
  \tau_{\mathrm{tr}}\notin \operatorname{Norm}_{O(A_T,q_T)}(N),
  \qquad
  \left|\left\langle \operatorname{Norm}_{O(A_T,q_T)}(N),\tau_{\mathrm{tr}}\right\rangle\right|=1152=|W(F_4)|,
\]
and that $\tau_{\mathrm{tr}}$ acts as a three-cycle on the three cosets.  Quotienting by the common central involution $c$ gives an effective projective group of order $576$.  This is the discriminant-level realization of the invariant-theoretic $F_4/B_4$ reconstruction cover proved in Proposition~\ref{prop:f4-b4-invariant-reconstruction}.
\end{proposition}


\begingroup\small
\begin{thebibliography}{99}
\bibitem{RovelliSmolin} Carlo Rovelli and Lee Smolin, ``Spin networks and quantum gravity'', Physical Review D, vol. 52, pp. 5743--5759, (1995).

\bibitem{baez1999quantum} John C. Baez and John W. Barrett, ``The quantum tetrahedron in 3 and 4 dimensions'', Advances in Theoretical and Mathematical Physics, vol. 3, pp. 815--850, (1999).

\bibitem{Barbieri} Alessandro Barbieri, ``Quantum tetrahedra and simplicial spin networks'', Nuclear Physics B, vol. 518, pp. 714--728, (1998).

\bibitem{bianchi2011polyhedra} Eugenio Bianchi, Pietro Don\`a and Simone Speziale, ``Polyhedra in loop quantum gravity'', Physical Review D, vol. 83, no. 4, Art. 044035, (2011).

\bibitem{bianchi2011discreteness} Eugenio Bianchi and Hal M. Haggard, ``Discreteness of the volume of space from {Bohr--Sommerfeld} quantization'', Physical Review Letters, vol. 107, no. 1, Art. 011301, (2011).

\bibitem{bianchi2012bohr} Eugenio Bianchi and Hal M. Haggard, ``Bohr--Sommerfeld quantization of space'', Physical Review D, vol. 86, no. 12, Art. 124010, (2012).

\bibitem{LivineSpeziale} Etera R. Livine and Simone Speziale, ``A new spinfoam vertex for quantum gravity'', Physical Review D, vol. 76, Art. 084028, (2007).

\bibitem{Minkowski} Hermann Minkowski, ``Allgemeine Lehrs{\"a}tze {\"u}ber die konvexe Polyeder'', Nachrichten von der Gesellschaft der Wissenschaften zu G{\"o}ttingen, pp. 198--219, (1897).

\bibitem{kapovich1996symplectic} Michael Kapovich and John J. Millson, ``The symplectic geometry of polygons in Euclidean space'', Journal of Differential Geometry, vol. 44, no. 3, pp. 479--513, (1996).

\bibitem{Klyachko1994} Alexander A. Klyachko, ``Spatial Polygons and Stable Configurations of Points in the Projective Line'', in Algebraic Geometry and its Applications: Proceedings of the 8th Algebraic Geometry Conference, Yaroslavl' 1992, Vieweg+Teubner Verlag, Wiesbaden, pp. 67--84, (1994).

\bibitem{hausmann1998cohomology} Jean-Claude Hausmann and Allen Knutson, ``The cohomology ring of polygon spaces'', Annales de l'Institut Fourier, vol. 48, no. 1, pp. 281--321, (1998).

\bibitem{aquilanti2012semiclassical} Vincenzo Aquilanti, Hal M. Haggard, Austin Hedeman, Nadir Jeevanjee, Robert G. Littlejohn and Liang Yu, ``Semiclassical mechanics of the Wigner 6j-symbol'', Journal of Physics A: Mathematical and Theoretical, vol. 45, no. 6, Art. 065209, (2012).

\bibitem{roberts1999classical} Justin Roberts, ``Classical 6j-symbols and the tetrahedron'', Geometry \& Topology, vol. 3, no. 1, pp. 21--66, (1999).

\bibitem{dona2024tunneling} Pietro Don\`a, Hal M. Haggard, Carlo Rovelli and Francesca Vidotto, ``Tunneling of quantum geometries in spinfoams'', Physical Review D, vol. 109, no. 10, Art. 106016, (2024).

\bibitem{dona2025spinfoam} Pietro Don\`a, Hal M. Haggard, Carlo Rovelli, Gowrisankar Sreeram and Jacopo Taddei, ``Spinfoam tunneling of quantum geometries in angle variables'', Physical Review D, vol. 112, no. 10, Art. 104004, (2025).

\bibitem{DeligneMostow} Pierre Deligne and George D. Mostow, ``Monodromy of hypergeometric functions and non-lattice integral monodromy'', Publications Math{\'e}matiques de l'IH{\'E}S, vol. 63, pp. 5--89, (1986).

\bibitem{ACT} Daniel Allcock, James A. Carlson and Domingo Toledo, ``The complex hyperbolic geometry of the moduli space of cubic surfaces'', Journal of Algebraic Geometry, vol. 11, pp. 659--724, (2002).

\bibitem{DoranCubic} Brent R. Doran, ``Moduli space of cubic surfaces as ball quotient via hypergeometric functions'', arXiv:math/0404062, (2004).

\bibitem{DoranPullback} Brent R. Doran, ``Hurwitz spaces and moduli spaces as ball quotients via pull-back'', arXiv:math/0404363, (2004).

\bibitem{DoranThesis} Brent R. Doran, ``Intersection homology, hypergeometric functions, and moduli spaces as ball quotients'', Ph.D. thesis, Princeton University, (2003).

\bibitem{DDH} Brent Doran, Charles F. Doran and Andrew Harder, ``Picard--Fuchs uniformization of modular subvarieties'', in Uniformization, Riemann--Hilbert Correspondence, Calabi--Yau Manifolds, and Picard--Fuchs Equations, Advanced Lectures in Mathematics, vol. 42, Higher Education Press and International Press, Beijing--Boston, pp. 21--54, (2018).

\bibitem{LiuSubadjointModuli} Yingqi Liu, ``Moduli of codimension two linear sections of subadjoint varieties'', \emph{International Journal of Mathematics}, vol. 36, no. 10, 2550030, 28 pp., (2025).

\bibitem{DolgachevKondoBall} Igor V. Dolgachev and Shigeyuki Kond\=o, ``Moduli spaces of K3 surfaces and complex ball quotients'', in \emph{Arithmetic and Geometry Around Hypergeometric Functions}, Progress in Mathematics, vol. 260, Birkh\"auser, Basel, pp. 43--100, (2007).

\bibitem{PardiniAbelianCovers} Rita Pardini, ``Abelian covers of algebraic varieties'', Journal f\"ur die reine und angewandte Mathematik, vol. 417, pp. 191--214, (1991).

\bibitem{KondoPlaneQuartics} Shigeyuki Kond\=o, ``A complex hyperbolic structure for the moduli space of curves of genus three'', Journal f{\"u}r die reine und angewandte Mathematik, vol. 525, pp. 219--232, (2000).

\bibitem{KondoK3Book} Shigeyuki Kond\=o, ``K3 Surfaces'', EMS Tracts in Mathematics, European Mathematical Society, (2020).

\bibitem{ArtebaniSarti} Michela Artebani and Alessandra Sarti, ``Symmetries of order four on K3 surfaces'', Journal of the Mathematical Society of Japan, vol. 67, no. 2, pp. 503--533, (2015).

\bibitem{ChiodoKalashnikov} Alessandro Chiodo and Elana Kalashnikov, ``Mirror symmetry and automorphisms'', Forum of Mathematics, Sigma, vol. 10, article e52, (2022).

\bibitem{BottComparinPriddis} Charles J. Bott, Paola Comparin and Nathan Priddis, ``Mirror symmetry for K3 surfaces'', Geometriae Dedicata, vol. 212, pp. 21--55, (2021).

\bibitem{ClingherDoranSiegel} Adrian Clingher and Charles F. Doran, ``Lattice polarized {K3} surfaces and Siegel modular forms'', Advances in Mathematics, vol. 231, no. 1, pp. 172--212, (2012).

\bibitem{McMullenMukamelWright} Curtis T. McMullen, Ronen E. Mukamel and Alex Wright, ``Cubic curves and totally geodesic subvarieties of moduli space'', Annals of Mathematics, vol. 185, no. 3, pp. 957--990, (2017).

\bibitem{MirandaBasicTheory} Rick Miranda, ``The Basic Theory of Elliptic Surfaces'', ETS Editrice, Pisa, (1989).

\bibitem{SilvermanAdvanced} Joseph H. Silverman, ``Advanced Topics in the Arithmetic of Elliptic Curves'', Graduate Texts in Mathematics, vol. 151, Springer-Verlag, New York, (1994).

\bibitem{BiggsGraphTheory} Norman Biggs, ``Algebraic Graph Theory'', Cambridge Mathematical Library, Cambridge University Press, (1993).

\bibitem{VinbergGradedLie} Ernest B. Vinberg, ``The Weyl group of a graded Lie algebra'', Mathematics of the USSR-Izvestiya, vol. 10, no. 3, pp. 463--495, (1976).

\bibitem{LuqueThibonFourQubits} Jean-Gabriel Luque and Jean-Yves Thibon, ``Polynomial invariants of four qubits'', Physical Review A, vol. 67, Art. 042303, (2003).

\bibitem{ChterentalDjokovic} Oleg Chterental and Dragomir Z. Djokovic, ``Normal forms and tensor ranks of pure states of four qubits'', in Linear Algebra Research Advances, Nova Science Publishers, Hauppauge, NY, pp. 133--167, (2007).

\bibitem{HumphreysReflection} James E. Humphreys, ``Reflection Groups and Coxeter Groups'', Cambridge Studies in Advanced Mathematics, vol. 29, Cambridge University Press, (1990).

\bibitem{CantatLoray} Serge Cantat and Frank Loray, ``Holomorphic dynamics, Painlev\'e VI equation and character varieties'', Annales de l'Institut Fourier, vol. 59, pp. 2927--2978, (2009).

\bibitem{BoalchReggeOkamoto} Philip Boalch, ``Regge and Okamoto symmetries'', arXiv:math/0603398, (2006).

\bibitem{SchwarzInvariant} Gerald W. Schwarz, ``Representations of simple Lie groups with regular rings of invariants'', Inventiones mathematicae, vol. 49, pp. 167--191, (1978).

\bibitem{SpringerVeldkamp} Tonny A. Springer and Ferdinand D. Veldkamp, ``Octonions, Jordan Algebras and Exceptional Groups'', Springer Monographs in Mathematics, Springer, (2000).

\bibitem{Krutelevich} Sergei Krutelevich, ``Jordan algebras, exceptional groups, and Bhargava composition'', Journal of Algebra, vol. 314, no. 2, pp. 924--977, (2007), doi:10.1016/j.jalgebra.2007.02.060.

\bibitem{PirioRussoJC} Luc Pirio and Francesco Russo, ``Quadro-quadric {Cremona} transformations in low dimensions via the {JC}-correspondence'', Annales de l'Institut Fourier, vol. 64, no. 1, pp. 71--111, (2014).

\bibitem{DHNTMonodromy} Charles F. Doran, Andrew Harder, Andrey Y. Novoseltsev and Alan Thompson, ``Families of lattice polarized {K3} surfaces with monodromy'', International Mathematics Research Notices, no. 23, pp. 12265--12318, (2015).

\bibitem{rudenko2022rational} Daniil Rudenko, ``Rational elliptic surfaces and the trigonometry of tetrahedra'', Inventiones mathematicae, vol. 227, no. 1, pp. 211--246, (2022).

\bibitem{KondoEightPoints} Shigeyuki Kond\=o, ``The Moduli Space of 8 Points on \(\mathbb P^1\) and Automorphic Forms'', in Algebraic Geometry, Contemporary Mathematics, vol. 422, American Mathematical Society, Providence, RI, pp. 89--106, (2007).

\bibitem{NikulinIntegral} Vyacheslav V. Nikulin, ``Integral symmetric bilinear forms and some of their applications'', Mathematics of the USSR-Izvestiya, vol. 14, no. 1, pp. 103--167, (1980).

\bibitem{CandeloriChevalleyWeil} Luca Candelori, ``The Chevalley--Weil formula for orbifold curves'', SIGMA, vol. 14, Art. 071, 17 pp., (2018).

\bibitem{DoranThompson} Charles F. Doran and Alan Thompson, ``Mirror symmetry for lattice polarized del Pezzo surfaces'', Communications in Number Theory and Physics, vol. 12, no. 3, pp. 543--580, (2018).

\bibitem{DHTTyurin} Charles F. Doran, Andrew Harder and Alan Thompson, ``Mirror symmetry, Tyurin degenerations and fibrations on Calabi--Yau manifolds'', in String-Math 2015, Proceedings of Symposia in Pure Mathematics, vol. 96, American Mathematical Society, Providence, RI, pp. 93--131, (2017).

\bibitem{PichonPharabodEllipticSurfacePeriods} Eric Pichon-Pharabod, ``A semi-numerical algorithm for the homology lattice and periods of complex elliptic surfaces over {$\mathbb P^1$}'', Journal of Symbolic Computation, vol. 127, Art. 102357, (2025).

\bibitem{KoutschanHolonomicFunctions} Christoph Koutschan, ``HolonomicFunctions ({User's Guide})'', RISC Report Series, no. 10-01, Johannes Kepler University Linz, (2010).

\bibitem{MezzarobbaDFiniteSage} Marc Mezzarobba, ``Rigorous multiple-precision evaluation of {D}-finite functions in {SageMath}'', arXiv:1607.01967, extended abstract for ICMS 2016, (2016).

\bibitem{PichonPharabodTetrahedralK3Worksheet} Eric Pichon-Pharabod, ``Tetrahedral {K3} monodromy worksheet'', GitHub repository, \url{https://github.com/ericpipha/tetrahedral_K3_worksheets} (accessed July 20, 2026).
\end{thebibliography}
\endgroup
\end{document}